\documentclass[12pt]{amsart}

\usepackage{silence}
\usepackage{hyperref}
\usepackage[capitalize]{cleveref}
\usepackage{fullpage}
\usepackage{xcolor}
\usepackage{mathtools}
\usepackage{amsmath, amsfonts, amsthm, amssymb}
\usepackage[ruled, vlined, linesnumbered]{algorithm2e}

\usepackage{tcolorbox}
\usepackage{braket}
\usepackage{enumitem}
\usepackage{thm-restate}

\usepackage{tikz}
\usetikzlibrary{quantikz2}

\newtheorem{theorem}{Theorem}[section]
\newtheorem{definition}[theorem]{Definition}
\newtheorem{lemma}[theorem]{Lemma}
\newtheorem{claim}[theorem]{Claim}
\newtheorem{corollary}[theorem]{Corollary}
\newtheorem{fact}[theorem]{Fact}
\newtheorem{proposition}[theorem]{Proposition}
\newtheorem{remark}[theorem]{Remark}

\newenvironment{proofof}[1]{\indent{\itshape Proof of #1}.\;}{\qed}

\newcommand{\F}{\mathbb{F}}
\newcommand{\N}{\mathbb{N}}
\newcommand{\C}{\mathbb{C}}
\newcommand{\R}{\mathbb{R}}
\newcommand{\one}{\mathbf{1}}
\newcommand{\eps}{\varepsilon}

\newcommand{\Spec}{\mathrm{Spec}}
\newcommand{\Est}{\mathrm{Est}}
\newcommand{\vspan}{\mathrm{span}}

\DeclareMathOperator{\Stab}{Stab}
\newcommand{\ketbra}[2]{\ket{#1}\!\!\bra{#2}}

\newcommand{\E}{\mathbb{E}}

\newcommand{\cU}{\mathcal{U}}

\newcommand{\Ocal}{\mathcal{O}}
\newcommand{\Lcal}{\mathcal{L}}

\newcommand{\T}{\mathrm{T}}
\newcommand{\Q}{\mathrm{Q}}
\newcommand{\nc}{\mathrm{nc}}

\newcommand{\ALG}{\mathcal{A}}

\newcommand{\supp}{\operatorname{supp}}
\DeclareMathOperator{\rk}{rk}
\DeclareMathOperator{\poly}{poly}

\newcommand{\calA}{\mathcal A}
\newcommand{\calB}{\mathcal B}
\newcommand{\calC}{\mathcal C}

\title{A Quadratic Bogolyubov Theorem and Quantum Worst-Case to Average-Case Reductions}
\author{Davi Castro-Silva \and
Alexander Golovnev \and
Tom Gur \and
Julia Wolf}

\begin{document}

\begin{abstract}
    We prove a quadratic analogue of Bogolyubov’s lemma, showing that if $A\subseteq \F_2^n$ has density  $\alpha>0$, then $A+A+A$ contains a quadratic variety~$W$ of complexity $\poly(1/\alpha)$ such that for every $x\in W$, there exist $a_1, \dots, a_7 \in A$ satisfying $x=\sum_{i=1}^7 a_i$ and $q(x) = \sum_{i=1}^7 q(a_i)$ simultaneously for every quadratic polynomial $q: \F_2^n \to \F_2$. Moreover, for fixed $\alpha>0$, we show a subcubic-time quantum algorithm that constructs an implicit representation of $W$ and finds the correction points using $\poly\log(n)$ queries to $A$.
    
    As an application, we obtain uniform quantum worst-case to average-case reductions for any quadratic map $Q:\mathbb F_2^n\to\mathbb F_2^n$. Namely, we show that any uniform $T$-time quantum average-case algorithm computing $Q$ with probability $\alpha$ can be transformed into a uniform $\widetilde O_\alpha(T+n^{5/2})$-time quantum algorithm that succeeds with high probability on every input.

    % OLD VERSION
    %We prove an algorithmic quadratic analogue of Bogolyubov’s lemma, showing that if $A\subseteq \F_2^n$ has density at least $\alpha>0$, then $A+A+A$ contains a quadratic variety~$W$ of complexity $\poly(1/\alpha)$ such that for every $x\in W$, there exist $a_1, \dots, a_7 \in A$ satisfying $x=\sum_i a_i$ and $q(x) = \sum_i q(a_i)$, for every quadratic polynomial $q: \F_2^n \to \F_2$. Moreover, there is subcubic-time quantum algorithm that constructs an implicit representation of $W$. As an application, we obtain uniform quantum worst-case to average-case reductions for all quadratic problems.
\end{abstract}

\maketitle
%\tableofcontents

\section{Introduction}
Bogolyubov's lemma is a fundamental result in additive combinatorics, capturing the phenomenon that density gives rise to linear structure under iterated addition. In its most basic form, it states that given a set $A \subseteq \F_2^n$ of density $\alpha$, the sumset $4A = \{a_1+a_2+a_3+a_4 \;:\; a_1,a_2,a_3,a_4\in A\}$ contains a subspace $V$ of codimension at most $O(\alpha^{-2})$. 

The density-to-structure guarantee of Bogolyubov's lemma is a key ingredient in Ruzsa's proof of Freiman's theorem \cite{ruzsa1994generalized}, and such statements and their stronger forms \cite{sanders2012bogolyubov} have found numerous applications in additive combinatorics and theoretical computer science, including bounds on arithmetic progressions \cite{gowers2001new}, inverse theorems for Gowers uniformity norms \cite{green2008inverse}, quantitative idempotent theorems \cite{green2008quantitative}, communication complexity lower bounds \cite{hatami2018structure}, randomness extraction \cite{chattopadhyay2022extractors}, worst-case to average-case reductions \cite{asadi2022worst,AGGSS24}, and beyond. Determining the optimal bound on the codimension of $V$ remains an open problem.

From the perspective of theoretical computer science, Bogolyubov-type statements can be viewed as admitting \emph{additive local correction of linear structure}. Namely, since $V \subseteq 4A$, then for each $v\in V$, a representation $v=a_1+\cdots+a_4$, with $a_i\in A$, yields the trivial local-correction identity $\ell(v)=\sum_i\ell(a_i)$ for every linear map $\ell:\F_2^n\to\F_2^n$; thus, its value at $v$ can be recovered from four values on $A$.

%we can instead locally correct via Gowers cubes. That is, over $\F_2$, vanishing third derivatives express the value at one vertex as the sum of the values at the other seven.
%Instead, the vanishing of third discrete derivatives implies that the value at one vertex of an additive three-dimensional cube is determined by the values at its other seven vertices. We show that every dense set $A$ supports such correction at every point of a quadratic variety of bounded complexity.

For quadratic maps, however, an arbitrary linear decomposition clearly does not yield such a local-correction identity. Nevertheless, observe that the vanishing of third discrete derivatives implies that value of a vertex of the Gowers $U^3$ cube is determined by the values at its other seven vertices. In this work, we prove a quadratic Bogolyubov-type theorem which shows that every dense set admits a quadratic variety for which such \emph{additive local correction of quadratic structure} is possible. In the following, a \emph{quadratic variety} of complexity $d$ is the set of solutions to a system of $d$ polynomial equations of degree at most two.

\begin{theorem}[Quadratic Bogolyubov] \label{thm:QBogo}
    If $A\subseteq \F_2^n$ has density $\alpha>0$, then $A+A+A$ contains a non-empty quadratic variety~$W$ of complexity $\poly(1/\alpha)$ such that for every $w\in W$, there exist $a_1, \dots, a_7 \in A$ satisfying $w=a_1+a_2+a_3+a_4+a_5+a_6+a_7$ and that for every quadratic polynomial $q: \F_2^n \to \F_2$,
    \[
    q(w) = q(a_1) +q(a_2) +q(a_3) +q(a_4) +q(a_5) +q(a_6) +q(a_7).
    \]
\end{theorem}
We also prove an \emph{algorithmic} version of \cref{thm:QBogo}. Namely, we construct an efficient quantum algorithm that, given $w\in W$ and quantum membership access to $A$, obtains the points $a_1, \dots, a_7$ and an implicit representation of the quadratic variety $W$ (see \cref{thm:QBogoAlgo}).

Note that \cref{thm:QBogo} differs from Bogolyubov's lemma in two main ways:
(1) instead of a linear subspace, we extract a \emph{quadratic variety} $W$; and
(2) we obtain for each $w \in W$ a seven-point additive local-correction identity that recovers $q(w)$ from values of $q$ on $A$, simultaneously for every quadratic polynomial $q$. The seven points are chosen as the vertices of an additive cube with the missing vertex $w$, and the local-correction identity follows from the vanishing of third discrete derivatives of quadratic polynomials (see \cref{sec:overview}).

As an application of our quadratic Bogolyubov theorem, we show new quantum worst-case to average-case reductions that go \emph{beyond the barrier of linear structure}, as discussed below.

\subsection{Quantum worst-case to average-case reductions for quadratic problems}
The field of average-case complexity is concerned with the complexity of solving problems on typical random instances, as opposed to worst-case instances. A central notion in  average-case complexity is that of \emph{worst-case to average-case reductions}, which are efficient transformations of algorithms that are correct on part of the inputs into algorithms that are correct on \emph{all} inputs. 

More precisely, suppose we have an average-case algorithm $\ALG$ for computing a function $f:\F_2^n \to \F_2^n$ with the guarantee that $\Pr_x[\ALG(x) = f(x)] \geq \alpha$, for some given $\alpha > 0$. A worst-case to average-case reduction is an efficient transformation of the average-case algorithm $\ALG$ into a worst-case algorithm $\ALG'$ such that $\ALG'(x) = f(x)$ with high probability \emph{for every} input $x$, while only incurring a small increase in complexity. We remark that obtaining such reductions is substantially more difficult in the \emph{low-agreement regime}, where elementary self-correction arguments break (see \cref{sec:overview:reduction}). Hence the focus is on the regime where $\alpha$ is an arbitrarily small constant, say $\alpha = 0.01$.

%\tom{Not sure if we'd like to write something along these lines:}
%Such reductions can be viewed in two ways:
%(1) providing a blackbox machinery for ``boosting''
%(2) proving average-case lower bounds.

A recent line of work~\cite{asadi2022worst,AGGSS24} provided an additive combinatorics framework for average-case complexity and used it to obtain quantum worst-case to average-case reductions, in the $1\%$ regime, for all linear maps. Namely, they showed that for any linear map $M \in \F_2^{n\times n}$ and constants $\alpha,\delta>0$, if there exists a uniform quantum average-case algorithm $\ALG$ of running time $T$ such that $\Pr_{\ALG,x}[\ALG(x)=Mx]\geq\alpha$, then there exists a uniform quantum worst-case algorithm $\ALG'$ of running time $\widetilde{O}(T+n^{3/2})$ such that for every $x\in\F_2^n$ it holds that $\Pr_{\ALG'}[\ALG'(x)=Mx]\geq 1-\delta$.

However, the additive combinatorics machinery crucially relied on the linear (or multi-linear) structure of the problems, and it was unclear whether such worst-case to average-case reductions are possible for problems with higher-degree polynomial structure.
% \begin{center}
%     \emph{Are there uniform worst-case to average-case reductions for non-linear problems?}
% \end{center}
In this work, we rely on our quadratic Bogolyubov lemma to give a positive answer to this question by showing uniform quantum worst-case to average-case reductions for evaluating any quadratic map.
\begin{theorem}
    Let $Q\colon \F_2^n\to\F_2^n$ be a quadratic map given by a quantum oracle to its coefficients, and let $\ALG$ be a uniform average-case quantum algorithm for $Q$, given by a circuit of running time $T$, such that
\[
    \Pr_{\ALG,x}[\ALG(x)=Q(x)]\geq\alpha.
\]
Then, for every $\delta>0$, there exists a uniform worst-case quantum algorithm $\ALG'$ for $Q$ running in time $\widetilde{O}_{\alpha,\delta}(T+n^{5/2})$ such that
\[
    \forall x\in\F_2^n,\quad
    \Pr_{\ALG'}[\ALG'(x)=Q(x)]\geq 1-\delta.
\]
\end{theorem}

As observed in previous work~\cite{asadi2022worst,AGGSS24}, constructing worst-case to average-case reductions is much more challenging in the setting of \emph{uniform algorithms}. Indeed, Hirahara and Shimizu~\cite{HS26} showed elegant and elementary worst-case to average-case reductions for linear maps, crucially relying on non-uniform advice, and also showed that for uniform algorithms, non-trivial worst-case to average-case reductions for arbitrary linear maps are impossible for \emph{classical algorithms}; hence the reductions in \cite{AGGSS24} are inherently quantum. Moreover, in \cref{sec:nonuniform}, we show that the non-uniform reductions in~\cite{HS26} easily generalise to higher-degree polynomial maps.

\subsection{Related Work}
On the additive combinatorics side, Peluse~\cite{peluse2026} has independently obtained a similar quadratic Bogolyubov-type theorem, as a key component of a simplified proof of the quantitative inverse theorem for the Gowers $U^4$ norm over $\F_p^n$ for $p\geq 5$.
%Our proofs build on Prendiville's relative $U^3$ inverse theorem~\cite{Prendiville.2024} and the quadratic Goldreich--Levin algorithm of~\cite{APFR}, for which we develop an implicit quantum version.

On the computer science side, the worst-case to average-case reductions in~\cite{asadi2022worst,AGGSS24} have led to several follow-up works and improvements. In particular, in the classical setting, Hirahara and Shimizu~\cite{HS23} simplified and improved the classical reductions for the specific problems of matrix multiplication and online matrix-vector multiplication, which do not rely on the additive combinatorics framework.  Subsequent work developed reductions tolerating errors within the output matrix~\cite{GSS24,HS25a,HS25b,SS25}, as well as conditional reductions based on cryptographic assumptions~\cite{VZ26} and non-uniform error-correcting reductions for integer products of binary matrices~\cite{HS26int}. 

In the quantum setting, Aggarwal and Kwan~\cite{AK25} improved the dependence on the success probability in the query model for the particular case where the success probability is \emph{averaged over both the matrix and the vector}. Asadi, Hirahara, and Shimizu~\cite{AHS26} improved the uniform reduction for every fixed linear map to running time $\widetilde{O}(T+nT^{1/3})$, for constant field size and agreement.

%\tom{Do we want to highlight open problems (cubic and higher degree, less than $O(n^{5/2})$ overhead, etc.), or is this risky nowadays?}

\subsection*{AI Disclosure} All research contributions, including the results and proofs, were obtained by the authors without AI assistance. AI tools were used only to assist with literature review, proofreading, and stylistic editing.

\subsection*{Acknowledgments} We are grateful to Igor Shinkar for participating in early stages of this research. TG is supported by ERC Starting Grant 101163189 and UKRI Future Leaders Fellowship MR/X023583/1. JW is supported by an Open Fellowship from the UK Engineering and Physical Sciences Research Council (EP/Z53352X/1).

\section{Proof overview}
\label{sec:overview}
The connection between our structural theorem and its complexity-theoretic application is \emph{local correction of quadratic structure}. We begin in \cref{sec:overview:quadBogo} with a high-level overview of the proof of the quadratic Bogolyubov lemma, which shows that any dense set admits seven-point correction of quadratic maps on a large quadratic variety. Then, in \cref{sec:overview:reduction} we discuss the main ideas that are needed to obtain quantum worst-case to average-case reductions for quadratic maps via algorithmic local correction on the quadratic variety and sparse-shift tessellation.

\subsection{Quadratic Bogolyubov lemma}
\label{sec:overview:quadBogo}

Recall Bogolyubov's original lemma, which states that given a dense subset $A\subseteq \F_2^n$, $A+A+A+A$ contains a subspace $V\leqslant \F_2^n$ of bounded codimension. Its most elementary proof proceeds by first observing that $A+A+A+A$ is the support of the convolution $g=1_A*1_A*1_A*1_A$, so it suffices to exhibit a subspace $V$ such that for all $x\in V$, $g(x)>0$. One next observes that for fixed $x\in \F_2^n$, $g(x)$ may be approximated by a truncated Fourier expansion, discarding those Fourier coefficients of $g$ (and thus of $1_A$) that are small in magnitude. Finally, $V$ is chosen as the annihilator of the remaining frequencies (of which there are few, by Parseval's identity), so that the truncated expansion dominates the approximation error. A key feature of $g(x)$ is that the configuration it counts, namely the number of representations of $x$ as sums $a_1+a_2+a_3+a_4$ of elements of $A$, has true complexity 1 in the sense of Gowers and Wolf \cite{Gowers.2010}, meaning that perturbations of $g$ by functions with small Fourier coefficients (or small Gowers $U^2$ norm) preserve the solution count. 

Unfortunately the property required of $a_1,\dots, a_7 \in A$ in our quadratic Bogolyubov statement, namely that both $x=a_1+\cdots + a_7$ and $q(x)=q(a_1)+\cdots + q(a_7)$ hold for every quadratic polynomial $q$, leads to configurations of true complexity 2, meaning that the above Fourier-analytic approach (provably) no longer works. On the other hand, it is well known that the count of such configurations is approximately preserved by perturbations of small Gowers $U^3$ norm (see Section \ref{sec:quadtools}). Fortuitously, the field of quadratic (and higher-order) Fourier analysis, borne out of Gowers's proof of Szemer\'edi's theorem in the late 90s, provides us with approximations of a bounded function $g:\F_2^n\rightarrow [-1,1]$ by a small number of quadratic phases (of the form $(-1)^{p(x)}$ for $p$ a quadratic polynomial), such that the error has small Gowers $U^3$ norm. One might hope to use such an approximation (also known as a \emph{quadratic regularity lemma}, see for instance \cite{Green.2007, Green.2012, Hatami.2019,Gowers.2011}), to mimic the proof of the linear Bogolyubov lemma above.

This turns out to be possible (see Appendix \ref{app:regapproach}, and also Peluse's work \cite{peluse2026})
% However, for our algorithmic application, we will need to learn and query the resulting variety using only $\poly\log(n)$ queries to $A$. Since explicitly learning a quadratic variety would already require $\Omega(n)$ quantum queries, we pursue a different approach in Section \ref{sec:bogproof}. Namely, we use a density-increment approach that naturally admits an implicit representation: we maintain a single quadratic variety throughout, which we update with new quadratic constraints obtained via our implicit quadratic Goldreich--Levin algorithm, and estimate the densities and ranks by sampling.
though for technical reasons concerned with rendering the theorem algorithmic, we pursue a different approach in Section \ref{sec:bogproof} below.

Indeed, since global approximation is not in fact required, one might hope to avoid the regularity lemma and attempt to identify a suitable quadratic variety directly.
This approach is facilitated by recent work of Prendiville \cite{Prendiville.2024}, who proved a so-called \emph{inverse theorem} for the $U^3$ norm relative to quadratic varieties. More precisely, he showed that beginning with the assumption that a function has non-negligible $U^3$ norm \emph{relative to a quadratic variety} (satisfied trivially whenever the function has non-negligible \emph{global} $U^3$ norm), we may deduce a density increment on a subvariety of bounded codimension. Since his (rather technical) argument is carried out in characteristic greater than 2, we provide the key steps needed to obtain his result in characteristic 2 in Appendix \ref{app:prendiville}.

Having applied this inverse theorem iteratively until the point where the function $g$ has negligible $U^3$ norm relative to some quadratic variety (of bounded complexity), we are left with the need to count the relevant complexity-2 configuration relative to this variety. This is a non-trivial task: whilst in the global regime, the different parametrisations of the Gowers $U^3$ norm can be used interchangeably, as is convenient, in the local setting the distinction matters. In particular, Prendiville's local $U^3$ norm (see Section \ref{sec:quadtools}) is defined by counting 3-cubes of the form $x+\omega\cdot h$ with $\omega\in \{0,1\}^3$, whilst counting lemmas tend to be proved by iterated applications of the Cauchy-Schwarz inequality and therefore lend themselves to parametrisations of the form $x_{\epsilon_1}+y_{\epsilon_2}+z_{\epsilon_3}$ with  $\epsilon\in \{0,1\}^3$. These are not, a priori, the same when the support of the function is restricted to a quadratic variety. However, it was observed by Sheats and Terry in \cite{Sheats.2025} that they are close in magnitude. Here we adapt their argument to work with the more general quadratic varieties that are required in the setting of this paper, and combine it with a local Cauchy-Schwarz counting argument from work of Terry and the last author \cite{Terry.2024e}.
The proof of the resulting local counting lemma (Proposition \ref{prop:relative_counting}), which may be of independent interest, is given in Appendix \ref{app:counting}.

\subsection{Quantum worst-case to average-case reductions for quadratic maps}
\label{sec:overview:reduction}
Equipped with the algorithmic version of the quadratic Bogolyubov theorem, we are now ready to present its application to quantum average-case complexity. For simplicity, throughout this overview we will focus on query complexity, rather than time complexity.

We start by briefly recalling the additive combinatorics approach for linear maps~\cite{asadi2022worst,AGGSS24}. Let $M\in\F_2^{n\times n}$, and suppose an average-case quantum algorithm $\ALG_M$ runs in time $T$ and satisfies $\Pr_x[\ALG_M(x)=Mx]\geq\alpha$, for a constant $\alpha>0$. For this overview, it suffices to think of the case $\alpha=0.01$, as it captures the heart of the difficulty. Given quantum oracle access to $M$, we wish to compute $Mx$ with high probability for every $x$, while increasing the query complexity by an additive factor of at most $O(n^{3/2})$.

%Tom: For brevity, I'll skip the easy 99% case; but here's a quick sketch in case we'd like to discuss it (though I plan to include the 99% case in the quadratic part).
% In the $99\%$ regime, a simple local correction procedure suffices~\cite{BLR90}: sample a uniformly random $r$ and return $\ALG_M(x-r)+\ALG_M(r)$. By linearity and a union bound, this succeeds with probability at least $0.98$ for every $x$. Unfortunately, this approach breaks down in the $1\%$ regime, where the good inputs might be confined to a subspace.

Denote the set of good inputs by $A=\{x\in\F_2^n:\Pr[\ALG_M(x)=Mx]\geq\alpha/2\}$, and observe it has density at least $\alpha/2$. By Bogolyubov's lemma, we get a subspace $V\subseteq4A$ of codimension $\poly(1/\alpha)$, and hence we can write any $v\in V$ as $v=a_1+\cdots+a_4$ with $a_i\in A$. By linearity, summing the outputs of four independent calls $\ALG_M(a_i)$ yields $Mv$ with probability at least $(\alpha/2)^4$. Since in the quantum setting, we can use amplitude amplification to verify matrix-vector multiplication using only $O(n^{3/2})$ queries, we can afford to amplify the success probability to an arbitrarily large constant.

To implement the local-correction approach above, we also need to find these decompositions and learn a concise description of $V$. Fortunately, by the supersaturation property of the Fourier-analytic proof of Bogolyubov's lemma, every $v\in V$ has sufficiently many decompositions for random sampling to succeed with probability $\poly(\alpha)$. Furthermore, the subspace $V$ can be specified using large Fourier coefficients of the characteristic function of $A$, which can be efficiently learned using the quantum Goldreich--Levin algorithm~\cite{adcock2002quantum}.
% Tom: I think we can streamline the story and skip a statement along these lines: "Implementing good-set access coherently requires approximate thresholds and robustness to membership errors; we suppress these details here."

The above shows how to correct any $v\in V$. For inputs outside $V$, we can rely on the subspace structure to find, for every $x
\in \F_2^n$, a sparse shift $s$ with $|s|\leq\mathrm{codim}(V)$ such that $x+s\in V$.
% Tom: again, I'm omitting these details: to see this, we can express the linear constraints of $V$ in row echelon form and choose $s$ supported on the pivot coordinates.
Note that we can compute $Mv$ by local correction and $Ms$ directly in time $O(n|s|)$, obtaining $Mx=Mv+Ms$ as required.
%For constants $\alpha,\delta>0$, this gives a uniform worst-case quantum algorithm running in time $\widetilde O_{\alpha,\delta}(T+n^{3/2})$ and succeeding with probability at least $1-\delta$ on every input.

\subsubsection{Local correction via the quadratic Bogolyubov theorem}
Consider now a quadratic polynomial map $Q:\F_2^n\to \F_2^n$ and a uniform quantum algorithm $\ALG$ with the average-case guarantee $\Pr_{x}[\ALG(x)=Q(x)] \geq \alpha$ for some constant $\alpha>0$, and query complexity $T$. 
For any constant $\delta>0$, we would like to obtain a uniform quantum algorithm $\ALG'$ with query complexity $\widetilde O_{\alpha,\delta}(T+n^{5/2})$ and the worst-case guarantee that $\Pr[\ALG(x)=Q(x)] \geq 1-\delta$ for every $x\in\F_2^n$.
%As before, for the sake of simplicity, we will focus on query complexity while noting all operations can be performed in time complexity that is proportional to the query complexity, upto logarithmic factors.

An obvious difficulty with extending the linear approach is that a decomposition $x=a_1+\cdots+a_t$ does not necessarily satisfy $Q(x)=Q(a_1)+\cdots+Q(a_t)$. A first naive attempt for extending the foregoing approach to quadratic maps is by ``lifting'' the quadratic map to a linear map by associating each quadratic monomial with an auxiliary variable. Unfortunately, such lifting does not preserve the uniform-input average-case guarantee.

Instead, we rely on the additive relations induced by the vanishing third derivatives of quadratic polynomials. Observe that every quadratic polynomial $q: \F_2^n \to \F_2$ vanishes when summed over the Gowers $U^3$ cube; that is,
\begin{equation}
\label{eq:quad}
    q(x)=\sum_{\omega\in\{0,1\}^3\setminus\{0\}}q(x+\omega_1h_1+\omega_2h_2+\omega_3h_3).
\end{equation}
This suggests a trivial local correction algorithm for the $99\%$ regime. Namely, we can sample uniformly at random $h_1,h_2,h_3\in\F_2^n$, and sum over the outputs of the average-case algorithm $\ALG$ on the seven points in the RHS of~\cref{eq:quad}. Since each of the points (in isolation) is uniformly distributed, by the union bound we obtain $q(x)$ with probability at least $0.93$ for every $x\in\F_2^n$.

Unfortunately, in the $1\%$ regime the naive approach above breaks down. Indeed, note that if $\ALG$ is only correct on the set $\{x\in\F_2^n \;:\; x_1=0\}$, then outside this set any decomposition of the form of ~\cref{eq:quad} must contain a point on which $\ALG$ is incorrect. Instead, we will attempt to find cubes whose seven queried vertices all belong to the set of inputs on which $\ALG$ is correct.

Towards this end, denote the set of good inputs by $A= \{x\in\F_2^n:\Pr[\ALG(x)=q(x)]\geq\alpha/2\}$, and note that $A$ has density at least $\alpha/2$. The quadratic Bogolyubov theorem asserts that $A+A+A$ contains a non-empty quadratic variety~$W$ of complexity $\poly(1/\alpha)$ such that for every $w\in W$, there exist $a_1, \dots, a_7 \in A$ satisfying $w=\sum_i a_i$ and that for every quadratic polynomial $q: \F_2^n \to \F_2$, it holds that $q(w) = \sum_i q(a_i)$. Furthermore, its algorithmic version (\cref{thm:QBogoAlgo}) provides us with an explicit description of this decomposition.

Similarly to the linear setting, by a careful use of amplitude amplification, we can obtain a uniform quantum algorithm that makes $O(n^{5/2})$ queries to verify an evaluation of a quadratic map, viewed as $n$ evaluations of quadratic forms $x^T M_i x$, which enables us to amplify the success probability of the decoding (see \cref{sec:quadtools}). Hence, we can locally correct any point in the quadratic variety $W$ with high probability.

The remaining challenges are to locally correct vectors that lie outside of $W$ and to obtain the required access to $W$ without making too many queries to the good-input set.

\subsubsection*{Algorithmic quadratic tessellation lemma}
Suppose $x \in \F_2^n \setminus W$. We would like to find a sparse shift $s$ such that $x+s\in W$, then compute $q(s)$ directly, and locally correctly $x+s$ as above. In the linear setting this is easy, as by performing Gaussian elimination we can express the linear constraints of $V$ in row echelon form and choose $s$ to be supported on the pivot coordinates. Unfortunately, this linear-algebraic argument does not hold for quadratic varieties.

%\sasha{New:}
For the quadratic variety $W$, we assume access to (probabilistic) oracles to $r=O(1)$ quadratic polynomials defining $W$. A simple shift argument allows us to assume that $x=0$ without loss of generality. The problem then reduces to finding a sparse vector $s\in W$. By Warning’s second theorem, a non-empty variety defined by a constant number of constant-degree polynomials has constant density. Then sampling uniformly at random finds a root $y\in W$ in a constant number of trials in expectation. Moreover, by concentration bounds, $\|y\|_0\leq 3n/4$ with high probability, where $\|y\|_0$ denotes the Hamming weight of~$y$.

We now set to zero all variables whose coordinates in $y$ are zeros, thus, restricting the system of polynomials defining $W$ to the support of $y$. The resulting polynomials still have degree at most two, and their set of common zeros remains non-empty, as witnessed by $y$. We then sample uniformly from this restricted coordinate subspace, seeking a new root $y'$ with smaller support. Again, Warning’s second theorem guarantees a constant fraction of roots, so after a constant number of samples we obtain $y' \in W$ such that $\|y'\|_0\leq3/4 \cdot\|y\|_0$. 

Repeating this procedure reduces the support by a constant factor at each step. After $O(\log n)$ steps, we obtain a vector $s\in W$ of constant sparsity $\|s\|_0=O(1)$.

\subsubsection*{Implicit quadratic Goldreich--Levin theorem}
Finally, while in the linear setting, we could learn the linear subspace using $\poly\log(n)$ queries via the quantum Goldreich--Levin theorem, in the quadratic setting, for information-theoretic reasons (see \cite{APFR}), learning quadratic varieties requires $\Omega(n)$ quantum queries. Since each query to the good-input set entails invoking the average-case algorithm and verifying its output, this is prohibitively expensive in our setting. To overcome this, rather than explicitly learning the quadratic variety, we provide an efficient quantum algorithm for \emph{querying} large quadratic Fourier coefficients of a function~$f$.

More precisely, given quantum query access to a 1-bounded function $f:\F_2^n\to\C$, our algorithm makes $\widetilde{O}_\eps(1)$ queries and runs in time $n^{\omega+o(1)}$, outputting the description of a quantum oracle algorithm $\Ocal^f$ for a quadratic polynomial $q:\F_2^n\to\F_2$ satisfying
$$\big|\E_{x\in\F_2^n}f(x)(-1)^{q(x)}\big| \geq \max_{\text{$p$ quadratic}} \big|\E_{x\in\F_2^n}f(x)(-1)^{p(x)}\big|-\eps$$
with high probability.
Moreover, each evaluation $q(x)$ by the oracle machine $\Ocal^f$ requires only $\widetilde{O}_\eps(1)$ quantum queries to $f$ and $n^{\omega+o(1)}$ time.
In particular, we obtain access to a nearly optimal quadratic Fourier correlator without explicitly recovering its coefficients.

Our algorithm builds on the stabilizer bootstrapping framework of Chen, Gong, Ye, and Zhang~\cite{ChenGYZ25}, and its application to the quadratic Goldreich--Levin problem~\cite{APFR}, but circumvents the query-complexity bottleneck of explicitly learning a quadratic phase $(-1)^q$.
A crucial idea is to work instead with \emph{stabilizer states}, which generalize quadratic phase functions and arise naturally as extremizers of the $U^3$ norm under $L^2$ normalization.
More precisely, a function $\phi:\F_2^n\to\C$ is a stabilizer state if
$\|\phi\|_{U^3}=\|\phi\|_2=1$.

Although our goal is to recover quadratic phases, the broader class of stabilizer states admits a particularly useful algebraic description in terms of \emph{Lagrangian subspaces}:
maximal subspaces $L\leq\F_2^{2n}$ that are self-orthogonal with respect to the symplectic inner product.
Indeed, a function $\phi$ is a stabilizer state if and only if
\begin{equation*}
|\widehat{\Delta_a\phi}(b)|=\mathbf{1}_L(a,b)
\qquad\text{for all }(a,b)\in\F_2^{2n},
\end{equation*}
for some Lagrangian $L=\Lcal(\phi)\leq\F_2^{2n}$.
(Equivalently, $\phi$ is a simultaneous eigenstate of the Weyl operators $W(a,b)$ with $(a,b)\in L$.)
Moreover, if a function~$f$ has high correlation with~$\phi$, then the large Fourier coefficients $\widehat{\Delta_a f}(b)$ of its multiplicative derivatives are biased towards the Lagrangian $\Lcal(\phi)$.

A key observation is that, using $O(1)$ quantum queries to~$f$, we can efficiently sample from a distribution~$Q_f$ on pairs $(a,b)\in \F_2^{2n}$ which is closely connected to the value $|\widehat{\Delta_af}(b)|$.
We call~$Q_f$ the \emph{convoluted distribution} of~$f$, and it is defined as the self convolution of $P_f(a,b) := |\widehat{\Delta_af}(b)|^2/(2^n \|f\|_2^4)$.
In particular,~$Q_f$ is biased towards the Lagrangian of a stabilizer state~$\phi$ that correlates well with~$f$.
This connection between quantum sampling and the symplectic structure of stabilizer states is the driving force behind our algorithm.

As in~\cite{ChenGYZ25,APFR}, our algorithm is designed to recover every stabilizer state~$\phi$ that has both significant correlation $|\langle f,\phi\rangle|\geq\tau$ and is an \emph{approximate local maximizer} of this correlation, meaning that
\begin{equation*}
|\langle f,\phi\rangle|^2 \geq \gamma \max_{\substack{\phi'\in\Stab(\F_2^n)\\ |\langle\phi,\phi'\rangle|^2=1/2}} |\langle f,\phi'\rangle|^2,
\end{equation*}
for some $\tau>0$ and $1/2<\gamma\leq1$.
% It follows from the analysis of this algorithm (or its predecessors) that there exist at most $((\gamma-1/2)\tau)^{-O(\log (1/\tau))}$ such stabilizer states.

Fix an arbitrary, unknown stabilizer state~$\phi$ satisfying these conditions, and let $L=\Lcal(\phi)$.
Our first step is to ``regularize'' the input function~$f$ through a sequence of random projections onto eigenspaces of Weyl operators, chosen iteratively using the convoluted distribution.
With non-trivial probability, this procedure produces a function~$g$ that preserves the correlation with~$\phi$, and whose large derivative-Fourier coefficients \emph{robustly generate}~$L$.
Informally, this means that even after discarding a small fraction of these coefficients, the remaining ones still span the entire Lagrangian, making its reconstruction possible.

The main technical contribution of our algorithm is to exploit this property to construct an \emph{implicit representation} of $L$, without explicitly learning the entire subspace.
Indeed, a Lagrangian can be written as
$$L=\{(x,Mx+h) \mid x\in V,\ h\in V^\perp\},$$
where $V\leq\F_2^n$ is the projection of~$L$ onto its first~$n$ coordinates and~$M$ is a self-adjoint linear map.
Learning~$L$ explicitly would require recovering $\Theta(n^2)$ bits of information, which is impossible using a constant number of quantum queries.
However, the correlation bound $|\langle f,\phi\rangle|\geq\tau$ implies that~$V$ has codimension $O(\log(1/\tau))$, and hence both~$V$ and each individual fibre $Mx+V^\perp$ can be specified using only $O_\tau(n)$ bits.

Our approach is then to learn~$V$ explicitly while constructing an efficient oracle for the fibre map
$x\in V\mapsto\{y\in\F_2^n \mid (x,y)\in L\}$.
To achieve this, we combine sampling from the convoluted distribution with the quantum Goldreich--Levin algorithm and a robust version of Bogolyubov's lemma.
Roughly speaking, these ingredients allow us to identify a large subspace of~$V$ and efficiently lift its elements to corresponding points in~$L$, using additive decompositions into vectors associated with large derivative-Fourier coefficients.
We then recover the remaining directions of~$V$ through additional samples from the convoluted distribution.
The resulting implicit learning algorithm uses only $\poly((\gamma-1/2)^{-1}\tau^{-1})$ queries to~$g$ and runs in time $n^{\omega+o(1)}$.
This is the central ingredient that allows us to bypass the query lower bound for explicit learning.

Having obtained an oracle for $L$, we next reconstruct the original stabilizer state $\phi$.
This essentially amounts to integrating the bilinear form associated with~$L$ into a non-classical quadratic phase, identifying the affine subspace on which~$\phi$ is supported, and recovering its remaining linear phase using an implicit version of the classical Goldreich--Levin algorithm.
Altogether, this yields an efficient quantum oracle machine for $\phi$ with probability at least
$$p=((\gamma-1/2)\tau)^{O(\log(1/\tau))}.$$
Since this success guarantee applies to every fixed stabilizer state satisfying the correlation and local maximality conditions, it implies that there can be at most~$1/p$ such states.
Thus, by repeating the entire procedure $O(p^{-1}\log(1/p))$ times, we obtain, with high probability, a list of oracle machines containing every such stabilizer state.

Finally, we convert each stabilizer state obtained into a global quadratic phase~$(-1)^q$, by replacing its possibly non-classical quadratic phase with a classical one and extending it from its supporting affine subspace to the whole of~$\F_2^n$.
This can be done while preserving a suitable fraction of its correlation with~$f$.
We then estimate the correlations of all the resulting quadratic phases and select one attaining the highest estimate.
By choosing $\tau=\Theta(\eps)$ and $\gamma=1/2+\Theta(\eps^2)$, our analysis guarantees that the resulting quadratic phase is an optimal quadratic correlator for~$f$ up to additive error~$\eps$, with high probability.
The details are given in \Cref{sec:QGL}.

\section{Preliminaries: Quadratic varieties, rank and uniformity norms}\label{sec:quadtools}
An \emph{affine subspace} $V\subseteq \F_2^n$ of codimension~$d_1$ is a set of the form
$$V = \big\{x\in \F_2^n:\: \ell_i(x) = a_i \text{ for all } i\in [d_1]\big\},$$
where $a_i\in \F_2$ and the $\ell_i: \F_2^n \to \F_2$ are linearly independent linear functions.
A \emph{quadratic variety} $W\subseteq \F_2^n$ of complexity $(d_1, d_2)$ is a set of the form
$$W = \big\{x\in V:\: q_j(x) = b_j \text{ for all } j\in [d_2]\big\},$$
where~$V$ is an affine subspace of codimension~$d_1$, $b_j \in \F_2$ and the $q_j: V \to \F_2$ are quadratic functions whose ``quadratic parts'' are linearly independent, that is,
$$\lambda_0 + \lambda_1q_1 + \dots + \lambda_{d_2}q_{d_2}$$
is not a linear function for any $(\lambda_0, \lambda_1, \dots, \lambda_{d_2}) \neq \mathbf{0}$.
We say a quadratic variety $W\subseteq \F_2^n$ has complexity at most~$d$ if the complexity of $W$ is $(d_1, d_2)$ for some $d_1, d_2\leq d$.
% The \emph{rank} of the quadratic variety~$W$ is defined by
% $$\rk(W) = \min_{(\lambda_1, \dots, \lambda_{d_2}) \in \F_2^{d_2}\setminus \{\mathbf{0}\}} \rk_{V_0}(\lambda_1 q_1 + \dots + \lambda_{d_2} q_{d_2}),$$
% where $V_0 = V-V$ and $\rk_{V_0}(q)$ is the rank of the symmetric bilinear form on $V_0\times V_0$ associated with~$q$ (which is given by $(u, v) \mapsto \partial_u \partial_v q$).

Let $V\subseteq \F_2^n$ be an affine subspace, and let $V_0 := V+V$ be its associated linear subspace.
A quadratic function $q: V \to \F_2$ defined on~$V$ naturally gives rise to a symmetric bilinear form $B_q: V_0 \times V_0 \to \F_2$ defined by
\begin{equation} \label{eq:bilinear_def}
    B_q(u, v) := \partial_u \partial_v q(x) = q(x+u+v) + q(x+u) + q(x+v) + q(x),
\end{equation}
where $x\in V$ is an arbitrary element.
Since
$$\partial_u \partial_v q(y) + \partial_u \partial_v q(x) = \partial_{y+x} \partial_u \partial_v q(x) = 0$$
for all $u, v\in V_0$ and all $x, y\in V$, the form defined by \cref{eq:bilinear_def} does not depend on the choice of element $x\in V$.

\begin{definition}[Rank]
    The \emph{rank} of~$q$ on~$V$, denoted $\rk_{V}(q)$, is the rank of its associated bilinear form~$B_q$ on $V_0 = V+V$.
    If $W\subseteq V$ is a quadratic variety given by
    $$W = \big\{x\in V:\: q_j(x) = b_j \text{ for all } j\in [d]\big\},$$
    then its rank is defined by
    $$\rk(W) = \min_{(\lambda_1, \dots, \lambda_d) \in \F_2^d\setminus \{\mathbf{0}\}} \rk_V(\lambda_1 q_1 + \dots + \lambda_d q_d).$$
\end{definition}

The following easy claim shows that translating a quadratic variety maintains all of its important properties.

\begin{claim}[Translates]
    If $W \subseteq \F_2^n$ is a quadratic variety, then for all $x_0 \in \F_2^n$ the set $x_0+W$ is a quadratic variety with the same codimension and the same rank as~$W$.
\end{claim}

% Note that, by completing the Gowers cube, whenever the seven points
% $$x_0+x_1,\, x_0+x_2,\, x_0+x_3,\, x_0+x_1+x_2,\, x_0+x_1+x_3,\, x_0+x_2+x_3,\, x_0+x_1+x_2+x_3$$
% belong to a quadratic variety, so does the eighth point~$x_0$.

To conclude this section, recall the definition of the Gowers uniformity norms \cite{Gowers.1998}.
\begin{definition}[Gowers $U^2$ and $U^3$ norms]\label{def:u3}
Given $f:G\rightarrow\C$, define
\[\|f\|_{U^2}^4
=\E_{x,h_1,h_2\in G}
\prod_{\epsilon\in\{0,1\}^2}
\calC^{|\epsilon|}f(x+\epsilon\cdot h),\]
and
\[\|f\|_{U^3}^8
=\E_{x,h_1,h_2,h_3\in G}
\prod_{\epsilon\in\{0,1\}^3}
\calC^{|\epsilon|}f(x+\epsilon\cdot h),\]
where $\calC f=\overline f$ and
$\epsilon\cdot h$ denotes the standard dot product.
\end{definition}

It is well known, and follows from a Cauchy-Schwarz argument, that $\|f\|_{U^2}\leq \|f\|_{U^3}$.

Following Prendiville \cite{Prendiville.2024} and \cite{Sheats.2025}, we also define the $U^3$ norm relative to a quadratic variety $W\subseteq \F_2^n$.

\begin{definition}[Local Gowers $U^3$ norm]\label{def:locu3}
For a non-empty quadratic variety $W\subseteq G$ and a function
$f:W\to\C$, define
\[\|f\|_{U^3(W)}=
\frac{\|f\one_W\|_{U^3}}{\|\one_W\|_{U^3}},\]
where $f\one_W$ denotes the extension of $f$ by zero on
$G\setminus W$.
\end{definition}

Note that in general this is different from the $U^3(V)$ norm defined by Green and Tao in \cite{Green.2012} (see Appendix \ref{app:regapproach}). However, since every affine subspace~$V$ is also a quadratic variety, in the case $W=V$ the two coincide, and we have
$\|f\|_{U^2(V)} \leq \|f\|_{U^3(V)}$.

% \begin{claim}
%     Let $A, B\in \F_2^{n\times n}$ be matrices satisfying $A+A^T = B+B^T$ and whose diagonals are equal.
%     Then $x^TAx = x^TBx$ for all $x\in \F_2^n$.
% \end{claim}

% (This claim is trivial for~$p$ odd, but not so much for $p=2$.)

\section{The quadratic Bogolyubov theorem}\label{sec:bogproof}
Our goal is to prove the following theorem (see Theorem \ref{thm:QBogo} in the introduction).

\begin{theorem}[Quadratic Bogolyubov]
    If $A\subseteq \F_2^n$ has density at least $\alpha>0$, then $A+A+A$ contains a quadratic variety~$W$ of codimension $\poly(1/\alpha)$ such that the following holds:
    for every $x\in W$, there exist $a_1, \dots, a_7 \in A$ such that $x=a_1+a_2+a_3+a_4+a_5+a_6+a_7$ and
    $$q(x) = q(a_1) +q(a_2) +q(a_3) +q(a_4) +q(a_5) +q(a_6) +q(a_7)$$
    for every quadratic polynomial $q: \F_2^n \to \F_2$.
\end{theorem}

This theorem follows easily from the stronger result below, which we will prove first.

\begin{theorem}[Robust quadratic Bogolyubov] \label{thm:robust_QBogo}
    If $A\subseteq \F_2^n$ has density at least $\alpha>0$, then there exists a quadratic variety $W \subseteq A+A+A$ of codimension $\poly(1/\alpha)$ such that the following holds:
    for every $x_0 \in W$, we have
    $$\E_{x_1, x_2, x_3\in \F_2^n} \prod_{\omega\in \{0,1\}^3 \setminus\{\mathbf{0}\}} \one_{A\cap W}(x_0 + \omega_1x_1 + \omega_2x_2 + \omega_3x_3) \geq 2^{-\poly(1/\alpha)}.$$
\end{theorem}

In order to prove Theorem \ref{thm:robust_QBogo}, we will need the following relative inverse theorem for the relative $U^3$ norm, which is a slight rephrasing of Prendiville's result in \cite{Prendiville.2024}. This will allow us to pass from large relative $U^3$ norm to correlation with a quadratic phase on the ambient affine subspace of $W$.

\begin{theorem}[Relative $U^3$ inverse theorem] \label{thm:relative_U3}
    There exist constants $C_0, k_0 \geq 1$ such that the following holds for all $\eps \in (0, 1/2]$ and $d_1, d_2 \in \N$.
    Suppose $W$ is a quadratic variety of complexity $(d_1, d_2)$ and rank $\rk(W) \geq C_0 (d_2 + \log(1/\eps))$.
    Then, for every bounded function $f: W \to [-1, 1]$ satisfying $\|f\|_{U^3(W)} \geq \eps$, there exists a quadratic function $q: V \to \F_2$ such that
    $$\big|\E_{x\in W} f(x) (-1)^{q(x)}\big| \geq \eps^{k_0}.$$
\end{theorem}

The proof strategy will then be as follows. We shall apply Theorem \ref{thm:relative_U3} repeatedly, starting with the trivial variety $W=\F_2^n$, until we arrive at a high-rank quadratic variety of bounded codimension, on which $A$ is dense and relative to which it is uniform in the local $U^3$ sense (see Theorem \ref{thm:regularisation} below). In order to establish the conclusion of Theorem \ref{thm:robust_QBogo}, we then need to count configurations of the form $x_0 + \omega_1x_1 + \omega_2x_2 + \omega_3x_3$, for $\omega\in \{0,1\}^3\setminus\{\mathbf{0}\}$, contained in $A\cap W$. This will be achieved by the following local counting lemma. In order to simplify the notation, we define the multilinear operator $\Lambda$ acting on functions $f_1, \dots, f_7: \F_2^n \to \R$ by
$$\Lambda(f_1, \dots, f_7) = \E_{x_1, x_2, x_3\in \F_2^n} f_1(x_1) f_2(x_2) f_3(x_3) f_4(x_1+x_2) f_5(x_1+x_3) f_6(x_2+x_3) f_7(x_1+x_2+x_3).$$
If the seven functions are all equal, we write $\Lambda(f) := \Lambda(f, \dots, f)$. 

\begin{proposition}[Relative counting lemma] \label{prop:relative_counting}
    There exists a constant $C>0$ such that the following holds.
    Let $0< \eps \leq 1/2$, $d\in \N$, and let $W_0 \subseteq \F_2^n$ be a quadratic variety that contains~$0$, has complexity $(0, d)$ and rank $\rk(W_0) \geq C(d+\log(1/\eps))$.
    Then, for any bounded functions $f_1, \dots, f_7: \F_2^n \to [-1, 1]$ supported on~$W_0$, we have
    $$|\Lambda(f_1, \dots, f_7)| \leq \Big(\min_{i\in [7]} \|f_i\|_{U^3(W_0)} + \eps\Big) \Lambda(\one_{W_0}).$$
\end{proposition}

We shall also need the following standard estimate for the number of punctured 3-cubes in high-rank quadratic varieties.

\begin{lemma}[Counting punctured 3-cubes in quadratic varieties]\label{lem:counting_bound}
    Let $W \subseteq \F_2^n$ be a quadratic variety of complexity $(d_1, d_2)$. Then for all $x_0\in \F_2^n$, 
    \[\big|\Lambda(\one_{x_0+W})-2^{-3d_1-6d_2}\big|\leq 2^{-3d_1-\rk(W)/2}\]
    if $x_0\in W$, and $\Lambda(\one_{x_0+W})=0$ otherwise.
\end{lemma}

The proofs of Proposition \ref{prop:relative_counting} and Lemma \ref{lem:counting_bound} are relegated to \Cref{app:counting}.

\subsection{Density increment over quadratic varieties}

For a quadratic variety~$W$ and a set $A \subseteq \F_2^n$, denote the \emph{relative density} of~$A$ in~$W$ by $\delta_W(A) := |A\cap W|/|W|$.
Define the \emph{quadratic bias} of $A$ relative to $W$ by
\[
\beta_W(A)
:=
\bigl\|\one_{A\cap W}-\delta_W(A)\one_W\bigr\|_{U^3(W)}.
\]
We say that $A$ is \emph{$\eps$-quadratically uniform on $W$} if $\beta_W(A)\le \eps$.

This subsection is devoted to the proof of the following result, which shows that for any set $A \subseteq \F_2^n$, there is a large, high-rank quadratic variety $W$ on which $A$ has at least its ambient density, and on which $A$ is quadratically uniform.

\begin{theorem}[Quadratic uniformity via density increment] \label{thm:regularisation}
    Let $\eps > 0$ and let~$C_0$ be the constant from Theorem~\ref{thm:relative_U3}.
    Then, for any $C\geq C_0$ and any set $A\subseteq \F_2^n$, there exists a quadratic variety $W \subseteq \F_2^n$ of complexity $(d_1, d_2)$ with
    $$d_1+ d_2 \leq C\poly(1/\eps) \quad \text{and} \quad \rk(W) \geq C (d_2 + \log(1/\eps))$$
    such that
    $$\delta_W(A) \geq |A|/2^n \quad \text{and} \quad \beta_W(A) \leq \eps.$$
    % $$\delta_W(A) \geq |A|/2^n \quad \text{and} \quad \|\one_{A\cap W} - \delta_W(A) \one_W\|_{U^3(W)} \leq \eps.$$
\end{theorem}

We start with an easy lemma that shows how correlation with a quadratic function implies density increment on a quadratic level set.

\begin{lemma}[Density increment] \label{lem:density}
    Suppose $A, W \subseteq \F_2^n$ are sets satisfying
    $$|A\cap W| \geq \delta|W| \quad \text{and} \quad \big|\E_{x\in W} (\one_A(x)-\delta) (-1)^{q(x)}\big| \geq \gamma.$$
    Then, there exists $b\in \F_2$ such that the set $W_b := \{x\in W:\: q(x) = b\}$ satisfies
    $$\frac{|A\cap W_b|}{|W_b|} \geq \delta + \frac{\gamma}{4} \frac{|W|}{|W_b|}.$$
\end{lemma}

\begin{proof}
We have that
$$\sum_{b\in \F_2} \E_{x\in W} (\one_A(x) -\delta) \one\{q(x)=b\} = \E_{x\in W} (\one_A(x) -\delta) \geq 0$$
and
\begin{align*}
    \sum_{b\in \F_2} \big|\E_{x\in W} (\one_A(x) -\delta) \one\{q(x)=b\} \big|
    &\geq \bigg|\sum_{b\in \F_2} \E_{x\in W} (\one_A(x) -\delta) (-1)^b \one\{q(x)=b\} \bigg| \\
    &= \big|\E_{x\in W} (\one_A(x) -\delta) (-1)^{q(x)} \big| \geq \gamma.
\end{align*}
Denote $B := \big\{b\in \F_2:\: \E_{x\in W} (\one_A(x) -\delta) \one\{q(x)=b\} \geq 0\big\}$.
Summing the two inequalities above, we obtain
$$\sum_{b\in B} 2 \cdot \E_{x\in W} (\one_A(x) -\delta) \one\{q(x)=b\} \geq \gamma,$$
which is equivalent to
$$\sum_{b\in B} \frac{|W_b|}{|W|} \E_{x\in W_b} (\one_A(x) -\delta) \geq \frac{\gamma}{2}.$$
Since $|B| \leq 2$, we obtain the result by averaging.
\end{proof}

The next result shows that we can efficiently ``regularise'' a quadratic variety while maintaining the relative density of some given set~$A$.

\begin{lemma}[Regularisation step] \label{lem:regularisation}
    Let $W \subseteq \F_2^n$ be a quadratic variety of complexity $(d_1, d_2)$, and let $C, K \geq 0$.
    Then, for any set $A \subseteq \F_2^n$, there exists a quadratic variety $W'$ of complexity $(d_1', d_2')$ with the following properties:
    \begin{itemize}
        \item[$(i)$] $d_2' \leq d_2$ and $d_1' \leq d_1 + C(d_2-d_2') (d_2+K)$;
        \item[$(ii)$] $\rk(W') \geq C(d_2+K)$;
        \item[$(iii)$] $\delta_{W'}(A) \geq \delta_W(A)$.
    \end{itemize}
\end{lemma}

\begin{proof}
We proceed in steps, starting from $W^{(0)} = W$, where at each step $s\geq 0$ we have a quadratic variety $W^{(s)} \subseteq W$ of complexity $(d_1^{(s)}, d_2^{(s)})$ satisfying
\begin{equation} \label{eq:condition_s}
    d_2^{(s)} \leq d_2-s, \quad d_1^{(s)} \leq d_1 + sC(d_2+K) \quad \text{and} \quad \delta_{W^{(s)}}(A) \geq \delta_W(A).
\end{equation}
If at some step~$s$ we have $\rk(W^{(s)}) \geq C(d_2+K)$, we stop and return $W' = W^{(s)}$.
It then suffices to show that, if $\rk(W^{(s)}) < C(d_2+K)$, then we can find some quadratic variety $W^{(s+1)} \subset W^{(s)}$ satisfying the properties in~\eqref{eq:condition_s} with~$s$ substituted by~$s+1$.

Let $V^{(s)}$ be the affine subspace associated with~$W^{(s)}$, and denote $V_0^{(s)} = V^{(s)} +V^{(s)}$.
Write $q_1, \dots, q_{d_2^{(s)}}$ for the quadratic polynomials defining~$W^{(s)}$, and let $B_{q_i}: V_0^{(s)}\times V_0^{(s)} \to \F_2$ be the symmetric bilinear form associated with~$q_i$.
If $\rk(W^{(s)}) < C(d_2+K)$, then there exists some $(\lambda_1, \dots, \lambda_{d_2^{(s)}}) \neq \mathbf{0}$ such that the bilinear form
$$B^{(s)} := \sum_{j=1}^{d_2^{(s)}} \lambda_j B_{q_j}$$
has rank $r < C(d_2+K)$.
Up to relabeling the polynomials, we may assume that $\lambda_{d_2^{(s)}} \neq 0$.
Our goal is to ``replace'' the quadratic polynomial~$q_{d_2^{(s)}}$ by $r+1$ linear polynomials.
Towards this goal, we will first construct a quadratic polynomial $\tilde{q}: V^{(s)} \to \F_2$ such that $B_{\tilde{q}} = B^{(s)}$ and
\begin{equation} \label{eq:condition_qtilde}
    \tilde{q}(x+v) = \tilde{q}(x) \quad \text{for all $x \in V^{(s)}$ and $v\in \ker(B^{(s)})$.}
\end{equation}

Let $U \leq V^{(s)}_0$ be a complementary subspace of $\ker(B^{(s)})$, so that $V^{(s)}_0 = \ker(B^{(s)})\oplus U$, and let $u_1, \dots, u_r$ be a basis for~$U$.
Define the (non-symmetric) bilinear form $\beta: V_0^{(s)}\times V_0^{(s)} \to \F_2$ by
$$\beta(u_i, u_j) = \one\{i<j\}\, B^{(s)}(u_i, u_j) \quad \text{for $i,j \in [r]$,}$$
and $\beta(v, \cdot) \equiv \beta(\cdot, v) \equiv 0$ for $v\in \ker(B^{(s)})$.
For any fixed $t\in V^{(s)}$, the polynomial
$$\tilde{q}(x) := \beta(x+t,\, x+t)$$
then satisfies $B_{\tilde{q}} = B^{(s)}$ and $\tilde{q}(x+v) = \tilde{q}(x)$ whenever $v\in \ker(B^{(s)})$.

The condition $B_{\tilde{q}} = B^{(s)}$ implies that $\tilde{q} + \sum_{j=1}^{d_2^{(s)}} \lambda_j q_j$ is a linear polynomial, say~$\ell(\cdot)$.
Moreover, condition~\eqref{eq:condition_qtilde} implies that~$\tilde{q}$ is constant on cosets of $\ker(B^{(s)})$.
Letting $v_1, \dots, v_r \in V_0^{(s)}$ be a basis for $\ker(B^{(s)})^\perp$, we conclude that $q_{d_2^{(s)}}(x)$ is determined by the values of $q_i(x)$ with $i \leq d_2^{(s)}-1$, and the values of the linear functions~$\ell(x)$ and $v_j \cdot x$ for $j \leq r$.
The level sets of these $r+1$ linear functions partition $W^{(s)}$ into $2^{r+1}$ quadratic varieties of complexity $(d_1^{(s)}+r+1,\, d_2^{(s)}-1)$.
There must then be one of them (denoted~$W^{(s+1)}$) that satisfies $\delta_{W^{(s+1)}}(A) \geq \delta_{W^{(s)}}(A) \geq \delta_W(A)$, as wished.
\end{proof}

We are now ready to prove Theorem~\ref{thm:regularisation}.

\begin{proof}[Proof of Theorem~\ref{thm:regularisation}]
Let $C_0$ and $k_0$ be the constants promised by Theorem~\ref{thm:relative_U3}, and fix $C \geq C_0$ and $0 <\eps \leq 1/2$.
Using Lemma~\ref{lem:density} with $\gamma = \eps^{k_0}$ and Lemma~\ref{lem:regularisation} with $K = \log(1/\eps)$, we can construct a refining sequence of quadratic varieties
$$\F_2^n = W^{(0)} \supset W^{(1)} \supset \dots \supset W^{(t)}$$
for some integer~$t$, where each~$W^{(s)}$ has complexity $(d_1^{(s)}, d_2^{(s)})$ and satisfies:
\begin{itemize}
    \item[$(i)$] $d_2^{(s)} \leq s$ and $d_1^{(s)} \leq C s^3 + C s^2 \log(1/\eps)$;
    \item[$(ii)$] $\rk(W^{(s)}) \geq C (d_2^{(s)} + \log(1/\eps))$;
    \item[$(iii)$] $\delta_{W^{(s)}}(A) \geq |A|/2^n + s\gamma/4$.
\end{itemize}
The key observation is that the inequality
$$\big\|\one_{A\cap W^{(t)}} - \delta_{W^{(t)}}(A) \one_{W^{(t)}} \big\|_{U^3(W^{(t)})} \geq \eps$$
implies, by Theorem~\ref{thm:relative_U3}, that we can continue the refinement process above.
However, the last item implies that $t\leq 4/\gamma = \poly(1/\eps)$, and so within $\poly(1/\eps)$ steps this process must terminate with a quadratic variety $W = W^{(t)}$ that satisfies the theorem statement.
\end{proof}

\subsection{Proof of the Quadratic Bogolyubov theorem}

We will next use Theorem~\ref{thm:regularisation} and the relative counting lemma (Proposition~\ref{prop:relative_counting}) to prove the robust version of Quadratic Bogolyubov (Theorem~\ref{thm:robust_QBogo}).

\begin{proof}[Proof of Theorem~\ref{thm:robust_QBogo}]
Let $A\subseteq \F_2^n$ be a set of density~$\alpha$, and denote $\eps = \alpha^7/112$.
Let $C\geq C_0$ be a sufficiently large constant so that the conclusion of the relative counting lemma (Proposition~\ref{prop:relative_counting}) holds.
By Theorem~\ref{thm:regularisation}, we can find a quadratic variety~$W$ of complexity $(d_1, d_2)$ satisfying
$$d_1+ d_2 \leq C\poly(1/\alpha), \quad \rk(W) \geq C (d_2 + \log(1/\eps)), \quad \delta_W(A) \geq \alpha$$
and $\|\one_{A\cap W} - \delta_W(A) \one_W\|_{U^3(W)} \leq \eps$.
Let~$V$ be its associated affine subspace and $V_0 = V+V$.

Now take any $x_0 \in W$ and consider $W_0 := x_0+W = (x_0+W) \cap V_0$ as a quadratic variety of complexity $(0, d_2)$ inside the vector space~$V_0$.
Note that $0\in W_0$ and
$$\rk(W_0) = \rk(W) \geq C (d_2 + \log(1/\eps)),$$
so by Proposition~\ref{prop:relative_counting} we have
$$|\Lambda_{V_0}(f_1, \dots, f_7)| \leq \big(\|f_i\|_{U^3(W_0)} + \eps\big) \Lambda_{V_0}(\one_{W_0})$$
for all bounded functions $f_1, \dots, f_7: W_0 \to [-1, 1]$, where $i\in [7]$ and
$$\Lambda_{V_0}(f_1, \dots, f_7) = \E_{x_1, x_2, x_3\in V_0} f_1(x_1) f_2(x_2) f_3(x_3) f_4(x_1+x_2) f_5(x_1+x_3) f_6(x_2+x_3) f_7(x_1+x_2+x_3).$$
By the bound obtained in Lemma~\ref{lem:counting_bound}, we have that
$\Lambda_{V_0}(\one_{W_0}) \leq p^{-6d_2} + \eps p^{-6d_2}.$
Going back to the full space~$\F_2^n$, since $W_0 \subseteq V_0$, we have
$$\Lambda(f_1, \dots, f_7) = p^{-3d_1} \Lambda_{V_0}(f_1, \dots, f_7)$$
whenever all functions~$f_i$ are supported on~$W_0$.
We conclude that
\begin{align*}
    |\Lambda(f_1, \dots, f_7)| &\leq p^{-3d_1}\big(\|f_i\|_{U^3(W_0)} + \eps\big) \big(p^{-6d_2} + \eps p^{-6d_2}\big) \\
    &\leq (\|f_i\|_{U^3(W_0)} + 3\eps) p^{-3d_1 -6d_2}
\end{align*}
for all functions $f_1, \dots, f_7: W_0 \to [-1, 1]$ and $i\in [7]$.

The expression we wish to bound in the theorem statement is precisely $\Lambda(\one_{(A+x_0)\cap W_0})$.
Denote $\delta := \delta_W(A)$ for convenience, and recall that $\delta \geq \alpha$.
Note that, by translation invariance of the $U^3(\F_2^n)$ norm, we have
$$\|\one_{(A+x_0)\cap W_0} - \delta \one_{W_0}\|_{U^3(W_0)} = \|\one_{A\cap W} - \delta \one_W\|_{U^3(W)} \leq \eps.$$
Write $g_0 = \one_{(A+x_0)\cap W_0} - \delta \one_{W_0}$ and $g_1 = \delta \one_{W_0}$, so that $\|g_0\|_{U^3(W_0)} \leq \eps$ and $\one_{(A+x_0)\cap W_0} = g_0 + g_1$.
Expanding the expression
$$\Lambda(\one_{(A+x_0)\cap W_0}) - \Lambda(\delta \one_{W_0}) = \Lambda(g_0 + g_1) - \Lambda(g_1)$$
into a telescoping sum by multilinearity, we obtain
$$\Lambda\big((g_0+g_1)_{i\in [7]}\big) - \Lambda\big((g_1)_{i\in [7]}\big) = \sum_{j=1}^7 \Lambda\big((\one\{i\geq j\} g_0 + \one\{i\neq j\} g_1)_{i\in [7]}\big).$$
By the triangle inequality,
$$\big|\Lambda(\one_{(A+x_0)\cap W_0}) - \Lambda(\delta \one_{W_0})\big| \leq \sum_{j=1}^7 \big|\Lambda\big((\one\{i\geq j\} g_0 + \one\{i\neq j\} g_1)_{i\in [7]}\big)\big|.$$
% Expanding $\Lambda(\one_{(A+x_0)\cap W_0}) = \Lambda(g_0 + g_1)$ using multilinearity, we obtain a sum of~$2^7$ terms of the form $\Lambda(f_1, \dots, f_7)$, where $f_i \in \{g_0, g_1\}$ for each~$i$.
% By the triangle inequality,
% $$\big|\Lambda(\one_{(A+x_0)\cap W_0}) - \Lambda(g_1)\big| \leq \sum_{\omega \in \{0,1\}^7 \setminus\{\mathbf{1}\}} \big|\Lambda(g_{\omega_1}, g_{\omega_2}, \dots, g_{\omega_7})\big|.$$
Using the arguments in the previous paragraph, each of the terms in this last sum is bounded above by $(\|g_0\|_{U^3(W_0)} + 3\eps) p^{-3d_1 -6d_2} \leq 4\eps p^{-3d_1 -6d_2}$.
We conclude that
$$\Lambda(\one_{(A+x_0)\cap W_0}) \geq \Lambda(\delta \one_{W_0}) - 7 \cdot 4\eps p^{-3d_1 -6d_2}
= \delta^7 \Lambda(\one_{W_0}) - (\alpha^7/4) p^{-3d_1 -6d_2}.$$
By Lemma~\ref{lem:counting_bound}, we have $\Lambda(\one_{W_0}) \geq (1-\eps) p^{-3d_1-6d_2}$, and thus
$$\Lambda(\one_{(A+x_0)\cap W_0}) \geq \delta^7 (1-\eps) p^{-3d_1 -6d_2} - (\alpha^7/4) p^{-3d_1 -6d_2} \geq (\alpha^7/4) p^{-3d_1 -6d_2}.$$
The theorem then follows from our codimension bound $d_1+ d_2 \leq C\poly(1/\alpha)$.
\end{proof}

The first version of the quadratic Bogolyubov theorem follows easily from this last result.

\begin{proof}[Proof of Theorem~\ref{thm:QBogo}]
Let~$W$ be the quadratic variety given by Theorem~\ref{thm:robust_QBogo}, and take any $x_0 \in W$.
Then
$$\E_{x_1, x_2, x_3\in \F_2^n} \prod_{\omega\in \{0,1\}^3 \setminus\{\mathbf{0}\}} \one_{A\cap W}(x_0 + \omega_1x_1 + \omega_2x_2 + \omega_3x_3) \geq 2^{-\poly(1/\alpha)} > 0,$$
and so there exist $x_1, x_2, x_3 \in \F_2^n$ such that
$$x_0+x_1,\, x_0+x_2,\, x_0+x_3,\, x_0+x_1+x_2,\, x_0+x_1+x_3,\, x_0+x_2+x_3,\, x_0+x_1+x_2+x_3 \in A.$$
Fix such a tuple $(x_1, x_2, x_3)$, and denote
\begin{align*}
    &a_1 = x_0+x_1, \quad a_2 = x_0+x_2, \quad a_3 = x_0+x_3, \quad a_4 = x_0+x_1+x_2+x_3, \\
    &a_5 = x_0+x_1+x_2, \quad a_6 = x_0+x_1+x_3, \quad a_7 = x_0+x_2+x_3.
\end{align*}
Note that each~$a_i$ belongs to~$A$, and $x_0 = a_1+a_2+a_5 \in A+A+A$, from which we conclude that $W \subseteq A+A+A$.
Finally, for any quadratic polynomial $q: \F_2^n \to \F_2$, we can write
$$0 = \partial_{x_1} \partial_{x_2} \partial_{x_3} q(x_0) = \sum_{\omega\in \{0,1\}^3} q(x_0 + \omega_1x_1 + \omega_2x_2 + \omega_3x_3),$$
which can be rewritten as
$$q(x_0) = q(a_1) +q(a_2) +q(a_3) +q(a_4) +q(a_5) +q(a_6) +q(a_7),$$
finishing the proof.
\end{proof}

\subsection{An algorithmic version of the theorem}

We will use the following algorithmic version of our Quadratic Bogolyubov theorem.

% \begin{theorem}[Algorithmic Quadratic Bogolyubov] \label{thm:QBogoAlgo}
%     Let $\mathcal{A}$ be an oracle for a set $A\subseteq \F_2^n$ of density $\alpha>0$. There exists a pair of algorithms $(\mathcal{Q}, \mathcal{C})$ where $\mathcal{Q}$ is a quantum algorithm, and $\mathcal{C}$ is a (probabilistic) classical algorithm, $\mathcal{Q}$ runs in time $\tilde{O}(n^{\omega+o(1)})$, $\mathcal{C}$ runs in time $\widetilde{O}(n)$, and both algorithms make $\widetilde{O}(1)$ calls to $\mathcal{A}$.
    
%     The algorithm $\mathcal{Q}$ outputs quantum oracles for polynomials $q_1,\ldots,q_d\colon  \F_2^n \to \F_2$ of degree at most two defining a quadratic variety~$W$ of codimension $\poly(1/\alpha)$ such that the following holds. For every $x\in W$, the algorithm $\mathcal{C}$ with probability $0.9$ outputs $a_1, \dots, a_7 \in A$ such that 
%     $$q(x) = q(a_1) +q(a_2) +q(a_3) +q(a_4) +q(a_5) +q(a_6) +q(a_7)$$
%     for every quadratic polynomial $q: \F_2^n \to \F_2$.
% \end{theorem}

\begin{theorem}[Algorithmic Quadratic Bogolyubov] \label{thm:QBogoAlgo}
    Let $\mathcal{A}$ be an oracle for a set $A\subseteq \F_2^n$ of density $\alpha>0$.
    There exists a pair of algorithms $(\mathcal{Q}, \mathcal{C})$, where $\mathcal{Q}$ is a quantum algorithm and $\mathcal{C}$ is a (probabilistic) classical algorithm, satisfying the following properties:
    \begin{itemize}
        \item[(1)] $\mathcal{Q}$ outputs quantum oracles for $d=\poly(1/\alpha)$ polynomials $q_1,\ldots,q_d\colon  \F_2^n \to \F_2$ of degree at most two defining a quadratic variety
        $$W = \big\{x\in \F_2^n:\: q_j(x) = b_j \text{ for all } j\in [d]\big\}, \quad |W| \geq 2^{n-d}/2;$$
        % of size $|W| \geq 2^{-\poly(1/\alpha)} 2^n$.
        \item[(2)] For every $x\in W$, with probability $0.9$, the algorithm $\mathcal{C}$ outputs $a_1, \dots, a_7 \in A$ such that $x = a_1+ \dots +a_7$ and
        $$q(x) = q(a_1) +q(a_2) +q(a_3) +q(a_4) +q(a_5) +q(a_6) +q(a_7)$$
        for every quadratic polynomial $q: \F_2^n \to \F_2$;
        \item[(3)] $\mathcal{Q}$ and the quantum oracles run in time $\tilde{O}(n^{\omega+o(1)})$, $\mathcal{C}$ runs in time $\widetilde{O}(n)$, and all algorithms make $\widetilde{O}(1)$ calls to $\mathcal{A}$.
    \end{itemize}
\end{theorem}

\begin{proof}
    The proof follows the outline of the proof of \cref{thm:robust_QBogo}. We begin with $W=\F_2^n$, and maintain $W$ a non-empty quadratic variety of $\rk(W)\geq C(d_2+\log(1/\eps))$, and the polynomials defining $W$ are maintained as quantum oracles. We remark that given constant codimensions of all quadratic varieties, their sizes, and the sizes of their intersection with $A$ (i.e., $\delta_W(A)$) can always be estimated by random sampling. 

    We will need an implicit version of the quadratic Goldreich--Levin algorithm, which is given in \cref{thm:QGL} in the next section.
    Let $f=\one_{A\cap W} - \delta_W(A) \one_W$, and let $q$ be the quadratic obtained from \cref{thm:QGL} applied to $f$ with accuracy $\eps'=\eps^{k_0} 2^{-d_1-2d_2}/10$. We estimate by sampling $\gamma=|\E_{x\in W} (\one_A(x)-\delta) (-1)^{q(x)}\big|$ up to an additive error of $\eps^{k_0}/10$, and let $\gamma'$ denote the estimate.

    If $\gamma'\leq \eps^{k_0}/2$, we stop the algorithm. Indeed, by \cref{thm:relative_U3} applied to $f$, we conclude that in this case $\|f\|_{U^3(W)}\leq\eps$, giving us the desired quadratic variety.

    If $\gamma' > \eps^{k_0}/2$, then \cref{lem:density} gives us a $b\in\F_2$ such that $W\cap\{q=b\}$ has density increment of $\Omega(\eps^{k_0})$. Next we apply (the algorithmic version of) \cref{lem:regularisation} to increase the rank of the quadratic variety. 

   To algorithmize \cref{lem:regularisation}, we first brute force all $2^{d_2}$ bilinear forms $B=\sum_{j=1}^{d_2} \lambda_j B_{q_j}$, and estimate if their ranks are larger than $C(d_2+K)$. This estimation can be done by sampling $C(d_2+K)+O(1)$ random vectors $u_i$ and $v_i$, and computing the rank of the (constant-size) matrix whose $(i,j)$th entry is $B(u_i,v_j)$. If none of the bilinear forms has low rank, \cref{lem:regularisation} stops. If one of them has low rank, then the rest of the proof simply enumerates the $2^{r+1}$ quadratic varieties given by the level sets, and finds one with largest density of $A$. This, again, can be done by uniform sampling using membership in $V$.    

    The density increment of $\Omega(\eps^{k_0})$ guarantees that the algorithm will stop after $O(\eps^{-k_0})$ iterations.

    The classical algorithm $\mathcal{C}$ simply samples uniformly random $x_1,x_2,x_3$, and verifies that $x+\sum_{i \in S} x_i \in A$ for all $S\subseteq[3]$. After a constant number of trials, the algorithm succeeds with high probability. We remark that $\mathcal{C}$ does not need to verify membership in $W$, only in~$A$.

    Both algorithm perform only a constant number of oracle calls. The running time of the algorithm $\mathcal{Q}$ is dominated by the running time of the algorithm from \cref{thm:QGL}, and the running time of the algorithm $\mathcal{C}$ is dominated by random sampling of $x_i\in\F_2^n$.
\end{proof}

% \subsection{Remarks on Quadratic Bogolyubov}

% A more combinatorial way of stating our result is that every dense set $A\subseteq \F_p^n$ contains a perforated cube centered at every point of a large quadratic variety~$W$.

% The relative $U^3$-inverse theorem of Prendiville (\cref{thm:relative_U3}) has only been proved for odd~$p$, so for now our result does not hold over $\F_2^n$ (though some version of it should definitely be true in this setting as well).

% There are two different ways in which our quadratic Bogolyubov theorem might be the best possible.
% For instance, a large quadratic variety cannot be guaranteed to exist in (say) $A-A$, only in $A+A-A$.
% Also, it seems that the number~7 of terms is the minimum possible somehow.

\section{An implicit Quadratic Goldreich--Levin theorem}
\label{sec:QGL}

We now turn to the algorithmic task of finding quadratic polynomials that correlate with a given function having large $U^3$ norm.
Algorithms of this kind are known as \emph{quadratic Goldreich--Levin} (QGL) algorithms~\cite{Tulsiani.2014}, in analogy with the classical Goldreich--Levin algorithm for learning the large Fourier coefficients of a function.

A fundamental obstacle to using such algorithms in our setting is that a quadratic polynomial $q:\F_2^n\to\F_2$ has $\Theta(n^2)$ coefficients, and hence learning it explicitly requires $\Omega(n)$ quantum queries in general.
In our application, however, each query to the input function entails an expensive computation, involving a quantum verification procedure running in time $\widetilde{O}(n^{5/2})$.
Consequently, explicitly learning the quadratic polynomial would incur prohibitively large overhead, defeating the purpose of our worst-case to average-case reduction.

To overcome this obstacle, we abandon the requirement of learning the quadratic polynomial explicitly and instead seek an ``implicit representation'':
an efficient oracle algorithm that evaluates the polynomial on any given input, without ever reconstructing its coefficients.
We refer to this approach as \emph{implicit quadratic Goldreich--Levin}, inspired by the implicit Goldreich--Levin algorithm of De, Nadimpalli, and Servedio~\cite{DeNadimpalliServedio22}.
Before stating our main result, we formalize the notion of an implicit representation and the quantum query model in which our algorithms operate.

Let $g:\F_2^n\to\C$ be a function whose values can be represented using $d$ bits, and let $b(g(x))\in\F_2^d$ denote such a representation.
Quantum query access to $g$ is provided by a unitary $\cU_g$ implementing
\begin{equation} \label{eq:Ug}
    \cU_g:\: \ket{x}\ket{a} \mapsto \ket{x} \ket{a+b(g(x))} \quad \text{for all $x\in \F_2^n$, $a\in \F_2^d$.}
\end{equation}
For simplicity, we assume throughout that the functions queried can be represented with $O(1)$ bits of precision.
Allowing $d$ bits of precision incurs at most a $\poly(d)$-factor increase in the relevant complexity bounds.

Let $f$ and $g$ be functions over $\F_2^n$.
A quantum (respectively, probabilistic) algorithm $\Ocal$ with black-box access to $f$, denoted $\Ocal^f$, is called a \emph{quantum (probabilistic) oracle machine for $g$} if, for every input $x\in\F_2^n$, it outputs a value $\Ocal^f(x)$ satisfying
$$\Pr\big(\Ocal^f(x) = g(x)\big) \geq 2/3,$$
where the probability is over the internal randomness and measurement outcomes of $\Ocal^f$.
The \emph{query complexity} of the machine is the number of oracle calls to $f$ required for each evaluation, while its \emph{running time} is the number of elementary operations performed in the worst case, counting each oracle call as a single operation.
As usual, the success probability can be amplified by independent repetitions and majority vote.

We can now state the main result of this section.

\begin{theorem}[Quantum implicit QGL] \label{thm:QGL}
    Let $f: \F_2^n \to \C$ be a 1-bounded function and let $\eps>0$.
    There is a quantum algorithm that makes $\widetilde{O}_\eps(1)$ queries to~$f$ and, in $n^{\omega+o_\eps(1)}$ time, outputs with probability at least~$0.9$ the description of a quantum oracle machine~$\Ocal^f$ for a quadratic polynomial $q: \F_2^n \to \F_2$ that satisfies
    $$\big|\E_{x\in \F_2^n} f(x) (-1)^{q(x)} \big| \geq \max_{\text{$p$ quadratic}} \big|\E_{x\in \F_2^n} f(x) (-1)^{p(x)} \big| - \eps.$$
    Moreover, this oracle machine~$\Ocal^f$ has query complexity $\widetilde{O}_\eps(1)$ and time complexity $n^{\omega+o_\eps(1)}$.
\end{theorem}

Our proof builds on the stabilizer bootstrapping technique introduced by Chen, Gong, Ye, and Zhang~\cite{ChenGYZ25}, which was subsequently used to obtain an optimal quadratic Goldreich--Levin algorithm in~\cite{APFR}.
The main new ingredient is an implicit learning procedure for the Lagrangian subspaces associated with correlating stabilizer states, which allows us to circumvent the query-complexity bottleneck of explicit learning.
We begin by recalling the relevant concepts and notation from~\cite{APFR}.

\subsection{Preliminary definitions and outline}

Our algorithm will consider \emph{stabilizer states}, which generalize quadratic phase functions and arise naturally as extremizers of the $U^3$ norm under $L^2$ normalization.
More precisely, a function $\phi:\F_2^n\to\C$ is a stabilizer state if
$$\|\phi\|_{U^3}=\|\phi\|_2=1.$$
The class $\Stab(\F_2^n)$ of stabilizer states admits a useful algebraic description in terms of Lagrangian subspaces, as we recall below.
Proofs for all given facts concerning stabilizer states can be found in \cite[Section~2]{APFR}.

Recall that the standard \emph{symplectic inner product} on~$\F_2^{2n}$ is given by
$$[(a,b),\, (c,d)] := a\cdot d + b\cdot c \quad \text{for $(a,b),\, (c,d)\in \F_2^{2n}$.}$$
A subspace $U\leq \F_2^{2n}$ is \emph{isotropic} if $[u,v] = 0$ for all $u,v\in U$.
A \emph{Lagrangian subspace} is a maximal isotropic subspace, which then has dimension~$n$.

If~$\phi$ is a stabilizer state, its associated Lagrangian $\Lcal(\phi)$ is defined by
\begin{equation} \label{eq:phi-Lag}
|\widehat{\Delta_a\phi}(b)|=\mathbf{1}_{\Lcal(\phi)}(a,b)
\qquad\text{for all }(a,b)\in\F_2^{2n}.
\end{equation}
Note that this is equivalent to saying that~$\phi$ is a simultaneous eigenstate of the Weyl operators $W(a,b)$ with $(a,b)\in \Lcal(\phi)$.
As such, this identity characterizes the class of stabilizer states:
$\phi\in \Stab(\F_2^n)$ iff \eqref{eq:phi-Lag} holds for some Lagrangian subspace $\Lcal(\phi)\leq\F_2^{2n}$.

Let $g: \F_2^n \to \C$ be a function.
For $1/2<\gamma \leq 1$, we say that a stabilizer state $\phi\in \Stab(\F_2^n)$ is a \emph{$\gamma$-approximate local maximizer for~$g$} if it satisfies
\begin{equation*}
    |\langle g, \phi\rangle|^2
    \geq
    \gamma \max_{\substack{\phi'\in \Stab(\F_2^n),\\ |\langle\phi,\phi'\rangle|^2 = 1/2}} |\langle g, \phi'\rangle|^2.
\end{equation*}

There are two probability distributions obtained from~$g$ which will be important for us.
The first is the \emph{characteristic distribution} of~$g$, defined by
\begin{equation} \label{eq:characteristic}
    P_g(a, b) = \frac{|\widehat{\Delta_ag}(b)|^2}{2^n \|g\|_2^4} \quad \text{for $(a, b) \in \F_2^n \times \F_2^n$.}
\end{equation}
We note that this distribution is natural both from the perspective of quantum information and from that of additive combinatorics.
One can show that the characteristic distribution is biased towards Lagrangian subspaces of stabilizer states that correlates with~$g$:
\begin{equation} \label{eq:Lag_corr}
    P_g(\Lcal(\phi)) \geq \bigg(\frac{|\langle g, \phi\rangle|}{\|g\|_2}\bigg)^4
\end{equation}
holds for every stabilizer state~$\phi$.

The second important distribution is a smoother variant of~$P_g$, given by its self-convolution.
We call this the \emph{convoluted distribution} of~$g$, and denote it by~$Q_g$:
\begin{equation} \label{eq:convoluted}
    Q_g = P_g*P_g.
\end{equation}

Another important concept is that of the \emph{spectral set}, which we define by
$$\Spec(g) = \big\{(a, b)\in \F_2^n\times \F_2^n \mid |\widehat{\Delta_ag}(b)|^2 \geq 0.7 \|g\|_2^4 \big\}.$$
Intuitively, it is the set of all high derivative-Fourier coefficients of~$g$.
The next result, called the \emph{uncertainty principle}, implies that $\Spec(g)$ is isotropic;
it first appeared (with different notation) in \cite{GrossNezamiWalter21}.

\begin{lemma}[Uncertainty principle]
Let $g: \F_2^n \to \C$ be a function.
If $(a,b)$, $(c,d)\in \F_2^{2n}$ satisfy $[(a,b),\, (c,d)] = 1$, then
$$|\widehat{\Delta_ag}(b)|^2 + |\widehat{\Delta_cg}(d)|^2 \leq \|g\|_2^4.$$
\end{lemma}

We will need an implicit version of the classical Goldreich--Levin algorithm, which inspired our quadratic variant.
This theorem was proven by De, Nadimpalli, and Servedio \cite{DeNadimpalliServedio22} for Boolean-valued functions, but the proof extends to arbitrary 1-bounded complex-valued functions by a standard averaging procedure.

\begin{theorem}[Implicit Goldreich--Levin]
\label{thm:implicitGL}
Let $f:\F_2^n\to \C$ be a 1-bounded function, and let $\theta,\delta\in(0,1)$.
There is a randomized algorithm $\textsc{ImplicitGL}$ which, given oracle access to~$f$, makes $\poly(1/\theta)\log(1/\delta)$ queries to~$f$, runs in $n\poly(1/\theta) \log(1/\delta)$ time and outputs descriptions of $T\leq 4/\theta^2$ randomized oracle algorithms $\mathcal{O}_1^f,\ldots,\mathcal{O}_T^f$
with the following property.
With probability at least $1-\delta$, there exist pairwise distinct $\alpha_1, \ldots, \alpha_T\in\F_2^n$ such that:
\begin{enumerate}
    \item For every $i\in[T]$ and $x\in\F_2^n$,
    $\Pr[\mathcal{O}_i^f(x) = \alpha_i\cdot x] \geq 2/3$.
    Moreover, each evaluation of $\mathcal{O}_i^f$
    makes $\poly(1/\theta)$ queries to~$f$ and takes time $n\poly(1/\theta)$.
    \item For every $i\in[T]$, $|\widehat f(\alpha_i)|\geq\theta/2$.
    \item For every $\alpha\in\F_2^n$ satisfying $|\widehat f(\alpha)|\geq\theta$, there exists $i\in[T]$ such that $\alpha_i=\alpha$.
\end{enumerate}
\end{theorem}

The remainder of this section is organized as follows.
In \Cref{sec:sampling}, we introduce the quantum sampling procedures used throughout our algorithm.
In \Cref{sec:regular}, we regularize the input function~$f$ through a sequence of random projections, obtaining a function with stronger structural properties.
These properties are exploited in \Cref{sec:Lagrangian} to construct an implicit representation of the Lagrangian~$L$ associated with a stabilizer state that correlates well with~$f$.
In \Cref{sec:stab-query}, we use this representation to obtain an oracle for the correlating stabilizer state itself.
We then show, in \Cref{sec:quad-query}, how to convert this stabilizer state into a quadratic phase $(-1)^q$, while approximately preserving its correlation with~$f$.
Finally, in \Cref{sec:proof}, we combine these ingredients to complete the proof of \Cref{thm:implicitGL}.

\subsection{Algorithmic sampling} \label{sec:sampling}

Our implicit QGL algorithm will need to sample from various probability distributions associated with the input function.
This subsection shows how to do so efficiently.

Given a 1-bounded function $g: \F_2^n \to \C$, define the \emph{$g$-state} $\ket{\psi(g)}$ by\footnote{Recall that $\|g\|_2$ is defined using expectation rather than sum, which is why we need the pre-factor $2^{-n/2}$.}
\begin{equation*}
    \ket{\psi(g)} = \frac{1}{\sqrt{2^n}} \sum_{y\in \F_2^n} \frac{g(y)}{\|g\|_2} \ket{y}.
\end{equation*}
If~$g$ is $\{-1,1\}$-valued, this state can be easily prepared using a single query.
For more general functions, however, it might be expensive to generate~$\ket{\psi(g)}$ using queries to~$g$ without post-selection.
For this reason, we also define the \emph{weak $g$-state} $\ket{\psi^w(g)}$ by
\begin{equation} \label{eq:weak_state}
    \ket{\psi^w(g)} = \frac{1}{\sqrt{2^n}} \sum_{y\in \F_2^n} \ket{y} \big(\sqrt{1-|g(y)|^2} \ket{0} + g(y) \ket{1} \big).
\end{equation}
Note that $(I_{2^n} \otimes \ketbra{1}{1}) \ket{\psi^w(g)} = \|g\|_2 \ket{\psi(g)}$.
The next lemma shows that the weak $g$-state can be efficiently prepared using two queries to~$g$.

\begin{lemma}[Preparing weak states] \label{lem:weakprep}
    Let $g: \F_2^n \to \C$ be a 1-bounded function represented with~$d$ bits of precision.
    Then, we can prepare the weak $g$-state $\ket{\psi^w(g)}$ using two quantum queries to~$g$ and $O(n)+\poly(d)$ elementary gates.
\end{lemma}

\begin{proof}
We create a uniform superposition and query~$g$ into a $d$-qubit register, obtaining
$$\frac{1}{\sqrt{2^n}} \sum_{x\in \F_2^n} \ket{x} \ket{b(g(x))}$$
where $b(g(x))$ is a bitstring encoding $g(x)$.
Using the value register, perform a controlled phase on an ancilla such that
$$\ket{b(g(x))} \ket{0} \longmapsto \ket{b(g(x))} \big(\sqrt{1-|g(x)|^2} \ket{0} + g(x) \ket{1} \big).$$
This can be done using $\poly(d)$ elementary gates.
By applying a query to~$g$ again, we uncompute the value register and obtain the weak state $\ket{\psi^w(g)}$.
\end{proof}

The important technique of \emph{Fourier sampling} seeks to sample elements in~$\F_2^n$ from the probability distribution $p(y) = |\widehat{g}(y)|^2/\|g\|_2^2$.
This can be easily accomplished if we have access to the $g$-state $\ket{\psi(g)}$, as it suffices to measure $H^{\otimes n} \ket{\psi(g)}$ in the computational basis.
If we only have query access to~$g$, we can instead perform the same sampling scheme applied to the weak $g$-state $\ket{\psi^w(g)}$;
we call this the \emph{weak Fourier sampling}.

\begin{definition}[Weak Fourier sampling]
    Given a 1-bounded function~$g$, prepare the weak $g$-state $\ket{\psi^w(g)}$ and measure the first~$n$ qubits of $(H^{\otimes n} \otimes I)\ket{\psi^w(g)}$ in the computational basis.
    The associated probability distribution is called the \emph{weak Fourier distribution of~$g$}.
\end{definition}

This sampling scheme makes two quantum queries to~$g$ and uses $O(n)$ elementary quantum gates.
Note that, if we were to measure all $n+1$ qubits, we would obtain outcome $(y,1)$ with probability $|\widehat{g}(y)|^2$.
As such, the weak Fourier distribution samples each point $y\in \F_2^n$ with probability at least $|\widehat{g}(y)|^2$, which is the only property of this distribution we will need.

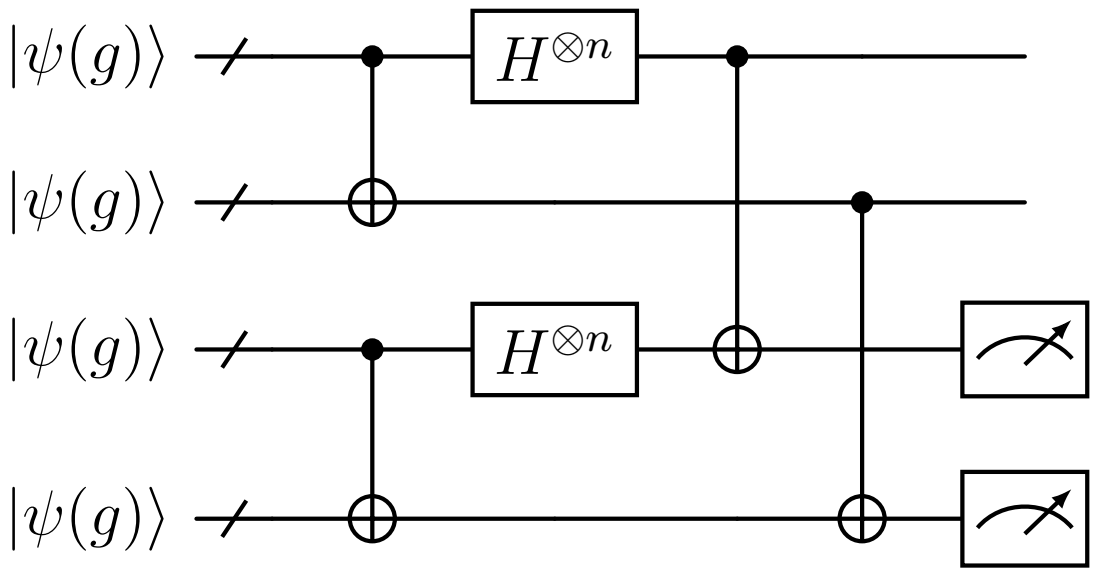
\begin{figure}[ht]
    \centering
    \begin{quantikz}
    \lstick{$\ket{\psi(g)}$} & \qwbundle{} & \ctrl{1} & \gate{H^{\otimes n}} & \ctrl{2} & & \\
    \lstick{$\ket{\psi(g)}$} & \qwbundle{} & \targ{} & & & \ctrl{2} & \\
    \lstick{$\ket{\psi(g)}$} & \qwbundle{} & \ctrl{1} & \gate{H^{\otimes n}} & \targ{} & & \meter{} \\
    \lstick{$\ket{\psi(g)}$} & \qwbundle{} & \targ{} & & & \targ{} & \meter{}
    \end{quantikz}
    \caption{Sampling from the convoluted distribution~$Q_g$.}
    \label{fig:conv}
\end{figure}

Finally, sampling from the convoluted distribution~$Q_g$ (defined in \cref{eq:convoluted}) can be done via Bell difference sampling on the state $\ket{\psi(g)}^{\otimes 4}$, as shown in \Cref{fig:conv}.
In this circuit, the CNOT gates are applied transversally.
One can check that the probability of obtaining outcome $(a,b)$ is precisely $Q_g(a,b)$.

\begin{figure}[ht]
    \centering
    \begin{quantikz}
    \lstick[2]{$\ket{\psi^w(g)}$} & \qwbundle{} & \ctrl{2} & \gate{H^{\otimes n}} & \ctrl{4} & & \\
     & & & & & & \rstick{\scriptsize 1} \\
    \lstick[2]{$\ket{\psi^w(g)}$} & \qwbundle{} & \targ{} & & & \ctrl{4} & \\
     & & & & & & \rstick{\scriptsize 2} \\
    \lstick[2]{$\ket{\psi^w(g)}$} & \qwbundle{} & \ctrl{2} & \gate{H^{\otimes n}} & \targ{} & & \meter{} \\
     & & & & & & \rstick{\scriptsize 3} \\
    \lstick[2]{$\ket{\psi^w(g)}$} & \qwbundle{} & \targ{} & & & \targ{} & \meter{} \\
     & & & & & & \rstick{\scriptsize 4}
    \end{quantikz}
    \caption{Sampling from the weak convoluted distribution~$\widetilde{Q}_g$.}
    \label{fig:weak_conv}
\end{figure}
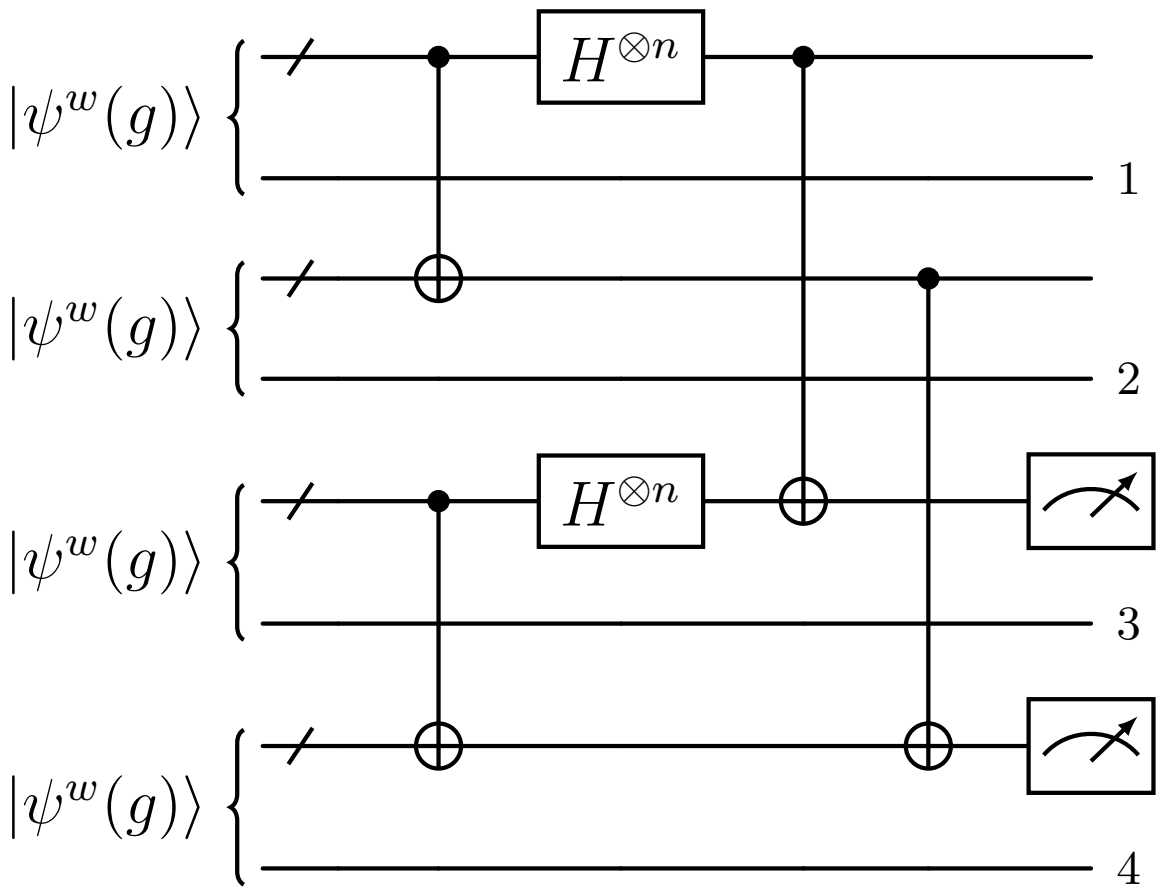

If we instead perform a similar operation but using the weak state $\ket{\psi^w(g)}^{\otimes 4}$, we obtain \emph{weak convoluted sampling}.
This is defined more precisely below:

\begin{definition}[Weak convoluted sampling]
    Given a 1-bounded function~$g$, prepare four copies of the weak $g$-state $\ket{\psi^w(g)}$ and apply the circuit in \Cref{fig:weak_conv}.
    The associated probability distribution is denoted~$\widetilde{Q}_g$ and called the \emph{weak convoluted distribution of~$g$}.
\end{definition}

Weak convoluted sampling can then be done using eight quantum queries to~$g$ and $O(n)$ elementary gates.
Note that, if we were to also measure the wires marked $1-4$, the probability of obtaining outcome $(a,b,1111)$ would be $\|g\|_2^8 Q_g(a,b)$.
As such, this distribution satisfies
$$\widetilde{Q}_g(x) \geq \|g\|_2^8 Q_g(x) \quad \text{for all $x\in \F_2^{2n}$.}$$
We will use the weak distribution~$\widetilde{Q}_g$ in our algorithms (as it can be efficiently sampled), but will keep considering the regular distribution~$Q_g$ in our mathematical analysis (as it is simpler and more natural).

\subsection{Regularisation via random projections}
\label{sec:regular}

We now start designing the implicit QGL algorithm proper.
Let $f: \F_2^n \to \C$ be a 1-bounded function and let $\gamma > 1/2$, $\tau>0$.
Our first task is to transform~$f$ into a related function~$g$ from which it is easier to recover a $\gamma$-approximate local maximizer~$\phi$ with correlation $|\langle f, \phi\rangle| \geq \tau$.
This is done through random projections onto suitable Weyl eigenspaces, which we define next.

Given $a, b\in \F_2^n$, the \emph{Weyl operator} $W(a,b)$ is defined on functions $g: \F_2^n \to \C$ by
$$W(a,b) g(x) = (-i)^{|a\circ b|} (-1)^{b\cdot x} g(x+a),$$
where~$\circ$ denotes the entry-wise product and~$|a|$ is the Hamming weight of~$a$.
% Note that $|\langle f,\, W(a,b)f\rangle| = |\widehat{\Delta_af}(b)|$.
For $\sigma\in \{-1, 1\}$, let $V_{a,b}^{\sigma}$ denote the $\sigma$-eigenspace of the Weyl operator $W(a,b)$.
The orthogonal projection $\Pi_{a,b}^{\sigma}$ onto~$V_{a,b}^{\sigma}$ is given by
\begin{equation*}
    \Pi_{a,b}^{\sigma}g = \frac{g + \sigma W(a,b)g}{2}.
\end{equation*}
Note that $\|\Pi_{a,b}^{\sigma}g\|_2 \leq \|g\|_2$, $\|\Pi_{a,b}^{\sigma}g\|_\infty \leq \|g\|_\infty$, and that query access to~$g$ easily provides query access to $\Pi_{a,b}^{\sigma}g$:
\begin{equation} \label{eq:query_proj}
    \Pi_{a,b}^{\sigma}g(x) = \frac{g(x) + \sigma (-i)^{|a\circ b|} (-1)^{b\cdot x} g(x+a)}{2}.
\end{equation}

Our regularisation procedure is given in Algorithm~\ref{algo:rand_proj}.
Its input function~$f$ is given through query access, and its output is a (deterministic) oracle machine computed from~$f$ and the sampled pairs $(a_1,b_1), \dots, (a_s,b_s)$ via \cref{eq:query_proj} above.

\begin{algorithm}[ht]
\caption{\textsc{RandomProjection}}
\label{algo:rand_proj}
\DontPrintSemicolon
\SetKwInOut{Input}{Input}
\Input{1-bounded function $f:\F_2^n\to\C$, $\tau>0$}
\medskip
Set $t = \lceil\log_{1.08}(1/\tau^2)\rceil$\;
Set $f_0 = f$\;
\For{$i\in [t]$}{
$(a_i,b_i) \gets \widetilde{Q}_{f_{i-1}}$ \tcp*{weak convoluted sampling}
$\sigma_i \gets \mathrm{Uniform}\{+1,-1\}$ \tcp*{sample a random sign}
Set $f_i = \Pi_{a_i,b_i}^{\sigma_i}f_{i-1}$ \tcp*{generate a projection of $f_{i-1}$}
}
$s \gets \mathrm{Uniform}\{0,1,\dots,t\}$ \tcp*{sample a random iterate index}
\Return{an oracle machine for $f_s$}
\end{algorithm}

The following lemma shows that, with non-negligible probability, the output of this algorithm satisfies several good properties which will help in recovering the stabilizer state~$\phi$.
Recall that~$\Lcal(\phi)$ denotes the Lagrangian associated with~$\phi$ as in \cref{eq:phi-Lag}.

\begin{lemma} \label{lem:randomproj}
Let~$f:\F_2^n\to\C$ be a 1-bounded function, and let~$\phi$ be a $\gamma$-approximate local maximizer for~$f$ that satisfies $|\langle f, \phi\rangle|\geq \tau$.
Denote $t = \lceil\log_{1.08}(1/\tau^2)\rceil$ and $\eps = (\gamma -\frac{1}{2})^2\tau^8/8$.
Then, $\textsc{RandomProjection}(f,\tau)$ returns a deterministic oracle machine for a 1-bounded function $g: \F_2^n \to \C$ which satisfies all properties below with probability at least $\frac{1}{(t+1)} \big(\frac{\eps\tau^8}{2}\big)^{t+1}$:
\begin{enumerate}
    \item $\phi$ is a $\gamma$-approximate local maximizer for~$g$;
    \item $|\langle g, \phi\rangle| = |\langle f, \phi\rangle| \geq \tau$;
    \item $\Spec(g)$ $\eps$-robustly generates $L = \Lcal(\phi)$:
    $$\forall F\subseteq \F_2^{2n}:\: Q_g(\Spec(g)\setminus F) \leq \eps \implies L \subseteq \vspan(F);$$
    \item $Q_g(L\setminus T) \geq 2\eps$ for every proper subspace $T \lneq L$.
\end{enumerate}
This algorithm makes $\poly(1/\tau)$ queries to~$f$, and runs in time $n\poly(1/\tau)$.
\end{lemma}

The proof of this lemma follows from the analysis given in \cite{ChenGYZ25, APFR}, and will be given in \Cref{sec:randomproj}.
Here, we note two important consequences of property~$(3)$ in the conclusion of the lemma, which justifies its importance for us.
The first one is that
\begin{equation} \label{eq:subset_Lagrangian}
    \big\{(a, b)\in \F_2^n\times \F_2^n \mid |\widehat{\Delta_ag}(b)|^2 > 0.5 \|g\|_2^4 \big\} \subseteq L;
\end{equation}
this is because the set on the left-hand side above is isotropic (by the uncertainty principle) and spans~$L$ (by property~$(3)$, as it is a superset of $\Spec(g)$).
The second consequence is that
\begin{equation} \label{eq:nonlag_bound}
    Q_g(\Spec(g)\setminus \{u\}^\perp) > \eps \quad \text{for all $u\in \F_2^{2n}\setminus L$,}
\end{equation}
where $\{u\}^\perp = \{v\in \F_2^{2n} \mid [u,v]=0\}$ is the symplectic complement.
This is because~$L$ is a maximal isotropic subspace, and so
$$u \notin L \implies \exists v\in L:\: [u,v]\neq 0 \implies L \nsubseteq \{u\}^\perp.$$

\subsection{An oracle for the Lagrangian}
\label{sec:Lagrangian}

This subsection is devoted to the task of ``learning'' (in an appropriate sense) the Lagrangian subspace associated with a stabilizer state~$\phi$ that correlates well with~$f$.
Such a Lagrangian encodes much of the quadratic structure of~$f$ \cite[Section~2]{APFR}, and will play a central role in our implicit QGL algorithm.

Throughout this subsection, we will fix an (arbitrary) $\gamma$-approximate local maximizer~$\phi$ for~$f$ such that $|\langle f, \phi\rangle| \geq \tau$.
Denote $L := \Lcal(\phi)$ for convenience, and let $V := \pi_1(L)$ be its projection onto the first~$n$ coordinates.
As noted in \cite[Section~2.1]{APFR}, we can write
$$L = \big\{(x,\, Mx+h) \mid x\in V,\, h\in V^\perp\big\}$$
for some self-adjoint linear map $M: \F_2^n \to \F_2^n$, which will be a convenient description for our purposes.

We would like to obtain an explicit description of this Lagrangian~$L$, but unfortunately this cannot be done using~$o(n)$ quantum queries to~$f$:
$L$ contains~$\Theta(n^2)$ bits of information, while each quantum query gives at most~$O(n)$ bits of information.
The best possible quantum algorithm for learning~$L$ must then make $\Omega(n)$ queries to~$f$, which is not good enough for our complexity-theoretic application.

Luckily, if we assume that~$f$ is $1$-bounded and $|\langle f, \phi\rangle| \geq \tau$, then it can be shown that the projection $V=\pi_1(L)$ has codimension $O(\log(1/\tau))$.
This implies that both~$V$ and the fibre
$$L\cap (\{x\}\times \F_2^n) = (x, Mx) + \{0\}\times V^\perp$$
(for a fixed $x\in V$) contain only~$O(n)$ bits of information, suggesting that they might be learned using a bounded number of quantum queries to~$f$.

Our next result shows that this is indeed the case:
one can obtain, in $n^{\omega+o(1)}$ time, $O_{\tau, \gamma}(1)$ queries to~$f$ and with success probability $\Omega_{\tau, \gamma}(1)$, an explicit description of~$V$ and a quantum oracle machine for the fibre map $x\in V \mapsto Mx + V^{\perp}$.
For simplicity, we will state and prove this result assuming we have query access to a ``good'' output~$g$ of the $\textsc{RandomProjection}$ algorithm, namely one that satisfies all properties in the conclusion of Lemma~\ref{lem:randomproj} (which happens with probability~$\Omega_{\tau, \gamma}(1)$).

\begin{lemma}[Lagrangian oracle] \label{lem:Lag_query}
    Let $g: \F_2^n \to \C$ be a $1$-bounded function, and let~$\phi$ be a $\gamma$-approximate local maximizer for~$g$ with $|\langle g, \phi\rangle|\geq \tau$.
    Denote $\eps = (\gamma -\frac{1}{2})^2 \frac{\tau^8}{8}$ and $L = \Lcal(\phi)$.
    Suppose that $\Spec(g)$ $\eps$-robustly generates~$L$, in the sense that
    \begin{equation} \label{eq:robust_gen}
        \forall F\subseteq \F_2^{2n}:\: Q_g(\Spec(g)\setminus F) \leq \eps \implies L \subseteq \vspan(F),
    \end{equation}
    and suppose that $Q_g(L\setminus T) \geq 2\eps$ for every proper subspace $T \lneq L$.
    
    Then, there is an algorithm that makes $\poly(1/\eps)$ quantum queries to~$g$, runs in $\poly(1/\eps) n^{\omega+o(1)}$ time and, with probability at least~$2/3$, outputs the following:
    \begin{enumerate}
        \item A basis for the projected subspace $V = \pi_1(L)$;
        \item A quantum oracle machine~$\Ocal^g$ for the fibre map
        $x\in V \mapsto \{y\in \F_2^n \mid (x,y) \in L\}$.
    \end{enumerate}
    Moreover, the quantum oracle machine~$\Ocal^g$ has query complexity $\poly(1/\tau)$ and time complexity $\poly(1/\tau) n^{\omega+o(1)}$.
\end{lemma}

The proof of this lemma will occupy the rest of this subsection, and proceeds in several steps.

\subsubsection{Step 1: An approximate oracle for~$L$}

Our first step is to design an efficient, probabilistic way of checking whether some given point $u\in \F_2^{2n}$ belongs to~$L$, with high confidence.
This will be done with the help of a random set $S \subseteq \F_2^{2n}$ that ``models'' $\Spec(g)$, and which is sampled as follows:

\medskip
\paragraph{\textbf{Model set sampling.}
Given a 1-bounded function $g: \F_2^n \to \C$ and $\eps>0$, do:}
\begin{itemize}
    \item Take $m = \poly(1/\eps)$ independent samples $(a_1, b_1), \dots, (a_{m}, b_{m}) \sim \widetilde{Q}_g$ from the weak convoluted distribution;
    \item Take $m$ independent and uniformly distributed elements $x_1, \dots, x_{m} \in \F_2^n$;
    \item Compute the estimates $\Est(\|g\|_2^2) := \E_{j\in [m]} |g(x_j)|^2$ and
    $$\Est\big(\widehat{\Delta_{a_i}g}(b_i)\big) := \E_{j\in [m]} \Delta_{a_i}g(x_j) (-1)^{b_i \cdot x_j} \quad \text{for $i\in [m]$;}$$
    \item Define the model set
    \begin{equation*}
        S = \big\{(a_i, b_i) \mid i\in [m],\, |\Est(\widehat{\Delta_{a_i}g}(b_i))|^2 \geq 0.6 \cdot \Est(\|g\|_2^2)^2\big\}.
    \end{equation*}
\end{itemize}
Henceforth, we write $\Pr_S[\cdot]$ for the probability of an event under the distribution induced by the sampling scheme above.

\medskip
For $u\in \F_2^{2n}$, we write $[u, S]$ for the set of symplectic inner products $\{[u,s]:\: s\in S\} \subseteq \F_2$.
Our approximate oracle for the Lagrangian~$L$ is the following:
on input $u\in \F_2^{2n}$, check whether $[u, S] = \{0\}$ and accept iff this condition holds.
The next lemma shows that this oracle indeed approximates membership to~$L$.

\begin{lemma}[First step] \label{lem:step1}
    Consider the setup of \Cref{lem:Lag_query}.
    Then,
    \begin{align*}
        \Pr_S\big[ [u, S] = \{0\}\big] &\geq 1-2^{-1/\eps} &\text{if $u\in L$}, \\
        \Pr_S\big[ [u, S] = \{0\}\big] &\leq 2^{-1/\eps} & \text{if $u\notin L$.}
    \end{align*}
\end{lemma}

\begin{proof}
By Hoeffding's inequality and the fact that $\|g\|_2 \geq |\langle g,\, \phi\rangle| \geq \tau$, the number of samples $m=\poly(1/\eps)$ can be chosen so that
$$\bigg|\frac{|\Est(\widehat{\Delta_{a_i}g}(b_i))|^2}{\Est(\|g\|_2^2)^2} - \frac{|\widehat{\Delta_{a_i}g}(b_i)|^2}{\|g\|_2^4}\bigg| < 0.1 \quad \text{for all $i\in [m]$}$$
holds with probability at least $1-2^{-2/\eps}$.
If this is the case, it follows from \cref{eq:subset_Lagrangian} that $S\subseteq L$, and thus $[u, S] = \{0\}$ for all $u\in L$.
Moreover, every sampled pair $(a_i,b_i)$ that belongs to $\Spec(g)$ will then be added to~$S$.

Now suppose that $u\notin L$.
By \cref{eq:nonlag_bound}, the probability that a sample $(a,b)\sim \widetilde{Q}_g$ is in $\Spec(g)$ and satisfies $[u,\, (a,b)] = 1$ is
$$\widetilde{Q}_g(\Spec(g)\!\setminus\! \{u\}^\perp) \geq \|g\|_2^8 Q_g(\Spec(g)\!\setminus\! \{u\}^\perp) > \tau^8 \eps.$$
The probability that we \emph{do not} sample an element of $\Spec(g)\!\setminus\! \{u\}^\perp$ in~$m$ samples from~$\widetilde{Q}_g$ is then at most $(1-\tau^8 \eps)^m \leq 2^{-2/\eps}$.
Since such a sampled element will be added to~$S$ with probability $1-2^{-2/\eps}$, it follows that $\Pr_S\big[ [u, S] = \{0\}\big] \leq 2^{-1/\eps}$, as wished.
\end{proof}

\subsubsection{Step 2: A good subset of~$V$}

We next consider a ``good'' subset of the projected subspace $V=\pi_1(L)$, which is modelled after the set
$$A = \big\{x\in \F_2^n \mid \exists y\in \F_2^n:\: |\widehat{\Delta_xg}(y)| \geq \tau^4 \wedge (x,y)\in L\big\}.$$
There are two advantages of working with this set instead of~$V$:
there is an efficient approximate oracle for~$A$ and, for each $x\in A$, it is easy to find a vector~$y$ such that $(x,y) \in L$.
Moreover, there is not much loss in restricting from~$V$ to~$A$, as one can show that $|A| \geq (\tau^4/2) \cdot 2^n$ while trivially $|V| \leq 2^n$.

In order to account for all the errors in our estimates, we will need to consider several sets that are each modelled after the good set~$A$ above.
In the discussion below, we assume the setup of \Cref{lem:Lag_query}.

For each $t \in [0,1]$, define the set
\begin{equation} \label{eq:At}
    A(t) := \big\{x\in \F_2^n \mid \exists y\in \F_2^n:\: |\widehat{\Delta_xg}(y)| \geq t \wedge (x,y)\in L\big\}.
\end{equation}
It is easy to see that $A(s) \subseteq A(t) \subseteq V$ for all $t \leq s$.
The next result shows that $A(t)$ is large whenever~$t$ is sufficiently small.

\begin{lemma} \label{lem:Atbound}
    For all $t\in [0, \tau^2/\sqrt{2}]$, we have $|A(t)| \geq (\tau^4/2)\cdot 2^n$.
\end{lemma}

\begin{proof}
Since $A(t) \subseteq V = \pi_1(L)$ and $\|g\|_\infty \leq 1$, we have
$$\frac{|A(t)|}{2^n} = \frac{1}{2^n} \sum_{x\in V} \one_{A(t)}(x) = \E_{(x,y)\in L} \one_{A(t)}(x) \geq \E_{(x,y)\in L} \one_{A(t)}(x) |\widehat{\Delta_xg}(y)|^2.$$
It then suffices to lower bound the expression on the right.
By \cref{eq:Lag_corr}, we have
$$\E_{(x,y)\in L} |\widehat{\Delta_xg}(y)|^2 = \|g\|_2^4 P_g(L) \geq |\langle g,\, \phi\rangle|^4 \geq \tau^4,$$
while by definition
$$\E_{(x,y)\in L} \one_{V\setminus A(t)}(x) |\widehat{\Delta_xg}(y)|^2 \leq \E_{(x,y)\in L} \one_{V\setminus A(t)}(x) t^2 \leq t^2.$$
We conclude that
$$\E_{(x,y)\in L} \one_{A(t)}(x) |\widehat{\Delta_xg}(y)|^2 = \E_{(x,y)\in L} |\widehat{\Delta_xg}(y)|^2 - \E_{(x,y)\in L} \one_{V\setminus A(t)}(x) |\widehat{\Delta_xg}(y)|^2 \geq \tau^4-t^2,$$
which is at least $\tau^4/2$ when $t \leq \tau^2/\sqrt{2}$.
\end{proof}

Now we must choose a good value for the parameter~$t$, so that the set $A(t)$ does not change much under small perturbations caused by inaccuracies in our estimates.
For this, let $\xi := \tau^{28}/100$ be an accuracy parameter, and assume without loss of generality that $\tau \leq 1/2$.
The following lemma shows that we can choose~$t$ randomly between~$\tau^4$ and~$2\tau^4$.

\begin{lemma} \label{lem:Atregular}
    Let $\xi = \tau^{28}/100$, and suppose $\tau \leq 1/2$.
    If~$t$ is chosen uniformly at random from $[\tau^4,\, 2\tau^4]$, then with probability at least $0.99$ we have $|A(t)\!\setminus\! A(t+\xi)| \leq \tau^{16} 2^n$.
\end{lemma}

\begin{proof}
Note that $A(t)\!\setminus\! A(t+\xi)$ is contained inside the set
$$X(t) := \big\{x\in \F_2^n \mid \exists y\in \F_2^n:\: t\leq |\widehat{\Delta_xg}(y)| < t+\xi \big\}.$$
It follows that
\begin{align*}
    \E_{t \in [\tau^4,\, 2\tau^4]} |A(t)\!\setminus\! A(t+\xi)|
    &\leq \sum_{x\in \F_2^n} \Pr_{t \in [\tau^4,\, 2\tau^4]} [x\in X(t)] \\
    &\leq \sum_{x\in \F_2^n} \sum_{y:\: |\widehat{\Delta_xg}(y)| \geq \tau^4} \Pr_{t \in [\tau^4,\, 2\tau^4]} \big[t\leq |\widehat{\Delta_xg}(y)| < t+\xi\big].
\end{align*}
For any fixed pair $(x,y)$, the probability in the last sum above is at most $\xi/\tau^4$.
Moreover, since $\|g\|_\infty \leq 1$, we obtain from Parseval's identity that the double sum in the last expression runs over at most $2^n/\tau^8$ pairs $(x,y)$.
We conclude that
$$\E_{t \in [\tau^4,\, 2\tau^4]} |A(t)\!\setminus\! A(t+\xi)| \leq \frac{2^n}{\tau^8} \cdot \frac{\xi}{\tau^4} = \frac{\tau^{16} 2^n}{100}.$$
The claim now follows from Markov's inequality.
\end{proof}

\begin{remark}
    The same result (and proof) holds for a discrete random variable~$t$ chosen from all points in $[\tau^4,\, 2\tau^4]$ with~$d$ bits of precision, as long as $d \geq C \log(1/\tau)$ for some constant~$C$.
    We ignore these minor precision issues for ease of exposition.
\end{remark}

We next define the set
\begin{equation} \label{eq:AS}
    A_S(t) := \big\{x\in \F_2^n \mid \exists y\in \F_2^n:\: |\widehat{\Delta_xg}(y)| \geq t \wedge [(x, y),\, S] = \{0\}\big\},
\end{equation}
where~$S$ is the random set from Step~1.
This is our ``approximation'' for the set~$A(t)$, where we check membership in~$L$ via the model set~$S$.
The next lemma shows that this is a good approximation with high probability.

\begin{lemma} \label{lem:AtAS}
    Let $t\in [\tau^4,\, 2\tau^4]$ be fixed and let $A(t)$, $A_S(t) \subseteq \F_2^n$ be the sets defined by equations~\eqref{eq:At} and~\eqref{eq:AS}.
    Then, with probability at least~$0.99$ over the sampling of~$S$, we have that $A(t) \subseteq A_S(t)$ and $|A_S(t)\!\setminus\! A(t)| \leq \tau^{16} 2^n$.
\end{lemma}

\begin{proof}
Note that $A(t) \subseteq A_S(t)$ whenever $S\subseteq L$, which happens with probability at least~0.99.
We now show that
$$\Pr_{S}\big[|A_S(t)\!\setminus\! A(t)| \geq \tau^{16} 2^n\big] \leq 0.01.$$
By definition, if $x\in A_S(t)\!\setminus\! A(t)$, then there exists $y\in \F_2^n$ such that $|\widehat{\Delta_xg}(y)| \geq t$, $(x,y)\notin L$ and $[(x, y),\, S] = \{0\}$.
It follows that
$$|A_S(t)\!\setminus\! A(t)| \leq \sum_{(x,y):\: |\widehat{\Delta_xg}(y)| \geq t} \one\{(x,y)\notin L\} \one\big\{[(x, y),\, S] = \{0\}\big\}.$$
Taking expectations over the sampling of~$S$ yields
$$\E_S |A_S(t)\!\setminus\! A(t)| \leq \sum_{(x,y):\: |\widehat{\Delta_xg}(y)| \geq t} \one\{(x,y)\notin L\} \Pr_S\big[[(x, y),\, S] = \{0\}\big].$$
Since $\|g\|_\infty \leq 1$, there are at most $2^n/t^2 \leq 2^n/\tau^8$ pairs $(x,y)$ such that $|\widehat{\Delta_xg}(y)| \geq t$.
Moreover, by \Cref{lem:step1}, $\Pr_S\big[[(x, y),\, S] = \{0\}\big] \leq 2^{-1/\eps}$ whenever $(x,y)\notin L$.
We conclude that
$$\E_S |A_S(t)\!\setminus\! A(t)| \leq \frac{2^n}{\tau^8} \cdot 2^{-1/\eps} \leq \frac{\tau^{16} 2^n}{100},$$
and the result follows from Markov's inequality.
\end{proof}

Now, choose $t\in [\tau^4,\, 2\tau^4]$ uniformly at random.
Recall that $A(t+\xi) \subseteq A(t) \subseteq V$, and that $|A(t+\xi)| \geq (\tau^4/2)\cdot 2^n$ (by \Cref{lem:Atbound}).
By \Cref{lem:Atregular}, we have $|A(t)\setminus A(t+\xi)| \leq \tau^{16} 2^n$ with probability at least~0.99, while by \Cref{lem:AtAS} we have $A(t) \subseteq A_S(t)$ and $|A_S(t)\setminus A(t)| \leq \tau^{16} 2^n$ with probability at least~0.99.
These properties lead to the following approximate oracle for testing membership in~$A(t)$:

\medskip
\paragraph{\textbf{Membership oracle}}{
Let $t\in [\tau^4, 2\tau^4]$ and $S\subseteq L$ be given, and let $m = \poly(1/\tau)$.
For a given point $x\in \F_2^n$, do:
\begin{itemize}
    \item Take~$m$ independent samples $y_1, \dots, y_m$ from the weak Fourier distribution on $\Delta_xg$;
    % Perform weak Fourier sampling on~$\Delta_xg$ $m$ times, denote the outcomes $y_1, \dots, y_m$;
    \item Sample $z_1, \dots, z_m \in \F_2^n$ independently and uniformly at random;
    \item Accept~$x$ iff there is some $i\in [m]$ such that $[(x, y_i),\, S] = \{0\}$ and
    \begin{equation*}
        |\Est_Z(\widehat{\Delta_xg}(y_i))| := |\E_{j\in [m]} \Delta_xg(z_j) (-1)^{y_i\cdot z_j}| \geq t+\xi/2.
    \end{equation*}
\end{itemize}
The accepting set for this approximate oracle with internal random sets $Y = \{y_1, \dots, y_m\}$, $Z = \{z_1, \dots, z_m\}$ is then
$$Acc_{S,t}(Y,Z) := \big\{x\in \F_2^n \mid \exists y\in Y:\: |\Est_Z(\widehat{\Delta_xg}(y))| \geq t+\xi/2 \wedge [(x, y),\, S] = \{0\}\big\}.$$}

\medskip
Our next result shows that the approximate oracle above works well for our set~$A(t)$, at least when tested outside of the small exceptional set $A_S(t)\!\setminus\! A(t+\xi)$.

\begin{lemma} \label{lem:Acc}
    Suppose $t\in [\tau^4, 2\tau^4]$, $S\subseteq L$, and let $Y, Z$ be random sets sampled as above.
    Then,
    \begin{align*}
        \Pr_{Y,Z} [x\in Acc_{S,t}(Y,Z)] &\geq 1-\tau^{16} &\text{if $x\in A(t+\xi)$,} \\
        \Pr_{Y,Z} [x\in Acc_{S,t}(Y,Z)] &\leq \tau^{16} &\text{if $x\notin A_S(t)$.}
    \end{align*}
\end{lemma}

\begin{proof}
We may assume that the number $m=\poly(1/\tau)$ of samples $z_1, \dots, z_m$ is large enough so that $(1-\tau^8)^m \leq \tau^{16}/2$ and
$$\Pr_Z\big[\big|\Est_Z(\widehat{\Delta_xg}(y)) - \widehat{\Delta_xg}(y)\big| \geq \xi/2\big] \leq \frac{\tau^{16}}{2m}$$
for any fixed $y\in \F_2^n$.
It follows that, with probability at least $1-\tau^{16}/2$, we have
\begin{equation} \label{eq:good_est}
    \big|\Est_Z(\widehat{\Delta_xg}(y)) - \widehat{\Delta_xg}(y)\big| \leq \xi/2 \quad \text{for all $y\in Y$.}
\end{equation}

Consider first the case where $x\in A(t+\xi)$, and let $y\in \F_2^n$ be a witness for this:
$$|\widehat{\Delta_xg}(y)| \geq t+\xi \quad \text{and} \quad (x, y) \in L.$$
If $y\in Y$, then assuming \cref{eq:good_est}, we have $x \in Acc_{S,t}(Y,Z)$.
Since the weak Fourier distribution places weight at least $|\widehat{\Delta_xg}(y)|^2 \geq \tau^8$ on~$y$, the probability that $y\notin Y$ is at most $(1-\tau^8)^m \leq \tau^{16}/2$.
The first inequality follows from the union bound.

Now suppose that $x\notin A_S(t)$.
This means that, for all $y\in \F_2^n$, either $|\widehat{\Delta_xg}(y)| < t$ or $[(x,y),\, S] \neq \{0\}$.
Assuming \cref{eq:good_est}, it follows that for all $y\in Y$ we have either $|\Est_Z(\widehat{\Delta_xg}(y))| < t+\xi/2$ or $[(x, y),\, S] \neq \{0\}$, implying that $x\notin Acc_{S,t}(Y,Z)$.
The second inequality follows.
\end{proof}

Finally, we must make this approximate oracle into a unitary, so that it can be computed coherently in superposition.
The end result is given below, and it is just a convenient summary of everything that was done in this second step of the algorithm.

\begin{lemma}[Second step] \label{lem:step2}
    Consider the setup of \Cref{lem:Lag_query}.
    Let $\xi = \tau^{28}/100$ and let $t\in [\tau^4,\, 2\tau^4]$ be a number such that $|A(t)\!\setminus\! A(t+\xi)| \leq \tau^{16} 2^n$, where $A(t)$ is defined by \cref{eq:At}.
    Suppose we are given a set $S \subseteq L$ of size $|S|\leq \poly(1/\eps)$ such that $|A_S(t)\!\setminus\! A(t)| \leq \tau^{16} 2^n$, where~$A_S(t)$ is defined by \cref{eq:AS}.
    
    Then, there is an efficient unitary $\cU_{S, t}^g$ that implements
    $$\ket{x} \ket{0}^{|\mathrm{anc}|+1} \longmapsto \ket{x} \big(\beta_{rej}^x \ket{w_0(x)} \ket{0} + \beta_{acc}^x \ket{w_1(x)} \ket{1}\big) \quad \text{for $x\in \F_2^n$,}$$
    where $|\beta_{acc}^x|^2 + |\beta_{rej}^x|^2 = 1$, $|\beta_{acc}^x|^2 \geq 1-\tau^{16}$ if $x\in A(t+\xi)$, and $|\beta_{rej}^x|^2 \geq 1-\tau^{16}$ if $x\notin A_S(t)$.
    This unitary~$\cU_{S,t}^g$ makes $\poly(1/\tau)$ oracle calls to~$g$, and uses $n\poly(1/\tau)$ additional gates and ancillas.
\end{lemma}

\begin{proof}
Let $m=\poly(1/\tau)$ be the number of samples in our membership oracle given above.
Note that, using four copies of the $g$-query unitary~$\cU_g$ (see \cref{eq:Ug}) and $O(n)$ additional gates, we can easily construct a unitary~$\cU_{\Delta g}$ that implements its multiplicative derivative:
$$\ket{x}\ket{y}\ket{a} \mapsto \ket{x}\ket{y} \ket{a+b(\Delta_xg(y))} \quad \text{for all $x, y\in \F_2^n$, $a\in \F_2^d$,}$$
where $b(\Delta_xg(y))$ is a $d$-bit representation of $\Delta_xg(y)$.
By \Cref{lem:weakprep}, it is then possible to create a unitary that maps
$$\ket{x} \ket{0}^{(n+1)m} \mapsto \ket{x} \ket{\psi^w(\Delta_xg)}^m \quad \text{for all $x\in \F_2^n$}$$
using $O(m)$ copies of~$\cU_g$ and $O(mn)$ extra gates,
where $\ket{\psi^w(\Delta_xg)}$ is the weak $\Delta_xg$-state defined in \cref{eq:weak_state}

Apply $H^{\otimes n}\otimes I_2$ to each copy of $\ket{\psi^w(\Delta_xg)}$.
If we were to measure the first~$n$ qubits of each copy, we would obtain~$m$ independent samples from the weak Fourier distribution on~$\Delta_xg$ (by definition).
Append~$m$ copies of the uniform superposition state $2^{-n/2} \sum_{z\in \F_2^n} \ket{z}$, which would give~$m$ independent uniform samples if measured.
We may then implement a circuit that checks whether input~$x$ is in $Acc_{S,t}(Y,Z)$, where the random sets $Y, Z$ are given by the values in the corresponding registers.
The probability bounds follow from \Cref{lem:Acc}.
\end{proof}

\subsubsection{Step 3: A good subspace of~$V$}

We now wish to use our approximate oracle to $A(t) \subseteq V$ in order to learn a large subspace of~$V$, while still preserving the good properties of~$A(t)$.
This can be done with help from the following ``robust'' version of Bogolyubov's lemma, which is a rephrasing of \cite[Lemma~6.3]{asadi2022worst}.

\begin{lemma}[Robust Bogolyubov lemma] \label{lem:rob_Bog}
    Let $A\subseteq \F_2^n$ be a set of size $|A| \geq \alpha 2^n$ for some $\alpha \in (0,1]$, and let $R\subseteq \F_2^n$ be a set such that
    $$\big\{r\in \F_2^n\setminus \{0\} \mid |\widehat{\one_A}(r)| \geq \alpha^{3/2}\big\} \subseteq R \subseteq \big\{r\in \F_2^n\setminus \{0\} \mid |\widehat{\one_A}(r)| \geq \alpha^{3/2}/2\big\}.$$
    Denote $U := \{u\in \F_2^n \mid u\cdot r=0 \ \forall r\in R\}$.
    Then $\dim(U) \geq n - 4/\alpha^3$ and, for all $u\in U$,
    $$|\{x_1, x_2, x_3, x_4\in A \mid x_1+x_2+x_3+x_4 = u\}| \geq \alpha^5 2^{3n}.$$
\end{lemma}

\begin{figure}[ht]
    \centering
    \begin{quantikz}
    \lstick{$\ket{0}^{n}$} & \qwbundle{} & \gate{H^{\otimes n}} & \gate[3]{\cU^{g}_{S,t}} & & \gate[3]{\left(\cU^{g}_{S,t}\right)^{\dagger}} & \gate{H^{\otimes n}} & \\
    \lstick{$\ket{0}^{|\mathrm{anc}|}$} & \qwbundle{} & & & & & & \\
    \lstick{$\ket{0}$} & & & & \ctrl{1} & & & \\
    \lstick{$\ket{0}$} & & \gate{X} & \gate{H} & \targ{} & & & \rstick{$\ket{-}$}
    \end{quantikz}
    \caption{The quantum Goldreich--Levin circuit~$C_{GL}$.}
    \label{fig:quantumGL}
\end{figure}
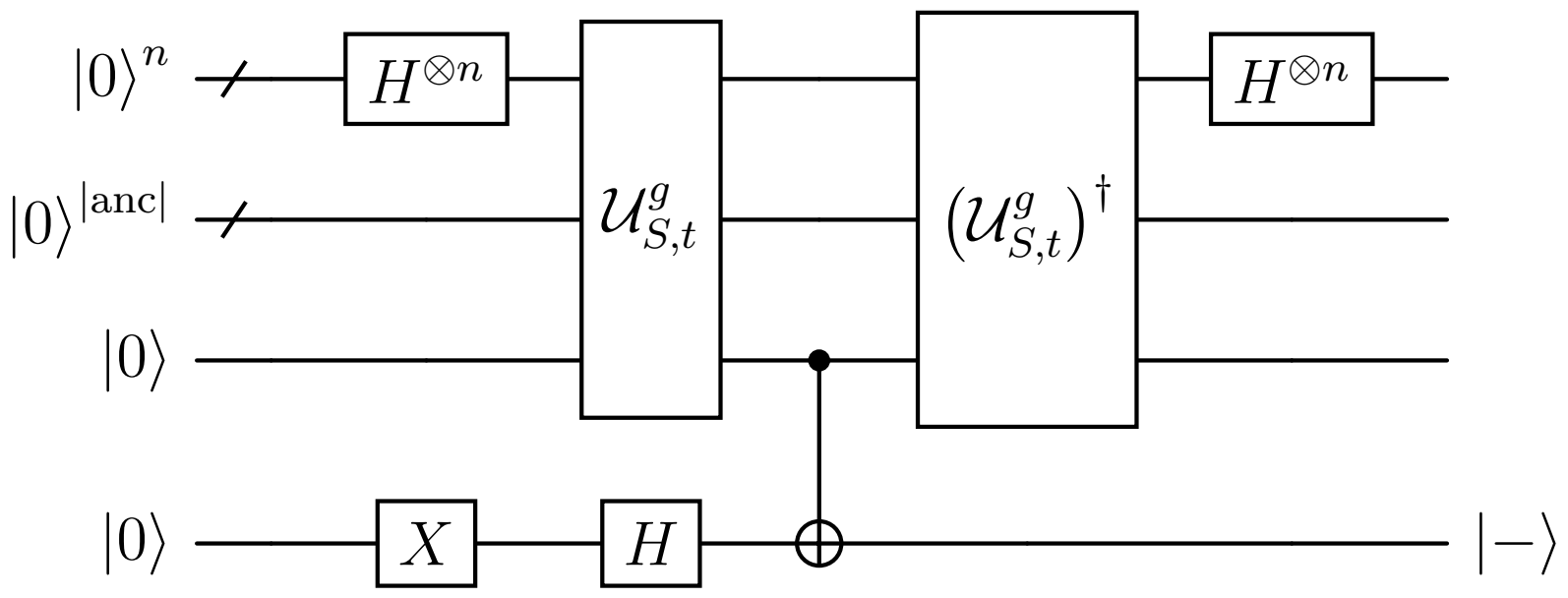

Due to this result, if we can learn the large Fourier coefficients of~$\one_{A(t)}$, then we will learn a large subspace $U \leq \F_2^n$ that is robustly contained inside $4A(t) \subseteq V$.
This is essentially what is done in \cite[Section~5.4]{asadi2022worst}, where one has access to a ``noisy quantum oracle'' for a Boolean function and constructs a quantum circuit that samples from its Fourier distribution.
As in that paper, we do so with help from the quantum Goldreich--Levin circuit~$C_{GL}$ (see \Cref{fig:quantumGL}), where $\cU_{S,t}^g$ is the unitary obtained in Step~2 (\Cref{lem:step2}).
Note that we can implement the inverse unitary $(\cU_{S,t}^g)^\dagger$ with the same complexity as the original one.

The process for learning the good subspace $U\leq V$ is encapsulated by the following lemma, where we temporarily rename the sets $A(t)$, $A_S(t)$ and the specific bounds for better readability.
Note that, with the conventions used in Step~2, the sets $A_0 = A(t+\xi)$, $A = A(t)$, $A_1 = A_S(t)$ and parameters $\alpha = \tau^4/2$, $\eta = \tau^{16}$ satisfy the conditions of the statement with high probability (where we assume without loss that $\tau\leq 1/3$).

\begin{lemma}[Third step] \label{lem:step3}
    Let $A \subseteq \F_2^n$ be a set of size at least $\alpha 2^n$, and let $A_0, A_1$ be sets satisfying $A_0 \subseteq A \subseteq A_1$ and $|A_1\!\setminus\! A_0| \leq 2\eta \cdot 2^n$, where $0< \eta\leq \alpha^3/6$.
    Let~$\cU_{S, t}^g$ be a unitary that implements
    $$\ket{x} \ket{0}^{|\mathrm{anc}|+1} \longmapsto \ket{x} \big(\beta_{rej}^x \ket{w_0(x)} \ket{0} + \beta_{acc}^x \ket{w_1(x)} \ket{1}\big) \quad \text{for $x\in \F_2^n$,}$$
    where $|\beta_{acc}^x|^2 + |\beta_{rej}^x|^2 = 1$, $|\beta_{acc}^x|^2 \geq 1-\eta$ if $x\in A_0$, and $|\beta_{rej}^x|^2 \geq 1-\eta$ if $x\notin A_1$.
    
    Then, there is a quantum algorithm that makes $\poly(1/\alpha)$ queries to~$\cU_{S,t}^g$ and to its inverse which, with probability at least~$0.98$, outputs a basis for a subspace $U\leq \F_2^n$ such that:
    \begin{itemize}
        \item[(i)] $U$ is robustly contained inside $4A$:
        $$|\{x_1, x_2, x_3, x_4\in A \mid x_1+x_2+x_3+x_4 = u\}| \geq \alpha^5 2^{3n} \quad \text{for all $u\in U$.}$$
        \item[(ii)] $U$ is large: $\dim(U) \geq n - 4/\alpha^3$.
    \end{itemize}
    In addition to the queries, this quantum algorithm takes time $n^{\omega+o(1)} + n\poly(1/\alpha)$.
\end{lemma}

\begin{proof}
We first estimate the output distribution of circuit~$C_{GL}$ in \Cref{fig:quantumGL}.
For a given $y\in \F_2^n$, the probability of obtaining $(y, 0^{|\mathrm{anc}|+1})$ when measuring the first three registers is $|\beta_y|^2$, where
$$\beta_y := \bra{y, 0^{|\mathrm{anc}|+1}, -} C_{GL} \ket{0^n, 0^{|\mathrm{anc}|+1}, 0}.$$
A straightforward computation (done in detail in \cite[Section~5.4]{asadi2022worst}) shows that
$$\beta_y = \frac{1}{2^n} \sum_{x\in \F_2^n} (-1)^{x\cdot y} \big(|\beta_{rej}^x|^2 - |\beta_{acc}^x|^2\big).$$

We next show that the value $|\beta_{rej}^x|^2 - |\beta_{acc}^x|^2$ is close to the \emph{multiplicative indicator function}~$\chi_{A}$:
$$\chi_{A}(x) = -1\: \text{ if $x\in A$,} \qquad \chi_{A}(x) = 1\: \text{ if $x\notin A$.}$$
Indeed, for $x\in A_0$, we have
$$\chi_{A}(x) = -1 \leq |\beta_{rej}^x|^2 - |\beta_{acc}^x|^2 = 1 - 2|\beta_{acc}^x|^2 \leq 2 \eta - 1 = \chi_{A}(x) + 2\eta,$$
while for $x\notin A_1$ we have
$$\chi_{A}(x) = 1 \geq |\beta_{rej}^x|^2 - |\beta_{acc}^x|^2 = 2|\beta_{rej}^x|^2 - 1 \geq 1 - 2\eta = \chi_{A}(x) - 2\eta.$$
We conclude that
$$\big||\beta_{rej}^x|^2 - |\beta_{acc}^x|^2 - \chi_{A}(x)\big| \leq 2\eta + 2\cdot \one_{A_1\!\setminus\! A_0}(x) \quad \text{for all $x\in \F_2^n$.}$$
It then follows that the amplitude~$\beta_y$ is close to the Fourier coefficient $\widehat{\chi_{A}}(y)$:
\begin{align*}
    |\beta_y - \widehat{\chi_{A}}(y)|
    &= \bigg|\frac{1}{2^n} \sum_{x\in \F_2^n} (-1)^{x\cdot y} \big(|\beta_{rej}^x|^2 - |\beta_{acc}^x|^2\big) - \frac{1}{2^n} \sum_{x\in \F_2^n} (-1)^{x\cdot y} \chi_{A}(x) \bigg| \\
    &\leq \frac{1}{2^n} \sum_{x\in \F_2^n} \big| |\beta_{rej}^x|^2 - |\beta_{acc}^x|^2 - \chi_{A}(x)\big| \\
    &\leq 2\eta + 2 \frac{|A_1\!\setminus\! A_0|}{2^n}.
\end{align*}

Finally, note that $\chi_{A}(y) = 1 - 2\cdot \one_{A}(x)$, so that $\widehat{\chi_{A}}(y) = -2\cdot \widehat{\one_{A}}(y)$ for all $y\neq 0$.
We conclude that the probability~$p_y$ of measuring $(y, 0)$ (for $y\neq 0$) satisfies
$$\big|p_y - 4 |\widehat{\one_{A}}(y)|^2\big|
= |\beta_y + \widehat{\chi_{A}}(y)| \cdot |\beta_y - \widehat{\chi_{A}}(y)| \leq 4\eta + 4 \frac{|A_1\!\setminus\! A_0|}{2^n} \leq 12\eta.$$
Now, sample from this distribution $100/\alpha^{10}$ times and, for each sampled $y\in \F_2^n$, estimate $\widehat{\one_{A}}(y)$ using $\poly(1/\alpha)$ queries to~$A$ (via~$\cU_{S,t}^g$).
We can choose the number of queries so that all our estimates are within $\alpha^{3/2}/4$ of their true value with probability~0.99.

Let~$R$ be the set of those sampled elements $y\neq 0$ such that our estimate is at least $3\alpha^{3/2}/4$.
Since there are at most $1/\alpha^3$ elements with $|\widehat{\one_{A}}(y)| \geq \alpha^{3/2}$, and each has probability $p_y \geq 2\alpha^3$ of being sampled each time, with probability~0.99 all of them will be sampled at least once.
Thus, with probability at least 0.98, we have
$$\{y \in \F_2^n\setminus \{0\}:\: |\widehat{\one_{A}}(y)| \geq \alpha^{3/2}\} \subseteq R \subseteq \{y \in \F_2^n\setminus \{0\}:\: |\widehat{\one_{A}}(y)| \geq \alpha^{3/2}/2\}.$$
Let $U := R^\perp$ denote the orthogonal complement of~$R$ on~$\F_2^n$.
From~$R$, we can obtain a basis for~$U$ in $n^{\omega+o(1)}$ time.
The statement now follows from \Cref{lem:rob_Bog}.
\end{proof}

\subsubsection{Step 4: Completing a basis for~$V$}

It remains to complete our basis for $U\leq V$ into a basis for the entire subspace $V = \pi_1(L)$.
This is done using our standing assumption that the convoluted distribution~$Q_g$ is ``smooth'' on the Lagrangian~$L$:
$Q_g(L\setminus T) \geq 2\eps$ for every proper subspace $T \lneq L$.
As such, we do not get stuck on a proper subspace of~$L$ when sampling from~$Q_g$, which allows us to complete the basis for~$V$ by sampling from~$Q_g$ and keeping the ``first half'' of the sampled pairs (after checking if they indeed belong to~$L$).

This idea leads to the following algorithm, where we recall that $\pi_1: \F_2^{2n} \to \F_2^n$ is the projection onto the first~$n$ coordinates:

\begin{algorithm}[ht]
\caption{\textsc{BasisSampling}}
\label{algo:X}
\DontPrintSemicolon
\SetKwInOut{Input}{Input}
\Input{1-bounded function $g:\F_2^n\to\C$, basis $\{u_1, \dots, u_{\dim(U)}\}$ for a subspace $U\leq V$, model set $S \subseteq \F_2^{2n}$}
\medskip
Set $t = \poly(1/\eps)$\;
Set $X = \emptyset$\;
\For{$i\in [t]$}{
$(a_i,b_i) \gets \widetilde{Q}_g$ \tcp*{weak convoluted sampling}
\If{$[(a_i,b_i),\, S] = \{0\}$ and $a_i \notin \vspan(U\cup \pi_1(X))$}{
$X \gets X\cup \{(a_i,b_i)\}$ \tcp*{add sample to~$X$}
}
}
\Return{$X$}
\end{algorithm}

\begin{lemma}[Fourth step] \label{lem:step4}
    Consider the setup of \Cref{lem:Lag_query}.
    Suppose we have a basis $\{u_1, \dots, u_{\dim(U)}\}$ for a subspace $U\leq V$ with $\dim(U) \geq \dim(V) - \poly(1/\tau)$.
    Then, with probability at least $0.98$, algorithm \textsc{BasisSampling} returns a set $X \subseteq L$ of size $|X| = \dim(V)-\dim(U)$ such that $\pi_1(X) \cup \{u_1, \dots, u_{\dim(U)}\}$ forms a basis of~$V$.
\end{lemma}

\begin{proof}
By \cref{lem:step1} from Step~1, if we only test $t=\poly(1/\eps)$ pairs $(a_i,b_i)$, with probability at least~0.99 we obtain
$$[(a_i,b_i),\, S] = \{0\} \quad \text{iff} \quad (a_i,b_i)\in L \quad \text{for all $i\in [t]$.}$$
We may then assume that we are testing membership in~$L$ in line~5 of the algorithm, and in particular we test if $a_i\in V$.
Moreover, by the second condition in line~5, the set $\pi_1(X) \cup \{u_1, \dots, u_{\dim(U)}\} \subseteq V$ is linearly independent throughout the algorithm.
It then suffices to show that this set spans~$V$ at the end of the algorithm (with high probability).

Now suppose that, at some time step $i\in [t]$, we have that $\vspan(U\cup \pi_1(X)) \neq V$.
Denoting $U_i := \vspan(U\cup \pi_1(X))$ for the set~$X$ at step~$i$, we conclude that $T_i := L \cap (U_i \times \F_2^n)$ is a proper subspace of~$L$.
By the assumption of \Cref{lem:Lag_query}, we obtain $Q_g(L\setminus T_i) \geq 2\eps$, and thus $\widetilde{Q}_g(L\setminus T_i) \geq 2\eps\tau^8 \geq \eps^2$.
It follows that the probability of adding a new element to~$X$ at each time step $i\in [t]$ is bounded below by~$\eps^2$ until $\vspan(U\cup \pi_1(X)) = V$, at which point the set~$X$ stops updating.
Since we can only ever add $\dim(V) - \dim(U) \leq \poly(1/\eps)$ elements to~$X$, in $\poly(1/\eps)$ steps we obtain $\vspan(U\cup \pi_1(X)) = V$ with probability at least~0.99, finishing the proof.
\end{proof}

\subsubsection{Step 5: Computing the fibre map}

Finally, we need an efficient way to compute the fibre map $x\in V \mapsto \{x'\in \F_2^n \mid (x,x') \in L\}$ using our obtained basis for~$U$ and the extra set $X\subseteq L$ from the fourth step.
This is done by decomposing $x=y+z$ for $y\in U$ and $z\in \pi_1(X)$, and then finding elements $y',z'\in \F_2^n$ for which $(y,y')$, $(z,z')\in L$.
Finding such elements $y',z'$ is significantly easier due to the construction of the sets~$U$ and~$X$, and essentially amounts to combining what was already done in previous steps.

We provide the details below, already inserted in the proof of \Cref{lem:Lag_query}, which is itself just a combination of everything that was done in these five steps.

\begin{proof}[Proof of \Cref{lem:Lag_query}]
We are given quantum query access to a 1-bounded function $g:\F_2^n \to \C$, for which~$\phi$ is a $\gamma$-approximate local maximizer satisfying $|\langle f, \phi\rangle| \geq \tau$.
Up to renaming the variable, we may assume that $\tau\leq 1/3$.
Recall that $\eps := (\gamma -\frac{1}{2})^2 \frac{\tau^8}{8}$ and that~$L$ denotes the Lagrangian of~$\phi$.
We also assume that $\Spec(g)$ $\eps$-robustly generates~$L$ (see \cref{eq:robust_gen}) and that $Q_g(L\setminus T) \geq 2\eps$ for every proper subspace $T \lneq L$.

First, using $\poly(1/\eps)$ queries to~$g$, we sample a model set~$S$ as in Step~1.
By \Cref{lem:step1}, we have $S\subseteq L$ probability at least~$0.99$;
we will condition on this event.

Let $\xi = \tau^{28}/100$, and sample $t\in [\tau^4, 2\tau^4]$ uniformly at random.
Write
\begin{align*}
    &A := A(t) = \big\{x\in \F_2^n \mid \exists y\in \F_2^n:\: |\widehat{\Delta_xg}(y)| \geq t \wedge (x,y)\in L\big\}, \\
    &A_0 := A(t+\xi) = \big\{x\in \F_2^n \mid \exists y\in \F_2^n:\: |\widehat{\Delta_xg}(y)| \geq t+\xi \wedge (x,y)\in L\big\}, \\
    &A_1 := A_S(t) = \big\{x\in \F_2^n \mid \exists y\in \F_2^n:\: |\widehat{\Delta_xg}(y)| \geq t \wedge [(x, y),\, S] = \{0\}\big\}.
\end{align*}
By Lemmas~\ref{lem:Atbound}, \ref{lem:Atregular} and \ref{lem:AtAS}, we have that
$$A_0\subseteq A \subseteq A_1, \quad |A|\geq (\tau^4/2)\cdot 2^n, \quad |A\!\setminus\! A_0| \leq \tau^{16} 2^n, \quad |A_1\!\setminus\! A| \leq \tau^{16} 2^n$$
all hold with probability at least~$0.97$.
In this event, \Cref{lem:step2} shows how to construct a unitary $\cU_{S, t}^g$ that implements
$$\ket{x} \ket{0}^{|\mathrm{anc}|+1} \longmapsto \ket{x} \big(\beta_{rej}^x \ket{w_0(x)} \ket{0} + \beta_{acc}^x \ket{w_1(x)} \ket{1}\big) \quad \text{for $x\in \F_2^n$,}$$
where $|\beta_{acc}^x|^2 + |\beta_{rej}^x|^2 = 1$, $|\beta_{acc}^x|^2 \geq 1-\tau^{16}$ if $x\in A_0$, and $|\beta_{rej}^x|^2 \geq 1-\tau^{16}$ if $x\notin A_1$.
This unitary~$\cU_{S,t}^g$ makes $\poly(1/\eps)$ oracle calls to~$g$, and uses $n\poly(1/\eps)$ additional gates and ancillas.
Suppose henceforth that all of the events above hold.

Using this unitary~$\cU_{S,t}^g$ in \Cref{lem:step3}, we obtain a quantum algorithm that makes $\poly(1/\eps)$ oracle calls to~$g$, runs in $n^{\omega+o(1)}$ time and, with probability at least~$0.98$, outputs a basis for a large subspace $U\leq V$ that is robustly contained inside $4A$:
$\dim(U) \geq n - 32/\tau^{12}$ and
$$|\{x_1, x_2, x_3, x_4\in A \mid x_1+x_2+x_3+x_4 = u\}| \geq (\tau^{20}/32)\cdot 2^{3n} \quad \text{for all $u\in U$.}$$

Assuming that the above holds, \Cref{lem:step4} tells us that, with probability at least~$0.98$, Algorithm~\ref{algo:X} returns a set $X\subseteq L$ of size $|X| = \dim(V)-\dim(U) \leq \poly(1/\tau)$ such that $\pi_1(X) \cup \{u_1, \dots, u_{\dim(U)}\}$ forms a basis of~$V$.
This algorithm makes $\poly(1/\eps)$ queries to~$g$ and takes $n^{\omega+o(1)}$ time.
We return this basis, which is then correct with probability at least~0.9 in total.

Finally, we give the oracle for the fibre map, assuming that all random events above hold.
Given $x\in \F_2^n$, in $n^{\omega+o(1)}$ time we can check if $x\in V$ using the basis
and (if so) compute its unique decomposition
$$x=y+z \quad \text{with $y\in U$, $z\in \vspan(\pi_1(X))$.}$$
If we find elements $y', z' \in \F_2^n$ such that $(y,y')$, $(z,z')\in L$, then $(x, y'+z')\in L$ and the fibre we want is given by $y'+z'+ V^\perp$.
Note that we can compute a basis of $V^\perp$ from $\pi_1(X) \cup \{u_1, \dots, u_{\dim(U)}\}$ in $n^{\omega+o(1)}$ time, so it suffices to find such elements $y',z'$.

For $z\in \vspan(\pi_1(X))$, this task is easy:
write $z = \pi_1(v_1) + \dots + \pi_1(v_k)$ with $v_1, \dots, v_k \in X$, and take $z' = \pi_2(v_1) + \dots + \pi_2(v_k)$.

For $y\in U$, we instead use the robustness property given above:
choosing $x_1, x_2, x_3 \in \F_2^n$ at random, with probability $(\tau^{20}/32)\cdot 2^{3n}$ we have that $x_1, x_2, x_3, x_4\in A$, where $x_4 := y+x_1+x_2+x_3$.
Repeating this process $\poly(1/\tau)$ times and checking whether the $x_i$ lie in~$A$ each time (using the unitary $\cU_{S, t}^g$), we obtain a tuple $(x_1, x_2, x_3, x_4)\in A^4$ with $x_1+x_2+x_3+x_4 = y$.
For each $x_i$, we perform weak Fourier-sampling on~$\Delta_{x_i}g$ $\poly(1/\tau)$ times and check for each such sample~$x_i'$ if $[(x_i, x_i'),\, S] = \{0\}$.
With high probability, we obtain a tuple $(x_1', x_2', x_3', x_4')$ such that $(x_i, x_i')\in L$ for all $i\in [4]$, and so $(y,\, x_1'+x_2'+x_3'+x_4')\in L$.
This finishes the proof.
\end{proof}

\subsection{Finding a correlating stabilizer state}
\label{sec:stab-query}

Recall that, at the start \Cref{sec:Lagrangian}, we have fixed an (unknown) stabilizer state~$\phi$ that has high correlation with~$f$:
$|\langle f, \phi\rangle| \geq \tau$.
(We no longer need to consider the randomly-projected function~$g$, only the original function~$f$.)
We then have, through \Cref{lem:Lag_query}, obtained a quantum oracle machine for its Lagrangian $L = \Lcal(\phi)$, as well as a basis for the subspace $V = \pi_1(L)$.
Our next goal is to upgrade this oracle machine for~$L$ into one for the stabilizer state~$\phi$ itself.

Intuitively, the Lagrangian~$L$ encodes the homogeneous quadratic component of the stabilizer state, together with the subspace~$V$ on a coset of which~$\phi$ is supported.
It then remains to find both the supporting coset and the ``linear part'' of~$\phi$.
This is made precise below.

We say that a function $\psi: \F_2^n \to \C$ is a \emph{non-classical quadratic phase} if it takes values in the unit circle~$S^1$ and its third multiplicative derivative vanishes:
$$\Delta_a \Delta_b \Delta_c \psi(x) = 0 \quad \text{for all $x,a,b,c \in \F_2^n$.}$$
Denoting by $|\cdot|: \F_2 \to \{0,1\}$ the natural identification map, one can show that all such functions have the form
\begin{equation*}
    \psi(x) = \alpha (-1)^{q(x)} i^{|c\cdot x|}
\end{equation*}
for a number $\alpha\in S^1$, a quadratic polynomial $q: \F_2^n \to \F_2$ and a vector $c \in \F_2^n$ (see \cite{TaoZiegler2012}).
Moreover, this formula characterizes the class: every function of the form above is a non-classical quadratic phase.

Stabilizer states are tightly connected to these functions:
every stabilizer state~$\phi$ can be expressed as
\begin{equation} \label{eq:stab}
    \phi(x) = \sqrt{2^{n-\dim(V)}} \one_{V}(x+w) \psi(x+w),
\end{equation}
where $V \leq \F_2^n$ is a subspace, $w\in \F_2^n$ is a vector, and~$\psi$ is a non-classical quadratic phase \cite{EisnerTao12}.
In terms of this description, we can write the Lagrangian $L=\Lcal(\phi)$ as
\begin{equation} \label{eq:Lag}
    L = \big\{(x,\, Mx+h) \mid x\in V,\, h\in V^\perp\big\},
\end{equation}
where $M: \F_2^n \to \F_2^n$ gives the \emph{symmetric bilinear form} associated with the non-classical quadratic phase~$\psi$:
for all $x, u, v\in V$, we have $\Delta_u \Delta_v \psi(x) = (-1)^{u \cdot Mv}$.
In this way, the Lagrangian~\eqref{eq:Lag} characterizes the stabilizer state~\eqref{eq:stab} up to a translate~$w$ and a linear phase $\alpha (-1)^{b\cdot x}$ that disappears when taking double derivatives.

The first step towards a quantum oracle machine for the stabilizer state~$\phi$ is to obtain such a machine that computes \emph{any} non-classical quadratic phase~$\psi_0$ which is ``consistent'' with the Lagrangian~$L$.
As discussed above, this amounts to integrating the bilinear form $(u,v) \mapsto u\cdot Mv$ on~$V$, which we are able to query using \Cref{lem:Lag_query}.
Note that obtaining such a quadratic would be trivial if we could divide by two:
the exponential of $x\cdot Mx/2$ would then have the required property.
However, there is no canonical (basis-free) way of defining a quadratic from its bilinear form in characteristic two.

The next lemma shows how one can do this non-canonically using few queries to~$M$.

\begin{lemma}[Integration algorithm] \label{lem:integration}
    Let $V\leq \F_2^n$ be a subspace, and let $M: \F_2^n \to \F_2^n$ be a self-adjoint linear map that we can query on~$V$.
    Then, there is a deterministic oracle machine for a non-classical quadratic phase function $\psi_0: V \to \C$ whose symmetric bilinear form is given by~$M$:
    $$\Delta_u \Delta_v \psi_0(x) = (-1)^{u \cdot Mv} \quad \text{for all $x, u, v\in V$.}$$
    This oracle machine has query complexity $O(1)$ and time complexity $n^{\omega+o(1)}$.
\end{lemma}

\begin{proof}
Our algorithm constructs a suitable non-classical quadratic~$\psi_0$ query by query, while ensuring that future queries remain consistent with what was previously decided.
To do so, it maintains a list~$\ell$ of linearly independent vectors $u_1, \dots, u_k \in V$ and a list of coefficients $c_{i,j} \in \F_2$ for $i, j\in [k]$, where~$k$ is the dimension of the subspace generated by all queries already made.
At any given time, the linear span of~$\ell$ contains all points that were previously queried, and the value of $\psi_0(x)$ for $x\in \vspan(\ell)$ is fixed (cannot get updated) while the values outside of $\vspan(\ell)$ are left undefined.
Before any queries are made, we initialize~$\ell$ to be empty and $k=0$.

Upon receiving some query $y\in V$, the algorithm checks whether~$y$ lies in the span of the current list $\ell = (u_1, \dots, u_k)$;
if $y\notin \vspan(\ell)$, it adds the element $u_{k+1} := y$ to~$\ell$, and updates $k \gets k+1$.
Define the coefficients
$$c_{i,j} = u_i\cdot Mu_j + (u_i\cdot Mu_i) (u_j\cdot Mu_j) \quad \text{for $1\leq i<j\leq k$,}$$
and $c_{i,j}=0$ for $i\geq j$.
Note that previously-defined coefficients do not change when we update the list~$\ell$, and it suffices to query~$M$ a total of~$k$ times on~$V$ to compute them all.

Informally, the coefficients above determine the classical part of~$\psi_0$, while the non-classical part is given by~$i^{|x\cdot Mx|}$.
More precisely, for $x\in \vspan(\ell)$, write~$x_j'$ for the $j$-th coefficient of~$x$ when written in the basis~$\ell$:
$x = \sum_{j=1}^k x_j' u_j$.
Note that these coefficients can be computed in time $n^{\omega+o(1)}$.
Now, define the non-classical quadratic
$$\psi_0(x) = (-1)^{\sum_{i,j=1}^k c_{i,j} x_i' x_j'} i^{|x\cdot Mx|} \quad \text{for $x\in \vspan(\ell)$.}$$
By computing the multiplicative derivatives, one checks that
$$\Delta_{u_i} \Delta_{u_j} \psi_0(x) = (-1)^{c_{i,j}+c_{j,i}} (-1)^{(u_i\cdot Mu_i) (u_j\cdot Mu_j)} \quad \text{for all $i, j\in [k]$.}$$
By definition of the coefficients~$c_{i,j}$, this equals $(-1)^{u_i \cdot Mu_j}$.
The claim now follows from bi-linearity of the map $(u, v) \mapsto \Delta_u \Delta_v \psi_0(x)$ for the quadratic~$\psi_0$ defined above.
\end{proof}

This last result gives query access to some non-classical quadratic phase $\psi_0: V \to \C$ that is consistent with the Lagrangian~$L$ obtained before.
It only remains to obtain the coset $w+V$ for the support of~$\phi$ and the linear phase $(-1)^{a\cdot x}$ that translates~$\psi_0$ into the correct quadratic phase~$\psi$.

\begin{lemma}[Querying a stabilizer state]
\label{lem:stab-query}
    Let $f: \F_2^n \to \C$ be a 1-bounded function, and let~$\phi$ be a stabilizer state such that $|\langle f, \phi\rangle| \geq \tau$.
    Let
    $$L = \big\{(x,\, Mx+h) \mid x\in V,\, h\in V^\perp\big\}$$
    be its associated Lagrangian subspace.
    Suppose we are given a basis for~$V$ and a quantum oracle machine $\Ocal_M^f$ for the fibre map $x\in V \mapsto Mx + V^\perp.$
    
    Then, there is an algorithm that makes $\poly(\log(n)/\tau)$ calls to~$f$ and to~$\Ocal_M^f$, runs in $n^{\omega+o(1)}$ time and outputs the description of $K\leq \poly(1/\tau)$ quantum oracle machines $\Ocal_1^f, \dots, \Ocal_K^f$ which satisfy the following guarantees:
    \begin{itemize}
        \item[(1)] Each~$\Ocal_i^f$ has query complexity $\poly(\Q(\Ocal_M^f)\log(n)/\tau)$ and time complexity $\T(\Ocal_M^f) \poly(\Q(\Ocal_M^f)\log(n)/\tau)$;
        \item[(2)] With probability at least~$0.8$, one of the~$\Ocal_i^f$ is a quantum oracle machine for~$\phi$.
    \end{itemize}
\end{lemma}

\begin{proof}
We apply the integration algorithm (\Cref{lem:integration}) where we replace query access to~$M$ by an error-reduced version of the quantum oracle machine~$\Ocal_M^f$ with error bound at most $1/10n$, which can be obtained using $O(\log n)$ queries to~$\Ocal_M^f$.
Since the integration algorithm queries~$M$ on at most~$n$ elements (forming a basis of all queried points for~$\phi$), with probability at least~$0.9$ no error is ever made.
We thus obtain a quantum oracle machine~$\Ocal_{\psi_0}^f$ for a non-classical quadratic phase~$\psi_0$ consistent with the Lagrangian~$L$.

Up to an (irrelevant) phase~$e^{i\theta}$, we can then write
\begin{equation} \label{eq:phiform}
    \phi(x) = \sqrt{2^{n-\dim(V)}} \one_{V}(x+w) \psi_0(x+w) (-1)^{a\cdot x},
\end{equation}
where $w, a\in \F_2^n$ are unknown.
Note that
$$\tau \leq |\langle f, \phi\rangle| \leq \E_{x\in \F_2^n} |f(x)|\sqrt{2^{n-\dim(V)}} \one_{V}(x+w) \leq \sqrt{|V|/2^n},$$
from which we conclude that $|V| \geq \tau^2 2^n$.
It follows that there are at most $1/\tau^2$ different cosets of~$V$.
Make a list $(w_1, \dots, w_m)$ of representatives for these cosets;
this list can be computed from the basis of~$V$ in time $n^{\omega+o(1)}$.
Up to redefining the vector~$a$ in \cref{eq:phiform}, we may assume that $w_i=w$ for some $i\in[m]$.

We now apply the implicit Goldreich--Levin algorithm (\Cref{thm:implicitGL})
%\footnote{Note that we cannot use the quantum Goldreich--Levin algorithm given before, as the specific quadratic~$\psi_0$ queried depends on the query itself, making its results inconsistent when queried in superposition.}
to each of the functions
$$x \mapsto f(x) \one_V(x+w_i) \overline{\psi_0(x+w_i)}$$
with parameters $\theta=\tau^2$, $\delta=1/10$.
Let $\Ocal^f_{i,1}, \dots, \Ocal^f_{i,T_i}$, $T_i \leq 4/\tau^4$, be the list of probabilistic oracle machines obtained for $i\in[m]$.
We then return the oracle machines
$$x \mapsto \sqrt{2^{n-\dim(V)}} \one_{V}(x+w_i) \Ocal_{\psi_0}^f(x+w_i) (-1)^{\Ocal_{i,t}^f(x)} \quad \text{for $i\in [m]$, $t\in [T_i]$.}$$
By \Cref{thm:implicitGL}, one of these oracle machines will compute~$\phi$ as in \cref{eq:phiform} with total probability at least~0.8, finishing the proof.
\end{proof}

\subsection{Finding a correlating quadratic}
\label{sec:quad-query}

Finally, we now transform the correlating stabilizer state~$\phi$ found above into a correlating (classical) quadratic phase $(-1)^{q(x)}$.
This is done in two parts:
we first replace the non-classical quadratic~$\psi$ by a nearby classical quadratic on~$V$, and then we extend the domain from a coset $w+V$ to the full space~$\F_2^n$.

The details are provided in the following lemma, where we record the correlation bound that will be needed for proving the implicit QGL theorem.
In order to state these bounds, we first need to introduce some new notation.
We say that a stabilizer state~$\phi$ is \emph{classical} if there is some $\theta \in [0, 2\pi)$ such that $e^{i\theta}\phi$ takes only real values.
(Writing~$\phi$ as in \cref{eq:stab}, this is equivalent to saying that $e^{i\theta}\psi$ is a classical quadratic phase $(-1)^q$.)
We define $\nc(\phi)$ to be~0 if~$\phi$ is classical and to be~1 otherwise.
We denote by $\dim(\phi)$ the dimension of the affine subspace on which~$\phi$ is supported.

\begin{lemma}[Querying a quadratic] \label{lem:quad-query}
    Let $f: \F_2^n \to \C$ be a 1-bounded function and $\eps, \delta>0$.
    Suppose we have a quantum oracle machine~$\Ocal_\phi^f$ for a stabilizer state~$\phi$ and a basis for the subspace~$V$ on a coset of which~$\phi$ is supported.
    
    Then, there is an algorithm that makes $\poly(\frac{1}{\eps} \log\frac{1}{\delta})$ queries to~$f$ and to~$\Ocal_\phi^f$ which, with probability at least $1-\delta$, outputs the description of a quantum oracle machine~$\Ocal_q^f$ for a quadratic polynomial $q: \F_2^n \to \F_2$ satisfying
    $$|\E_{x\in \F_2^n} f(x) (-1)^{q(x)}| \geq \frac{1}{\sqrt{2^{n - \dim(\phi) +\nc(\phi)}}} |\langle f, \phi\rangle| - \eps.$$
    The algorithm runs in $n^{\omega+o(1)} + \poly(\frac{1}{\eps} \log\frac{1}{\delta})n$ time, and the quantum oracle machine~$\Ocal_q^f$ has query complexity $\Q(\Ocal_\phi^f) + \poly(\frac{1}{\eps} \log\frac{1}{\delta})$ and time complexity $\T(\Ocal_\phi^f) + n^{\omega+o(1)}$.
\end{lemma}

\begin{proof}
We can write
$\phi(x) = \sqrt{2^{n-\dim(\phi)}} \one_{V}(x+w) \psi(x+w)$,
% $$\phi(x) = \sqrt{2^{n-\dim(\phi)}} \one_{V}(x+w) (-1)^{q_0(x+w)} i^{|c\cdot (x+w)|},$$
where $w \in \F_2^n$ is any point in the support of~$\phi$ and $\psi: V\to \C$ is a non-classical quadratic phase.
Note that
$$\frac{1}{\sqrt{2^{n - \dim(\phi) +\nc(\phi)}}} |\langle f, \phi\rangle| \leq \E_{x\in \F_2^n} |f(x)| \one_V(x+w) \leq \frac{|V|}{2^n},$$
and so the inequality in the statement is only non-trivial if $|V| \geq \eps 2^n$.
We will henceforth assume that this is the case (otherwise, we may just return the trivial quadratic $q\equiv 0$).
Up to multiplying~$\phi$ by $\overline{\phi(w)}/\sqrt{2^{n-\dim(\phi)}}$, we may also assume that $\psi(w)=1$.

We first query~$\Ocal_\phi^f$ on $O(\frac{1}{\eps} \log\frac{1}{\delta})$ uniformly random points to determine whether~$\phi$ is classical or not.
In the case where~$\phi$ is not classical, there is a subspace $U\leq V$ of codimension~1 such that the image of~$\phi$ is $\{-1,1\}$ on $w+U$, and is $\{-i,i\}$ on $w+V\setminus U$.
Thus, $O(\frac{1}{\eps} \log\frac{1}{\delta})$ random queries suffice to determine $\nc(\phi)$ with one-sided error~$\delta/3$.

If we determine that~$\phi$ is classical, define $\Ocal' = 2^{-(n-\dim(\phi))/2} \Ocal_\phi^f$.
In this case, $\Ocal'$ is a quantum oracle machine for a quadratic phase $(-1)^{p(x+w)}$ restricted to $x\in w+V$.

If instead we determine that~$\phi$ is not classical, write $\psi(y) = (-1)^{q_0(y)} i^{|c\cdot y|}$ for $y\in V$, where $q_0: V \to \F_2$ is a quadratic polynomial and $c\in \F_2^n$.
(We need not know what~$q_0$ and~$c$ are, only that they exist.)
One can show that, for any $g: V \to \C$, we have
$$|\E_{y\in V} g(y)i^{-|c\cdot y|}|^2 \leq |\E_{y\in V} g(y)|^2 + |\E_{y\in V} g(y)(-1)^{c\cdot y}|^2.$$
We then conclude that
\begin{align*}
    \frac{|\E_{x\in \F_2^n} f(x) \overline{\phi(x)}|^2}{2^{n-\dim(\phi)}}
    &= |\E_{x\in \F_2^n} f(x+w) \one_V(x) (-1)^{q_0(x)} i^{-|c\cdot x|}|^2 \\
    &\leq |\E_{x\in \F_2^n} f(x+w) \one_V(x) (-1)^{q_0(x)}|^2 + |\E_{x\in \F_2^n} f(x+w) \one_V(x) (-1)^{q_0(x) + c\cdot x}|^2.
\end{align*}
Denoting $q_1(x) := q_0(x) + c\cdot x$, the above inequality implies
$$\max_{j\in \{0,1\}} |\E_{x\in \F_2^n} f(x) \one_V(x+w) (-1)^{q_j(x+w)}| \geq \frac{|\langle f, \phi\rangle|}{\sqrt{2^{n-\dim(\phi)+1}}}.$$
One easily finds a quantum oracle machine~$\Ocal_j'$ for each polynomial phase $(-1)^{q_j}$ above:
\begin{equation*}
    \Ocal_j'(x) = \begin{cases}
        1 &\text{if $\Ocal_\phi^f(x) \in \{\sqrt{2^{n-\dim(\phi)}},\, i (-1)^j \sqrt{2^{n-\dim(\phi)}}\}$}, \\
        -1 &\text{otherwise.}
    \end{cases}
\end{equation*}
Using $\poly(\frac{1}{\eps} \log\frac{1}{\delta})$ queries to~$f$ and each~$\Ocal_j'$, we can estimate the two correlations above to within error~$\eps/2$ and confidence $1-\delta/3$.
Take $j\in \{0,1\}$ that attains the largest estimated correlation and define $\Ocal' = \Ocal_j'$.

Note that, in both cases above, $\Ocal'$ is a quantum oracle machine for a classical quadratic phase~$(-1)^{p}$ defined on~$V$ which satisfies
\begin{equation} \label{eq:pineq}
    |\E_{x\in \F_2^n} f(x) \one_V(x+w) (-1)^{p(x+w)}| \geq \frac{1}{\sqrt{2^{n - \dim(\phi) +\nc(\phi)}}} |\langle f, \phi\rangle| - \frac{\eps}{2}
\end{equation}
with probability at least $1-2\delta/3$.
Moreover, the complexity of~$\Ocal'$ is the same as that of~$\Ocal_\phi^f$.
It only remains to extend this function from $w+V$ to the whole space~$\F_2^n$, which we do via the choice of a complementary subspace as follows.

Let $V' \leq \F_2^n$ be a subspace of dimension $n-\dim(\phi)$ such that $V\oplus V' = \F_2^n$.
Since we have a basis for~$V$, we can find a basis for such a complementary subspace in time $n^{\omega+o(1)}$.
Write $\pi_V: \F_2^n \to V$ for the projection onto~$V$ associated with the decomposition $V\oplus V'$:
for $x\in \F_2^n$, if $x = v+v'$ where $v\in V$ and $v'\in V'$, then $\pi_V(x)=v$.
This map is clearly linear, and can be computed in time $n^{\omega+o(1)}$.
Extend the definition of the quadratic polynomial $p: V \to \F_2$ given above through this projection map:
$p(x) := p(\pi_V(x))$ for all $x\in \F_2^n$.
Noting that $\one_V(x) = \E_{y\in V^\perp} (-1)^{y\cdot x}$, we obtain from inequality~\eqref{eq:pineq} that
$$\E_{y\in V^\perp} |\E_{x\in \F_2^n} f(x) (-1)^{p(x+w) + y\cdot (x+w)}| \geq \frac{1}{\sqrt{2^{n - \dim(\phi) +\nc(\phi)}}} |\langle f, \phi\rangle| - \frac{\eps}{2}$$
with probability at least $1-2\delta/3$.

For each $y\in V^{\perp}$, the quadratic polynomial $q_y(x) := p(x+w) + y\cdot (x+w)$ is computed by the quantum oracle machine $\Ocal_y(x) = \one\{\Ocal'(\pi_V(x+w))=-1\} + y\cdot (x+w)$.
Since there are only $|V^\perp| = 2^n/|V| \leq 1/\eps$ such polynomials, we can estimate all of their correlations with~$f$ up to accuracy~$\eps/2$ using $\poly(\frac{1}{\eps} \log\frac{1}{\delta})$ random queries to~$\Ocal'$, with confidence $1-\delta/3$.
Choose some $y\in V^\perp$ that attains the highest estimated correlation.
The quadratic polynomial $q := q_y$ with corresponding oracle machine $\Ocal_q^f := \Ocal_y$ then satisfy the conclusion of the lemma.
\end{proof}

\subsection{Completing the proof}
\label{sec:proof}

We can now make use of the previous results to prove the implicit  QGL theorem (\Cref{thm:QGL}).
The idea is simple: we combine all of the ingredients given above and repeat the whole (probabilistic) process a bounded number of times, thus obtaining quantum oracle machines for several quadratic polynomials.
At the end, we estimate the correlation of each such quadratic with the original function~$f$, and choose the one whose estimated correlation is the highest.
Our analysis shows that, with high probability, this quadratic~$q$ achieves the best possible correlation of~$f$ with \emph{any} quadratic function up to an additive term~$\eps$.

\begin{proof}[Proof of \Cref{thm:QGL}]
Let~$\phi$ be an arbitrary $(\tfrac{1}{2}+\eps^2)$-approximate local maximizer for~$f$ that satisfies $|\langle f, \phi\rangle|\geq \eps$.
Let~$V_\phi$ denote the subspace on a coset of which~$\phi$ is supported.

Combining \Cref{lem:randomproj}, \Cref{lem:Lag_query} and \Cref{lem:stab-query}, we obtain a quantum algorithm that does the following:
it makes $\widetilde{O}_{\eps}(1)$ queries to~$f$, runs in $n^{\omega+o_\eps(1)}$ time and, with probability at least $p = \eps^{O(\log(1/\eps))}$, outputs a basis for~$V_\phi$ and the description of $K\leq \poly(1/\eps)$ quantum oracle machines $\Ocal_1^f, \dots, \Ocal_K^f$ such that one of the~$\Ocal_i^f$ computes~$\phi$.
Moreover, each of these oracle machines~$\Ocal_i^f$ has query complexity $\widetilde{O}_\eps(1)$ and time complexity $n^{\omega+o_\eps(1)}$.

Repeating this process $O(\frac{1}{p} \log\frac{1}{p}) = \eps^{-O(\log(1/\eps))}$ times, we obtain a list~$\ell$ of $M = \eps^{-O(\log(1/\eps))}$ quantum oracle machines and subspace bases such that the following holds with probability at least~0.99:
for \emph{every} $(\tfrac{1}{2}+\eps^2)$-approximate local maximizer~$\phi$ for~$f$ with correlation $|\langle f, \phi\rangle|\geq \eps$, the list~$\ell$ contains a quantum oracle machine~$\Ocal^f_\phi$ for~$\phi$ and a basis for its associated subspace~$V_\phi$.
Suppose we have obtained such a list~$\ell$.

Now, for each of the oracle machines and subspace bases in~$\ell$, apply the algorithm in \Cref{lem:quad-query} with parameter $\delta = 2^{-O(1/\eps)}$ and~$\eps$ substituted by~$\eps/2$.
By the union bound, with probability at least~0.99, for each pair $(\Ocal_\phi^f, V_\phi)\in \ell$ corresponding to a stabilizer state~$\phi$ we obtain a quantum oracle machine~$\Ocal_q^f$ for a quadratic polynomial $q: \F_2^n \to \F_2$ satisfying
\begin{equation} \label{eq:ncphi}
    |\E_{x\in \F_2^n} f(x) (-1)^{q(x)}| \geq \frac{1}{\sqrt{2^{n - \dim(\phi) +\nc(\phi)}}} |\langle f, \phi\rangle| - \frac{\eps}{2}.
\end{equation}
(Recall the definition of $\nc(\phi)$ from \Cref{sec:quad-query}.)
Denote the list of all oracle machines obtained in this way by~$\ell'$.
Apply quadraticity testing to each element in~$\ell'$ (with appropriate error-reduction) and remove those that fail.

Finally, use $O_\eps(1)$ extra queries to estimate the correlation of~$f$ with each quadratic oracle given in~$\ell'$ with accuracy~$\eps/2$ and return the one that attains the highest estimate.
By \Cref{lem:quad-query}, this oracle machine has query complexity $\widetilde{O}_\eps(1)$ and time complexity $n^{\omega+o_\eps(1)}$.
It suffices to show that one of the quadratic polynomials~$q$ computed by an oracle in~$\ell'$ has correlation
$$\big|\E_{x\in \F_2^n} f(x) (-1)^{q(x)} \big| \geq \max_{\text{$p$ quadratic}} \big|\E_{x\in \F_2^n} f(x) (-1)^{p(x)} \big| - \eps,$$
which we do following the argument in \cite[Lemma~4.3]{APFR}.

Let $p^*: \F_2^n \to \F_2$ be a quadratic function attaining maximum correlation with~$f$, which we may assume is at least~$\eps$ (otherwise any quadratic would do).
Consider the stabilizer state $\phi_0 := (-1)^{p^*(\cdot)}$, and denote $\gamma = 1/2+\eps^2$.
If~$\phi_0$ is a $\gamma$-approximate local maximizer of correlation with~$f$, then (as shown above) with probability at least~$0.99$ it will be represented in the list~$\ell$, and thus~$p^*$ will appear in~$\ell'$.

Now suppose~$\phi_0$ is not a $\gamma$-approximate local maximizer of correlation with~$f$.
There must then exist a ``neighbor'' stabilizer state~$\phi_1$ satisfying
$$|\langle\phi_0,\, \phi_1\rangle|^2 = 1/2 \quad \text{and} \quad |\langle f,\, \phi_1 \rangle|^2 > \gamma^{-1} |\langle f,\, \phi_0 \rangle|^2.$$
If~$\phi_1$ is a $\gamma$-approximate local maximizer, then it will appear in the list~$\ell$ with probability at least~0.99.
Otherwise, we can keep choosing stabilizer states~$\phi_{i+1}$ satisfying
$$|\langle\phi_i,\, \phi_{i+1}\rangle|^2 = 1/2 \quad \text{and} \quad |\langle f,\, \phi_{i+1} \rangle|^2 > \gamma^{-1} |\langle f,\, \phi_i \rangle|^2$$
until at last we arrive at some~$\phi_t$ which is a $\gamma$-approximate local maximizer of correlation with~$f$.
This must stop at some point because $|\langle f,\, \phi_0 \rangle| \geq \eps$ and we always have $|\langle f,\, \phi_i \rangle| \leq \|f\|_2$ by Cauchy-Schwarz.
The final stabilizer state~$\phi_t$ will then appear in list~$\ell$ with probability at least~$0.99$, and it satisfies
\begin{equation} \label{eq:corr_phi_t}
    |\langle f,\, \phi_t \rangle|^2 > \gamma^{-t} |\langle f,\, \phi_0 \rangle|^2 = (1/2+\eps^2)^{-t} \max_{\text{$p$ quadratic}} \big|\E_{x\in \F_2^n} f(x) (-1)^{p(x)} \big|^2.
\end{equation}

Let us write
$$\phi_t(x) = 2^{(n-d)/2} \one_{u+V}(x) (-1)^{q^*(x)} i^{|c\cdot x|},$$
where~$V$ is a subspace of dimension $d$, $q^*: \F_2^n \to \F_2$ is a quadratic polynomial and $u, c \in \F_2^n$ are vectors.
Since
$$\eps \leq |\langle f,\, \phi_0 \rangle| \leq |\langle f,\, \phi_t \rangle| \leq 2^{(n-d)/2} \E_{x\in \F_2^n} \one_{u+V}(x) |f(x)| = 2^{-(n-d)/2},$$
we conclude that $n-d \leq 2\log(1/\eps)$.

Next, we relate the dimension~$d$ of~$V$ with the number~$t$ of steps we took until we arrived at~$\phi_t$.
For each $0\leq i\leq t$, denote by $\dim(\phi_i)$ the dimension of the subspace on which the $i$-th stabilizer state~$\phi_i$ is supported.
Since $|\langle\phi_i,\, \phi_{i+1}\rangle|^2 = 1/2$ while $|\phi_j(\cdot)| = 2^{(n-\dim(\phi_j))/2} \one_{\supp(\phi_j)}(\cdot)$, we conclude that
$\dim(\phi_{i+1}) \geq \dim(\phi_i)-1$.
Moreover, in the case where $\dim(\phi_{i+1}) = \dim(\phi_i)-1$, the two stabilizer states~$\phi_i$ and~$\phi_{i+1}$ must be proportional to one another inside the support of~$\phi_{i+1}$.
As~$\phi_0 = (-1)^{p^*(\cdot)}$ while~$\phi_t$ has a non-trivial non-classical component~$i^{|c\cdot x|}$ iff $\nc(\phi_t)=1$, it follows that $\dim(\phi_t) \geq \dim(\phi_0) - t + \nc(\phi_t)$.
We conclude that $t \geq n- \dim(\phi_t) + \nc(\phi_t)$.

Since~$\phi_t$ is in~$\ell$, by \cref{eq:ncphi} there is in~$\ell'$ an oracle~$\Ocal_q^f$ for a quadratic~$q$ with
$$|\E_{x\in \F_2^n} f(x) (-1)^{q(x)}| \geq \frac{1}{\sqrt{2^{n - \dim(\phi_t) +\nc(\phi_t)}}} |\langle f, \phi_t\rangle| - \frac{\eps}{2} \geq \frac{1}{\sqrt{2^t}} |\langle f, \phi_t\rangle| - \frac{\eps}{2}.$$
By \cref{eq:corr_phi_t}, we conclude that
$$|\E_{x\in \F_2^n} f(x) (-1)^{q(x)}| > \frac{1}{\sqrt{2^t}} \Big(\frac{1}{2} + \eps^2\Big)^{-t/2} \max_{\text{$p$ quadratic}} \big|\E_{x\in \F_2^n} f(x) (-1)^{p(x)} \big| - \frac{\eps}{2}.$$
Since $n-d \leq 2\log(1/\eps)$, it follows that (for sufficiently small $\eps>0$)
$$|\E_{x\in \F_2^n} f(x) (-1)^{q(x)}| > \max_{\text{$p$ quadratic}} \big|\E_{x\in \F_2^n} f(x) (-1)^{p(x)} \big| - \eps,$$
finishing the proof.
\end{proof}

\section{Algorithmic sparse-shift tessellation}
% \begin{lemma}
% \label{lem:tessellation}
%      Let $\mathcal{Q}_1,\ldots,\mathcal{Q}_d$ be oracles for polynomials $q_1,\ldots,q_d\colon  \F_p^n \to \F_p$ of degree at most two defining a non-empty quadratic variety~$W$. There is a (probabilistic) classical algorithm that for every $x \in \F_p^n$ runs in time $\widetilde{O}(n\cdot2^{2d})$ and makes $\widetilde{O}(2^{2d}\cdot\log{n})$ calls to the oracles $\mathcal{Q}_i$, and with probability $0.9$ outputs $s \in \F_p^n$ such that (i) $x+s \in W$, and (ii) $\|s\|_0\leq O(d)$.\sasha{I'm not sure I understand the question. With probability 0.9 we output an $s$ satisfying both items.}
% \end{lemma}
% \begin{proof}
    
% \end{proof}
For polynomials $p_1,\dots,p_r \in \F_q[x_1,\dots,x_n]$, we denote their zero locus by
\[
Z(p_1,\dots,p_r)
\;:=\;
\{x\in \F_q^n : p_1(x)=\ldots=p_r(x)=0\} \;.
\]

For any $S\subseteq [n]$, let $p_i|_S$ denote the restriction of $p_i$ to the variables indexed by $S$.
(Equivalently, variables outside $S$ are all set to $0$.)
Define
\[
Z_S(p_1,\ldots,p_r) \;:=\; \{x\in \F_q^S : p_i|_S(x)=0 \text{ for all } i\in[r]\}\;.
\]

We will use Warning's second theorem to bound the number of roots of a low-degree variety, and its corollary.
\begin{theorem}[Warning's second theorem~\cite{W36}]\label{thm:warning}
Suppose $p_1,\dots,p_r \in \F_q[x_1,\dots,x_n]$ satisfy
\[
n > D := \sum_{i=1}^r \deg(p_i)\;.
\]
If $Z(p_1,\dots,p_r)\neq \emptyset$, then
\[
|Z(p_1,\dots,p_r)| \ge q^{\,n-D}\;.
\]
\end{theorem}

\begin{corollary}\label{cor:density}
Let $p_1,\ldots,p_n\in \F_q[x_1,\dots,x_n]$ be degree-$d$ polynomials.
If $|S|>dr$ and $Z_S(p_1,\dots,p_r)\neq\emptyset$, then
\[
\Pr_{x\sim \F_q^S}[x\in Z_S(p_1,\dots,p_r)] \;\ge\; q^{-dr}\;.
\]
\end{corollary}

\begin{proof}
We apply Warning's second theorem (\cref{thm:warning}) to the polynomials $(p_i|_S)_{i=1}^r$.
Their total degree is at most $D=dr$, so if $Z_S(p_1,\dots,p_r)\neq\emptyset$ and $|S|>dr$, then
\[
|Z_S| \ge q^{|S|-dr}.
\]
Dividing the above inequality by $q^{|S|}$ we conclude the corollary.
\end{proof}

Next, we prove the main result of this section. Namely, we give an efficient algorithm that for any input point $x\in\F_q^n$, efficiently finds a \emph{sparse} shift $s$ such that $x+s \in Z(p_1,\ldots,p_r)$. For a vector $x\in\F_q^n$, by $\supp(x)\subseteq[n]$ we denote the set of indices of non-zero elements of~$x$.

\begin{theorem}\label{thm:tessellation}
Let $p_1,\dots,p_r\in \F_q[x_1,\dots,x_n]$ be degree-$d$ polynomials with $Z(p_1,\dots,p_r)\neq\emptyset$, and $P_1,\ldots,P_r$ are oracles for these polynomials. Then there is a (probabilistic) classical algorithm that, given $x\in \F_q^n$, outputs (with probability at least $2/3$) a vector $s\in \F_q^n$ such that $x+s \in Z(p_1,\ldots,p_r)$ and 
\[
|\supp(s)|<20drq^3
 \;.
\]
This algorithm runs in time $q^{O(dr)}\cdot \widetilde{O}(n)$ and performs $q^{O(dr)}\cdot\widetilde{O}(\log{n})$ oracle calls.
\end{theorem}

\begin{proof}
First, we reduce the failure probability of the oracles $P_1,\ldots,P_r$ to $q^{-\Omega(dr)}/\log{n}$ by running each oracle $O(dr\log{q}+\log\log{n})$ times and ruling by majority. In the following, we present an algorithm that assumes \emph{exact} oracles for the polynomials $p_i$ and makes a total of $q^{O(dr)}\cdot\widetilde{O}(\log{n})$ oracle calls. By the amplification procedure above, this results in an algorithm that takes \emph{probabilistic} oracles for the polynomials $p_i$, and incurs only an extra factor of $O(dr\log{q}+\log\log{n})$ in the running time and in the number of oracle calls. We remark that this factor does not affect the asymptotics of the stated running times.

Now, we reduce the problem to the special case where $x=0$.
For all $i\in[r]$, define
\[
p_i'(s):=p_i(x+s)\;.
\]
Then $p_1',\dots,p_r'$ are still degree-$d$ polynomials, and
\[
Z(p_1',\dots,p_r') = x + Z(p_1,\dots,p_r)\neq \emptyset\;.
\]
We can simulate access to the oracles $p_i'$ by performing additional $n$ operations for each oracle call. Again, we note that this factor does not affect the asymptotics of the stated running times. Therefore, it suffices to prove the theorem in the special case $x=0$; from now on we assume that.

The algorithm iteratively constructs a sequence of vectors $s_1,\ldots,s_k\in Z(p_1,\ldots,p_r)$ satisfying 
\[
[n]=\supp(s_0) \supset \supp(s_1) \supset \ldots \supset \sup(s_k)\;,
\]
and such that $|\supp(s_k)|\leq 20drq^3$. Note that $s:=s_k$ in this case satisfies the theorem statement.

In order to construct $s_{j+1}$ from $s_j$, the algorithm samples several independent and uniformly random points from $\F_q^{\supp(s_j)}$. By Chernoff bound, most of them have support smaller than $(1-1/(2q))\cdot|\supp(s_j)|$, and by \cref{cor:density} many of them lie in $Z(p_1,\ldots,p_r)$. This implies that after $k=O(\log{n})$ iterations, the size of $\supp(s_k)$ will be bounded by $20drq^3$.

\begin{tcolorbox}[title=Algorithm~{3}: Algorithm finding a sparse shift~{$s\in Z(p_1,\ldots, p_r)$}] 
\paragraph{Input: degree-$d$ polynomials $p_1,\ldots,p_r\in\F_q[x_1,\ldots,x_n]$}
\paragraph{Output: $s\in\F_q^n$ such that $\supp(s)<20drq^3$, $s\in Z(p_1,\ldots,p_r)$}
\begin{enumerate}
    \item[] \textsf{Set} $j=0$, $s_0=1^n$, and ${t=q^{O(dr)}\cdot\log\log{n}}$.
    \item[] \textsf{While} $\supp(s_j)\geq 20drq^3$:
    \item[]
    \begin{enumerate}[label=(\arabic*), left=15pt]
        \item \textsf{Set} $S=\supp(s_j)$.
        \item \textsf{Sample} $y_1,\ldots y_t \in \F^S$ independently and uniformly at random.
        \item \textsf{If} some $i\in[t]$ satisfies 
        \begin{align*}
            &\text{(i) } y_i\in Z(p_1,\ldots,p_r), \text{ and }\\ 
            &\text{(ii) } \supp(y_i) \leq (1-1/(2q))\cdot|S|
        \end{align*}
        \item \textsf{Then:}
            \begin{enumerate}
            \item[] \textsf{Set} $j=j+1$ and $s_j=y_i$.
            \end{enumerate}
        \item \textsf{Else: Return Fail}.
    \end{enumerate}
    \item[] \textsf{Return } $s_j$.
\end{enumerate}
\end{tcolorbox}

\paragraph{\bf Analysis of the algorithm} We first argue the correctness of the algorithm. Whenever the algorithm outputs a vector $s_j$, this vector satisfies both (i) $|\supp(s_j)|<20drq^3$  and (ii) $s_j \in Z(p_1,\ldots,p_k)$ by construction. 

Next, we analyze the running time of the algorithm. Since $|\supp(s_{j+1})|\leq (1-1/(2q))\cdot|\supp(s_j)|$, the ``While'' loop stops after fewer than $2q\log{n}$ iterations. Each iteration of the while loop runs in time $O(tn+tr)$ and performs $O(tr)$ evaluations of the polynomials~$p_i$. Hence the running time of the algorithm is $O((tn+tr)q\cdot\log{n})=q^{O(dr)}\cdot\widetilde{O}(n)$, and the total number of oracle calls is $O(trq\cdot\log{n})=q^{O(dr)}\cdot\widetilde{O}(\log{n})$.

Finally, we analyze the success probability of the algorithm. To this end, we show that the $j$th iteration of the ``While'' loop fails with probability at most $1/(8q\log{n})$. Since the number of iterations is less than $2q\log{n}$, this will imply that the overall success probability is at least $3/4$. From \cref{cor:density}, $\Pr_{y_i}[y_i \in Z(p_1,\ldots,p_r)]\geq q^{-dr}$. By Chernoff's bound,
\[
\Pr_{y_i}[\,|\supp(y_i)|>(1-1/(2q))\cdot|S|\,] \leq e^{-|S|/(12q^2)}\leq q^{-dr-1} \;.
\]
Therefore, a random $y_i$ satisfies both conditions with probability at least $q^{-dr-1}$. By sampling $t=q^{O(dr)}\cdot\log\log{n}$ vectors $y_i$, we have the failure probability of each loop iteration at most $1/(8q\log{n})$.
\end{proof}

Finally, we show that given a vector $x$, a sparse shift $s$ (as in \cref{thm:tessellation}), and an evaluation of a quadratic map $Q(x+s)$, one can efficiently ``correct'' the error introduced by the shift~$s$, and compute $Q(x)$.
\begin{lemma}
\label{lem:shifting}
Let $Q\colon \F^n\to \F^n$ be an explicitly given quadratic map. There exists a deterministic algorithm that, given $x,y,s \in \F^n$ such that $y=Q(x+s)$ and $\|s\|_0\leq d$, outputs $Q(x)$ in time $O(dn^2)$.
\end{lemma}
\begin{proof}
Let $Q(x) = (x^T A_1 x+\ell_1 x + c_1, \ldots, x^T A_n x+\ell_n x + c_n)$ for matrices $A_1,\ldots,A_n\in\F^n$, vectors $\ell_1,\ldots,\ell_n\in\F^n$, and scalars $c_1,\ldots,c_n\in\F$. We will show how to compute $x^T A_i x+\ell_i x + c_i$ in time $O(dn)$. By repeating this procedure for each $i\in[n]$, we will obtain an algorithm computing $Q(x)$ in time $O(dn^2)$. To this end, we observe that
\begin{align*}
x^T A_i x +\ell_i x + c_i &= \left((x+s)^T A_i (x+s) +\ell_i (x+s) + c_i\right)- x^T A_i s - s^T A_i (x + s) -\ell_i s - c_i\\
&= y_i - x^T A_i s - s^T A_i (x + s)-\ell_i s - c_i\;,
\end{align*}
where $y_i$ is the $i$th coordinate of the input vector~$y$.
Since $\|s\|_0\leq d$, $A_i s$ and $s^T A_i$ can be naively computed in time $O(dn)$. Then the inner products  $x^T (A_i s)$, $(s^T A_i) (x + s)$ and $\ell_i s$ can be computed in time $O(n)$, resulting in overall running time of $O(dn)$ for computing one output coordinate.
\end{proof}

\section{Quantum worst-case to average-case reduction for quadratic maps}
We use the algorithmic quadratic Bogolyubov theorem (\cref{thm:QBogoAlgo}) to obtain our main application below.

\begin{theorem}\label{thm:WCAC}
Let $Q\colon \F_2^n\to\F_2^n$ be a quadratic map given by a quantum oracle to its coefficients. Let $\alpha,\delta\in(0,1)$ be constants, and let $\ALG$ be an average-case quantum algorithm for $Q$, given by a circuit of running time $T$, such that
\[
    \Pr_{\ALG,x}[\ALG(x)=Q(x)]\geq\alpha.
\]
Then, there exists a worst-case quantum algorithm $\ALG'$ for $Q$ running in time $\widetilde{O}(T+n^{5/2})$ such that
\[
    \forall x\in\F_2^n,\quad
    \Pr_{\ALG'}[\ALG'(x)=Q(x)]\geq 1-\delta.
\]
\end{theorem}

Before proving \cref{thm:WCAC}, we will need the following toolkit of quantum algorithms.

\subsection{Quantum algorithms for quadratic problems}
\subsubsection{Sub-cubic quantum verification of quadratic problems}
Let $Q\colon \F^n\to \F^n$ be a quadratic map, and let $M_1,\ldots,M_n \in \F^{n \times n}$ be the matrices corresponding to the quadratic forms defining the map $Q$; that is, $Q(x)_i = x^T M_i x$ for every $i \in [n]$. We shall need the following simple quantum procedure for verifying computation of quadratic maps in time $\tilde{O}(n^{2.5})$.

\begin{lemma}
\label{lem:qVerification}
    Let $U_{M}$ be a quantum oracle for matrices $M_1, \ldots, M_n\in\F_2^{n\times n}$, satisfying 
    \begin{equation*}
    U_M\ket{i,j,k,z}
    =\ket{i,j,k,z\oplus(M_i)_{jk}},
    \end{equation*}
    for all $i,j,k\in [n]$ and $z\in\F_2$, and quantum oracles $U_v, U_b$ for input vectors $v,b\in\F_2^n$, satisfying 
    \begin{align*}
        U_v\ket{j, z} &= \ket{j,  z \oplus v_{j}}\\
        U_b\ket{j, z} &= \ket{j,  z \oplus b_{j}}
    \end{align*}
    For every $\eps\in(0,1)$, there is a quantum algorithm $\mathsf{Q_{verify}}$ that accepts if $v^T M_i v=b_i$ for every $i\in[n]$, and rejects with probability at least $1-\eps$ otherwise. It uses $q=O(n^{5/2}\log(1/\eps))$ queries to $U_M,U_M^\dagger$, $O(n)$ queries to $U_v,U_b,U_v^\dagger,U_b^\dagger$, $O(q\log(n))$ additional one-qubit and two-qubit gates, and $O(n)$ ancillary qubits.
\end{lemma}

The proof of \cref{lem:qVerification} follows from a straightforward adaptation of \cite{AGGSS24} to the quadratic setting, and hence we defer it to \cref{apx:ver}.

\subsubsection{Random thresholds}
The algorithmic quadratic Bogolyubov theorem (\cref{thm:QBogoAlgo}) requires membership to a characteristic function of a fix set, whereas the quantum algorithm for verifying the correctness of quadratic problems will only provide us with a probabilistic test for whether an input is good. To bridge this gap, we will use the following random thresholds lemma.

\begin{lemma}\label{lem:random-thresholds}
Let $U$ be a quantum circuit of running time $S$ that preserves its input $z\in\F_2^n$ and accepts with probability $a(z)$. Fix $\tau\in(0,1/2]$, an integer $q\geq 1$, and $\xi\in(0,1)$. Then, there is an efficiently sampled family of thresholds $r_z\in[\tau,2\tau]$ with the following property.

Any algorithm making at most $q$ queries to the oracle $b_r(z):=\one_{\{a(z)\geq r_z\}}$ can be simulated with output distribution within total variation distance $\xi$ of its output distribution, averaged over $r$. The simulation uses $\poly(q,1/\tau,1/\xi)$ calls to $U,U^\dagger$ and $n^2\poly(q,1/\tau,1/\xi)$ additional gates, besides the algorithm's non-oracle operations. The threshold seed is private to the simulator.
\end{lemma}
The proof of \cref{lem:random-thresholds} follows from a straightforward adaptation of \cite{AGGSS24} to our setting, and hence we defer it to \cref{apx:thres}.

\subsection{Proof of \texorpdfstring{\cref{thm:WCAC}}{Theorem~\ref{thm:WCAC}}}
Denote $Q_i(z)=z^T A_i z+\ell_i z+c_i$ and $p(z)=\Pr[\ALG(z)=Q(z)]$. Coherently run $\ALG$ followed by the one-sided verifier from \cref{lem:qVerification}, with error probability $\eta:=\alpha/8$. Denote by $a(z)$ the success probability of the resulting circuit $U$, and observe that it satisfies $p(z)\leq a(z)\leq p(z)+\alpha/8$ and $\E_z a(z)\geq\alpha$, where both $U$ and $U^\dagger$ run in time $S=\widetilde{O}_\alpha(T+n^{5/2})$.

For any thresholds $r_z\in[\alpha/4,\alpha/2]$, define $A_r=\{z:a(z)\geq r_z\}$, and note this set has density at least $\alpha/2$, since it contains $\{z:a(z)\geq\alpha/2\}$ and
\[\alpha\leq\E_z a(z)\leq\alpha/2+\Pr_z[a(z)\geq\alpha/2].\] Moreover, $z\in A_r$ implies that $p(z)\geq\alpha/8$.

We define the worst-case algorithm $\ALG'$ in Algorithm~4. Set $\kappa_\alpha = c \cdot \alpha^7$ for a sufficiently large constant $c>0$, to be determined later. In Step~1 of the algorithm, we use the random thresholds lemma (\cref{lem:random-thresholds}) to simulate access to the good-set oracle $A_r$. Fix $x\in\F_2^n$. With that in mind, we will first consider an iteration with \emph{exact} membership access to $A_r$, for an arbitrary fixed threshold assignment $r$. Let $q=\widetilde{O}_\alpha(1)$ be an upper bound on the membership queries in one iteration of Steps~2--6 of Algorithm~4, assuming access to an exact good-set oracle.

\begin{figure}
\begin{tcolorbox}[title=Algorithm~{4}: Worst-case algorithm $\ALG'$ for computing the quadratic map $Q\colon\F_2^n\to\F_2^n$]
\paragraph{Input: $x\in\F_2^n$, average-case guarantee $\alpha\in(0,1)$, and error probability $\delta\in(0,1)$}
\paragraph{Output: $Q(x)$}

\begin{enumerate}
    \item[] Repeat the following $R:=\lceil(2/\kappa_\alpha)\log(2/\delta)\rceil$ times:
    
    \item \textsf{Simulating the good-set oracle $A_r$:}
    Apply the random thresholds lemma (\cref{lem:random-thresholds}) with query bound $q$,
    $\tau=\alpha/4$, and error $\xi=\kappa_\alpha/2$, to simulate the following steps with membership access to $A_r$.

    \item \textsf{Learning the quadratic variety:}
    Apply the algorithmic Quadratic Bogolyubov theorem (\cref{thm:QBogoAlgo}) to $A_r$ to construct implicit
    polynomial oracles $\mathcal{Q}_1,\ldots,\mathcal{Q}_d$
    defining $W$, together with a sampler $\calC$.

    \item \textsf{Computing a sparse shift:}
    Apply the algorithmic quadratic tessellation (\cref{thm:tessellation}) to find an $O_\alpha(1)$-sparse vector $s$ with $w:=x+s\in W$.

    \item \textsf{Sampling a decomposition:}
    Invoke $\calC(w)$ to obtain $a_1,\ldots,a_7\in A_r$
    satisfying $Q(w)=\sum_{j=1}^7Q(a_j)$.

    \item \textsf{Local correction inside the variety:}
    Invoke $\ALG$ on the seven points and set
    \[
        y:=\sum_{j=1}^7\ALG(a_j).
    \]

    \item \textsf{Shifting back to $x$:}
    Use the quadratic shifting lemma (\cref{lem:shifting}) to compute $b\in\F_2^n$ with
    \[
        b_i:=y_i+x^T A_i s+s^T A_i(x+s)+\ell_i s,
        \quad i\in[n].
    \]

    \item \textsf{Verification:}
    Verify $b$ by invoking the quadratic verification lemma (\cref{lem:qVerification}) with error $\delta/(2R)$. If accepted, return $b$;
    otherwise proceed to the next iteration.
\end{enumerate}

If no candidate is accepted, return $0^n$.
\end{tcolorbox}
\end{figure}

By \cref{thm:QBogoAlgo}, the algorithmic quadratic Bogolyubov theorem produces a valid non-empty quadratic variety $W$ and its associated oracles with probability at least $2/3$. Conditional on this event, the sparse-shift step succeeds with probability at least $2/3$, and the sampler then returns a valid quadratic decomposition with probability at least $9/10$. On these events,
\[
    a_1,\ldots,a_7\in A_r,
    \quad Q(w)=\sum_{j=1}^7 Q(a_j).
\]

Note that the seven fresh executions of $\ALG$ are simultaneously correct with probability at least $(\alpha/8)^7$, in which case $y=Q(x+s)$, and expansion gives
\[
    y_i+x^T A_i s+s^T A_i(x+s)+\ell_i s=Q_i(x).
\]
Thus, for every $r$, the iteration with the exact oracle produces $Q(x)$ with probability at least $\kappa_\alpha = \Omega(\alpha^7)$. Here, the dependence on the thresholds is only through membership queries. Hence, the iteration produces $Q(x)$ with probability at least $\kappa_\alpha-\xi=\kappa_\alpha/2$.  Since final verification always accepts correct candidates and accepts each incorrect candidate with probability at most $\delta/(2R)$, a union bound gives
\[
    \Pr[\ALG'(x)\neq Q(x)]
    \leq (1-\kappa_\alpha/2)^R
          +R\frac{\delta}{2R}
    \leq\delta.
\]

It remains to bound the running time. We use \cref{thm:QBogoAlgo}, while noting that construction, sampling, and each invocation of a returned polynomial evaluator use $\widetilde{O}_\alpha(1)$ membership queries and $\widetilde{O}_\alpha(n^{\omega+o(1)})$ other operations, where $\omega<5/2$ is the matrix multiplication exponent. By \cref{thm:tessellation}, the sparse-shift step uses only $\widetilde{O}_\alpha(\log n)$ polynomial evaluations, and their amplification introduces only polylogarithmic factors. In turn, the entire iteration using an exact oracle makes at most $q=\widetilde{O}_\alpha(1)$ membership queries.

Note that the seven calls to $\ALG$ incur runtime of $O(T)$. The sparse correction only adds $O_\alpha(n^2)$ operations, since for each $i$ the products $A_i s$ and $s^T A_i$ require only $O_\alpha(n)$ coefficients. Thus the non-oracle operations per iteration take $\widetilde{O}_\alpha(T+n^{\omega+o(1)})$ time. By~\cref{lem:random-thresholds}, the overhead of simulating oracle operations is
\[
    (S+n^2)\poly(q,1/\alpha,1/\kappa_\alpha)
    =\widetilde{O}_\alpha(T+n^{5/2}).
\]

Finally, verification takes $\widetilde{O}(n^{5/2}\log(R/\delta))$ operations per check. Since $R=O_{\alpha,\delta}(1)$, the overall running time is $\widetilde{O}_{\alpha,\delta}(T+n^{5/2})$, as claimed. This concludes the proof of~\cref{thm:WCAC}.

\appendix
\section{Classical worst-case to average-case reductions for polynomial maps}
\label{sec:nonuniform}

In a very recent work, Hirahara and Shimizu gave an elegant non-uniform worst-case to average-case reduction for all linear problems in the classical setting, and proved that non-uniformity is necessary~\cite{HS26}. In this section, we show that their result generalizes to degree-$d$ polynomial maps for every constant~$d$. We emphasize that the results in this section are not novel contributions of this work, but rather straightforward generalizations of the results of~\cite{HS26} to higher-degree polynomial maps.

In~\cref{sec:nonuniform}, we show that there is an efficient classical \emph{non-uniform} worst-case to average-case reduction for all degree-$d$ polynomial maps. In~\cref{sec:uniform}, we show that no such non-trivial classical \emph{uniform} reductions exist for degree-$d$ maps.

Throughout this section we assume that $\F$ is a finite field.

\subsection{Non-uniform reductions}
The main result of this section is a non-uniform classical worst-case to average-case reduction, running in time $n^d$ and making only a constant number of queries to the average-case algorithm, for all degree-$d$ maps.
\begin{restatable}{theorem}{nonuniformthm}\label{thm:nonuniform}
Let $d\geq1$ and $\alpha,\delta\in(0,1)$ be constants, and let $p=(p_1,\ldots,p_n)\colon \F^n\to \F^n$ be a degree-$d$ map. Let $\mathcal{A}$ be an average-case non-uniform algorithm for $p$ running in time~$T$ and satisfying 
\[
\Pr_{\mathcal{A},x}[\mathcal{A}(x)=p(x)]\geq \alpha \;.
\]
Then there exists a worst-case non-uniform algorithm $\mathcal{A}'$ for $p$ running in time~$O(T+n^d)$ and satisfying
\[
\forall x\in\F^n,\; \Pr_{\mathcal{A}'}[\mathcal{A}'(x)=p(x)]\geq 1-\delta \;.
\]
\end{restatable}

We largely follow the proof of~\cite{HS26}. In particular, we will use algorithms with Trevisan-Vadhan advice.

\begin{definition}[Non-uniform algorithms with Trevisan-Vadhan advice]
For functions $m\colon\N\to\N$ and $\alpha\colon\N\times\{0,1\}^*\to\{0,1\}^*$, we say that a randomized algorithm $\mathcal{A}$ that takes as input $x$ of length~$n$, $m(n)$ uniformly random bits $r\in\{0,1\}^{m(n)}$, and the advice string $\alpha(n, r)$, i.e., $\mathcal{A}(x, r, \alpha(n,r))$, is a non-uniform algorithm with Trevisan-Vadhan advice $\alpha$.
\end{definition}

By fixing the ``best'' randomness $r$ and the corresponding Trevisan-Vadhan advice $\alpha$, one can turn a non-uniform algorithm with Trevisan-Vadhan advice into a non-uniform algorithm.
\begin{lemma}[Lemma~3.3 in~\cite{HS26}]\label{lem:fromTVtoNU}
    Let $f\colon\{0,1\}^*\to\{0,1\}^*$ be a function. Let $\mathcal{B}$ be a non-uniform algorithm with Trevisan-Vadhan advice running in time $T$. Then there exists a deterministic non-uniform algorithm $\mathcal{C}$ running in time $O(T)$ and satisfying
    \[
\Pr_{x}[\mathcal{C}(x)=f(x)]\geq \Pr_{\mathcal{B},x}[\mathcal{B}(x)=f(x)] \;.
\]
\end{lemma}

We will use the following algorithm for verifying an evaluation of a polynomial map.
\begin{lemma}[Verification of polynomial evaluation]\label{lem:verification}
    Let $d\geq1$ and $\eps\in(0,1)$ be constants, and let $p=(p_1,\ldots,p_n)\colon \F^n\to \F^n$ be a degree-$d$ map. There exists a non-uniform algorithm $\mathcal{V}$ with Trevisan-Vadhan advice running in time $O(n^d)$ satisfying the following for every $x,y\in\F^n$. If $y=p(x)$, $\mathcal{V}(x,y)$ always returns~1; if $y\neq p(x)$, the algorithm $\mathcal{V}(x,y)$ returns~$0$ with probability at least $1-\eps$.
\end{lemma}
\begin{proof}
For a vector $r \in\F^n$, let $p_r\colon\F^n\to\F$ be the degree-$d$ polynomial defined as \[p_r(x) = \sum_{i=1}^{n} r_i \cdot p_i(x)\;.\]
    
     The algorithm $\mathcal{V}$ samples a uniformly random $r\in\F^n$, and takes as Trevisan-Vadhan advice all $\binom{n+d}{d}=O(n^d)$ coefficients of the degree-$d$ polynomial $p_r$. Now the algorithm computes $p_r(x)$ in time $O(n^d)$ and computes $y_r=\sum_{i=1}^{n} r_i y_i$ in time $O(n)$. If $p_r(x)\neq y_r$, the algorithm returns~$0$. Note that if $y \neq p(x)$, the algorithm returns~$0$ with probability at least $1-1/|\F|$ over the choice of~$r$.
     Finally, the algorithm repeats this procedure independently $\left\lceil\log_{|\F|}(1/\eps)\right\rceil$ times to amplify the success probability to $1-\eps$. If none of the iterations of the algorithm returned~$0$, then it outputs~$1$.
\end{proof}

Next, we show how to turn an average-case algorithm into a non-uniform algorithm with Trevisan-Vadhan advice which is correct on an arbitrarily large fraction of inputs.
\begin{lemma}\label{lem:TV}
Let $d\geq1$ and $\alpha,\beta\in(0,1)$ be constants, and let $p=(p_1,\ldots,p_n)\colon \F^n\to \F^n$ be a degree-$d$ map. Let $\mathcal{A}$ be an average-case non-uniform algorithm for $p$ running in time~$T$ and satisfying 
\[
\Pr_{\mathcal{A},x}[\mathcal{A}(x)=p(x)]\geq \alpha \;.
\]
Then there exists a non-uniform algorithm $\mathcal{B}$ with Trevisan-Vadhan advice running in time~$O(T+n^d)$ and satisfying
\[
\Pr_{x,\mathcal{B}}[\mathcal{B}(x)=p(x)]\geq 1-\beta \;.
\]
\end{lemma}
\begin{proof}
   
For a vector $r \in\F^n$, let $\Delta_rp\colon\F^n\to\F^n$ be the degree-$(d-1)$ map defined as $\Delta_rp(x)=p(x+r)-p(x)$.
    
For an input $x\in\F^n$, the algorithm $\mathcal{B}$ repeats the following sequence of steps $t=\left\lceil \frac{\log(\beta/2)}{\log(1-\alpha)} \right\rceil$ times.

In each iteration, the algorithm~$\mathcal{B}$ samples a uniformly random $r\in \F^n$, and takes as Trevisan-Vadhan advice the coefficients of the map $\Delta_rp$. Since $\Delta_rp$ is a degree-$(d-1)$ map, the number of monomials for each output coordinate is at most $\binom{n+d-1}{d-1}=O(n^{d-1})$, and, thus, the map $\Delta_rp$ is described using $O(n^d)$ coefficients from~$\F$. The algorithm then evaluates $\Delta_rp(x)$ in time $O(n^d)$, and uses the average-case algorithm $\mathcal{A}$ to compute $z=\mathcal{A}(x+r)$, a candidate for $p(x+r)$. From this, the algorithm computes $y = z-\Delta_rp(x)$ in time $O(n)$ as a candidate for the value of $p(x)$. Now the algorithm $\mathcal{B}$ verifies if $y=p(x)$ using \cref{lem:verification} with error probability $\eps=\beta/(2t)$. If the verification algorithm claims that $y=p(x)$, the algorithm~$\mathcal{B}$ outputs~$y$; otherwise, it proceeds to the next iteration.

The algorithm $\mathcal{B}$ performs $t=O(1)$ calls to the algorithm $\mathcal{A}$ and performs $O(tn^d)=O(n^d)$ additional operations. Thus, the running time of $\mathcal{B}$ is $O(T+n^d)$.

By the union bound, with probability at least $1-\beta/2$ all calls to the verification algorithm from \cref{lem:verification} return correct outputs. In this case, the algorithm $\mathcal{B}$ never outputs a wrong~$y$. Finally, by the choice of $t$ and the guarantee of the algorithm~$\mathcal{A}$, at least one of the $t$ calls to $\mathcal{A}$ to compute $p(x+r)$ returns the correct output with probability at least $1-\beta/2$. Therefore, with probability at least $1-\beta$, the algorithm $\mathcal{B}$ computes $p(x)$ correctly.
\end{proof}

We are now ready to prove the main result of this section, \cref{thm:nonuniform}.
\nonuniformthm*
\begin{proof}
 First, from~\cref{lem:TV} with $\beta=\delta/2^{d+1}$, there exists a non-uniform algorithm $\mathcal{B}$ with Trevisan-Vadhan advice running in time $O(T+n^d)$ and satisfying
\[
\Pr_{x,\mathcal{B}}[\mathcal{B}(x)=p(x)]\geq 1-\delta/2^{d+1} \;.
\]
Next, from~\cref{lem:fromTVtoNU}, there is a non-uniform algorithm $\mathcal{C}$ running in time $O(T+n^d)$ and satisfying
\[
\Pr_{x}[\mathcal{C}(x)=p(x)] \geq 1-\delta/2^{d+1}\;.
\]
Finally, we use the following inclusion-exclusion formula for a degree-$d$ polynomial~$p$. For every $x, r_1,\ldots,r_{d+1}\in\F^n$
    \begin{align*}\label{eq:incl-excl}
    \sum_{S\subseteq[d+1]}(-1)^{|S|} \cdot p\left(x+\sum_{i\in S} r_i\right) =0\;.
    \end{align*}
The algorithm $\mathcal{A}'$ samples $r_1,\ldots,r_{d+1}$, and computes $p\left(x+\sum_{i\in S} r_i\right)$ for all $S\neq\emptyset$ using the algorithm~$\mathcal{C}$. By the union bound, all $2^{d+1}-1$ evaluations of the algorithm~$\mathcal{C}$ are correct with probability more than $1-\delta$. By summing them up (with appropriate signs $(-1)^{|S|+1}$), we obtain $p(x)$ with probability more than $1-\delta$. Finally, the algorithm makes $2^{d+1}-1$ calls to the algorithm $\mathcal{C}$ and performs $O(n2^d)$ additional operations. Since $d$ is constant, the total running time of $\mathcal{A}'$ is $O(T+n^d)$.
\end{proof}

\subsection{(Impossibility of) uniform reductions}\label{sec:uniform}
As in the previous section, we follow the high-level idea of the proof from~\cite{HS26}.
\begin{definition}[Random self-reduction]
We say that a randomized algorithm $\mathcal{A}^{p,\mathcal{O}}$ with access to the coefficients of a polynomial map $p\colon\F^n\to\F^n$ and an oracle $\mathcal{O}\colon\F^n\to\F^n$ is an \emph{$\eps$-tolerant random self-reduction} for $p$ if for every algorithm $\mathcal{O}$ satisfying
\[
\Pr_{x,\mathcal{O}}[\mathcal{O}(x)=p(x)] \geq \eps\;,
\]
we have that 
\[
\forall x\in\F^n,\; \Pr_{\mathcal{A},\mathcal{O}}[\mathcal{A}^{p,\mathcal{O}}(x)=p(x)]\geq 2/3\;.
\]
\end{definition}
We remark that the main result of this work is a single quantum self-reduction algorithm $\mathcal{A}^{p,\mathcal{O}}$ that works for \emph{all} quadratic maps~$p$. Similarly, the result in \cref{sec:nonuniform} is a single classical non-uniform self-reduction that works for all polynomial maps~$p$. In the following theorem, we show that there is no such single reduction that works for all polynomial maps~$p$ with running time $o(n^{d+1})$ (and, of course, there is the na\"ive evaluation algorithm running in time $O(n^{d+1})$).
\begin{theorem}
Let $d\geq1$ be a constant. There is no uniform $\eps$-tolerant random self-reduction $\mathcal{A}^{p, \mathcal{O}}$ running in time $t=o(n^{d+1})$ that works for all degree-$d$ polynomial maps for any $\eps\leq 1/|\F|$.
\end{theorem}
\begin{proof}
    For an index $i\in[n]$, and a $d$-element subset $S=\{s_1,\ldots,s_d\} \subseteq[n]$, let $p_{i,S}=(p_1,\ldots,p_n)\colon\F^n\to\F^n$ be the polynomial map such that $p_j=0$ for $j\neq i$, and $p_i(x)=\prod_{s \in S}x_s$.
    Let~$\mathcal{P}$ be the uniform distribution over all polynomial maps $p_{i,S}$. We note that for every polynomial map $p_{i,S}$,
    \[
    \Pr_x[p_{i,S}(x)=0]=1-(1-1/|\F|)^d\geq 1/|\F|\geq \eps\;.
    \]
    Therefore, the oracle $\mathcal{O}_0$ outputting zero for all input points~$x$ satisfies
    \[\Pr_{x,\mathcal{O}_0}[\mathcal{O}_0(x)=p(x)] \geq \eps\;\]
    for each polynomial map $p_{i,S}$.

    Assume toward a contradiction that there exists a uniform random self-reduction $\mathcal{A}^{p,\mathcal{O}}$ for all degree-$d$ polynomial maps.
    In particular, we have that
    \[
    \forall x\in\F^n,\;\Pr_{\substack{\mathcal{A},\mathcal{O}\\p\sim\mathcal{P}}}[\mathcal{A}^{p,\mathcal{O}}(x)=p(x)]\geq 2/3\;.
    \]
    By fixing the oracle $\mathcal{O}=\mathcal{O}_0$ to always output~$0$, fixing $x=1^n$, and fixing the ``best'' randomness of the algorithm $\mathcal{A}$, we obtain a deterministic algorithm $\mathcal{B}$ satisfying 
    \[
    \Pr_{\substack{p\sim\mathcal{P}}}[\mathcal{B}^{p}(1^n)=p(1^n)]\geq 2/3\;.
    \]

    We remark that for a polynomial map $p_{i,S}$, $p_{i,S}(1^n)=e_i$, where $e_i\in\F^n$ is the $i$-th standard basis vector. Therefore, the deterministic algorithm $\mathcal{B}$ is able to identify $i$ with probability at least $2/3$ by looking at only $t=o(n^{d+1})$ coefficients of $p_{i,S}$. Below, we show that this leads to a contradiction.

For $p_{i,S}\sim\mathcal{P}$, the map $p_{i,S}$ has exactly one
non-zero coefficient among the $N=n\binom{n}{d}=\Theta(n^{d+1})$ possible coefficients of the form $(i,S)$. Therefore, the $t$ adaptive coefficient queries made by $\mathcal{B}$ hit the unique non-zero coefficient with probability at most $t/N=o(1)$. Next, we condition on the event that the queries of $\mathcal{B}$ did not hit the non-zero coefficient of $p_{i,S}$. In this case, all queries of the algorithm $\mathcal{B}$ to the coefficients of $p_{i,S}$ are answered with zeros, and the output of $\mathcal{B}$ is fixed. If the output of $\mathcal{B}$ is $e_j$, then it is correct only if $i=j$ which corresponds to at most $\binom{n}{d}$ possible choices of $(i, S)$. While the number of polynomials $p_{i,S}$ consistent with the $t$ queries of $\mathcal{B}$ is $N-t$. Therefore, in this case $\mathcal{B}$ succeeds with probability at most $\binom{n}{d}/(N-t)=O(1/n)$. Thus, the overall success probability of $\mathcal{B}$ is $o(1)$, contradicting our assumption that there exists a uniform $\eps$-tolerant self-reduction for all degree-$d$ polynomial maps.
\end{proof}

\section{Quantum algorithms}
\subsection{Proof of~\texorpdfstring{\cref{lem:qVerification}}{Lemma~\ref{lem:qVerification}}}
\label{apx:ver}
The proof follows from a straightforward adaptation of the linear verification procedure in~\cite[Lemma~5.1]{AGGSS24} to the quadratic setting.

We use fixed-point quantum search. First query each coordinate of $v$ and $b$ once and store the results in registers $V$ and $B$. We construct an exact Boolean oracle for
\[
    h(i):=\one_{\{v^T M_i v\neq b_i\}} \quad \forall i\in[n].
\]
Given $\ket{i}$, initialize a field accumulator to zero and loop over the fixed pairs $(j,k)\in[n]^2$. For each pair, query $(M_i)_{jk}$ and compute
\[
    \sum_{j,k\in[n]}v_j(M_i)_{jk}v_k=v^T M_i v,
\]
then implement
\[
    D\ket{i,t,0_{\mathrm{work}}}=\ket{i,t\oplus h(i),0_{\mathrm{work}}}.
\]
Note that each invocation of $D$ uses $O(n^2)$ matrix-oracle queries and $O(n^2\log(2n))$ gates. The scan through $B$ costs only $O(n\log(2n))$ gates, and in turn, the required workspace is $O(\log n)$ qubits.

Next, we prepare the uniform superposition $\ket{s}:=\frac1{\sqrt n}\sum_{i=1}^n\ket{i}$. If $m:=|\{i:h(i)=1\}|$ is positive, its squared overlap with the marked subspace is $m/n \geq 1/n$. Apply fixed-point amplitude amplification with this lower bound to obtain an index in the marked subspace with probability at least $1-\eps$, using $L=O(\sqrt n\log(2/\eps))$ calls to $D,D^\dagger$. Its phase sequence depends only on $n,\eps$, so it can be applied uniformly obliviously to $m$. We can implement phase rotations on the marked subspace by computing $h(i)$, rotating the answer qubit, and uncomputing. For rotations around $\ket{s}$, we use Hadamard gates, and a phase rotation on the all-zero index. These require $O(L\log(2n))$ other gates and $O(\log n)$ reusable workspace.

Finally, we evaluate $h(i)$ once more and reject if and only if it equals $1$. Note that if $Q(v)=b$, then $h$ is identically zero, so acceptance is certain. Otherwise, the amplified state has a marked index with probability at least $1-\eps$, giving the required rejection probability. The total number of matrix queries is thus $O(n^2L)$, and the total additional gate count is $O(n^2L\log(2n))$, as required.

\subsection{Proof of~\texorpdfstring{\cref{lem:random-thresholds}}{Lemma~\ref{lem:random-thresholds}}}
\label{apx:thres}
The proof follows from a straightforward adaptation of the random thresholds argument in~\cite[Section 7.1]{AGGSS24} to our setting.

We choose the thresholds $r_z$ independently and uniformly from the grid $\{\tau(1+j/M):0\leq j<M\}$, where $M$ is chosen below. Purify the algorithm with the exact oracle. For a Boolean oracle $b$, let $\psi_t^b$ be its state immediately before the $t+1$ query, and let $w_{t,z}(b)$ be its query probability at $z$; hence, $\sum_z w_{t,z}(b)=1$. In the following, we write $b^z$ for $b$ with its value at $z$ flipped. The standard query hybrid argument gives
\[
    \sqrt{w_{t,z}(b^z)} \leq \sqrt{w_{t,z}(b)} +2\sum_{j<t}\sqrt{w_{j,z}(b)},
\]
and taking the Euclidean norm over $z$ gives
\begin{equation*}\label{eq:threshold-flip}
    \sum_z w_{t,z}(b^z)\leq(2t+1)^2.
\end{equation*}

Let $E_z=\{|a(z)-r_z|\leq\gamma\}$ and $\lambda=2\gamma/\tau+2/M$, so that $\Pr(E_z)\leq\lambda$. Conditioning on all thresholds except $r_z$, the query probability has two possible values, according to $b_r(z)$. Their sum is $w_{t,z}(b_r)+w_{t,z}(b_r^z)$. In turn, we have
\begin{equation}\label{eq:threshold-mass}
    \E_r\sum_z\one_{E_z}w_{t,z}(b_r)
    \leq\lambda\E_r\sum_z
        \left(w_{t,z}(b_r)+w_{t,z}(b_r^z)\right)
    \leq\lambda\left(1+(2t+1)^2\right).
\end{equation}

To simulate a query, we coherently perform $O(\gamma^{-2}\log(1/\beta))$ independent invocations using $U$, compare their mean with $r_z$, copy the comparison bit into the answer register, and finally uncompute. Use fresh workspace for each query. By a Chernoff bound, Outside $E_z$ the comparison error by $\beta$. Hence, the this procedure has error at most $2\sqrt\beta$; on $E_z$ its error is at most $2$. A straightforward hybrid argument along the computation with the exact oracle, followed by \cref{eq:threshold-mass} and Jensen's inequality, bounds the expected distance between the final pure states by
\[
    2\sum_{t=0}^{q-1} \sqrt{\lambda\bigl(1+(2t+1)^2\bigr)+\beta} =O(q^2\sqrt\lambda+q\sqrt\beta).
\]
Choose $\gamma=c\tau\xi^2/q^4$, $\beta=c\xi^2/q^2$, and let $M=Cq^4/\xi^2$, for sufficiently small absolute $c>0$ and large $C$. The bound is at most $\xi$, which also bounds the total variation distance after measurement and averaging.

Finally, observe that $(2q+1)$-wise independent thresholds suffice, as $w_{t,z}(b)$ is a multilinear polynomial of degree at most $2t$ in the oracle bits. After multiplication by $\one_{E_z}$, each monomial involves at most $2t+1$ thresholds. Thus the left side of \cref{eq:threshold-mass} has the same expectation as under full independence. For an efficient implementation, put $m=\log_2 M$ and take the first $m$ coordinates of a uniformly random polynomial of degree at most $2q$ over $\F_{2^N}$, evaluated at distinct input addresses, where $N=\max\{n,m\}$. This uses $O(qN)$ random bits and $O(qN^2)$ reversible gates per evaluation, as required.

\section{Analysis of the \textsc{RandomProjection} algorithm}
\label{sec:randomproj}

We now prove \Cref{lem:randomproj}, concerning the \textsc{RandomProjection} algorithm (Algorithm~\ref{algo:rand_proj}).
It follows from the analysis done in \cite{ChenGYZ25, APFR}.

For $\eps>0$, we say that a function $g: \F_2^n \to \C$ \emph{$\eps$-robustly generates} a Lagrangian~$L$ if the following holds:
for every set $F\subseteq \F_2^{2n}$ satisfying $Q_g(\Spec(g)\setminus F) \leq \eps$, we have $L \subseteq \vspan(F)$.
Recall that~$V_{a,b}^\sigma$ is the $\sigma$-eigenspace of the Weyl operator~$W(a,b)$, and $\Pi_{a,b}^{\sigma}$ is the orthogonal projector onto~$V_{a,b}^\sigma$.
We will need the following lemmas, which we take from \cite{APFR}:

\begin{lemma}[Lemma~3.10] \label{lem:boost}
    Let~$f:\F_2^n\to \C$ be a function and suppose~$\phi\in V_{a,b}^{\sigma}$ is a stabilizer state.
    If $(a,b)\not\in \Spec(f)$, then the function $f' := \Pi_{a,b}^{\sigma}f$ satisfies
    \begin{equation*}
        \frac{|\langle f',\phi\rangle|^2 }{\|f'\|_{2}^2} > 1.08\frac{|\langle f, \phi\rangle|^2}{\|f\|_{2}^2}.
    \end{equation*}
    Moreover, if~$\phi$ is a $\gamma$-approximate local maximizer for~$f$, then it is also a $\gamma$-approximate local maximizer for~$f'$.
\end{lemma}

\begin{lemma}[Lemma~3.11] \label{lem:nonrobust}
    Let~$\gamma\in (\tfrac{1}{2}, 1)$, $\tau>0$ and  $\eps = (\gamma  -\frac{1}{2})^2\tau^8/8$.
    Let~$f:\F_2^n\to\C$ be a function and let~$\phi$ be a $\gamma$-approximate local maximizer for~$f$ such that $|\langle f, \phi\rangle| \geq \tau$.
    Suppose that~$f$ does not $\eps$-robustly generate~$\mathcal L(\phi)$.
    Then,
    \begin{equation*}
        Q_f\big(\mathcal L(\phi)\setminus \Spec(f)\big) \geq \eps.
    \end{equation*}
\end{lemma}

\begin{lemma}[Lemma~3.13] \label{lem:Qfsmooth}
    Let $f: \F_2^n\to \C$.
    For $\gamma \in (\tfrac{1}{2}, 1)$, let~$\phi$ be a $\gamma$-approximate local maximizer for~$f$ such that $|\langle f, \phi\rangle| \geq\tau$.
    Then, for every proper subspace $T\lneq \mathcal L(\phi)$, we have
    \begin{equation*}
        Q_f\big(\mathcal L(\phi)\setminus T\big) \geq \tfrac{1}{4} \big(\gamma - \tfrac{1}{2}\big)^2 \tau^8.
    \end{equation*}
\end{lemma}

\begin{proof}[Proof of \Cref{lem:randomproj}]
Recall how Algorithm~\ref{algo:rand_proj} works.
We have quantum query access to a 1-bounded function~$f$, and project it $t := \lceil\log_{1.08}(1/\tau^2)\rceil$ times into randomly chosen Weyl eigenspaces as follows.
We set $f_0=f$ and, for $1\leq i\leq t$, we sample $(a_i,b_i)$ from the weak convoluted distribution~$\widetilde{Q}_{f_{i-1}}$ of the previous function~$f_{i-1}$.
We then sample a uniformly random sign $\sigma_i \in \{-1,1\}$ and define $f_i := \Pi_{a_i,b_i}^{\sigma_i} f_{i-1}$.
At the end, we choose $s\in \{0,1,\dots,t\}$ uniformly at random and return (an oracle machine for) the function~$f_s$.

The analysis is done with help from the following conditions, where $g:\F_2^n\to \C$ is a given function:
\begin{itemize}
    \item Base condition $\mathsf{BC}(g)$: $\|g\|_\infty\leq 1$, $\phi$ is a $\gamma$-approximate local maximizer for~$g$ and $|\langle g,\phi\rangle| \geq \tau$.
    \item Robust generation $\mathsf{RG}(g)$: $g$ $\eps$-robustly generates $L=\Lcal(\phi)$.
\end{itemize}
Moreover, for $j\in [t]$, define the random event
\begin{equation} \label{eq:eventEj}
    E_j = \big\{(a_j,b_j) \in L\!\setminus\! \Spec(f_{j-1}) \,\wedge\, \phi \in V_{a_j,b_j}^{\sigma_j} \big\}.
\end{equation}

Note that, if $\bigwedge_{j=1}^i E_j$ holds for some $i\geq 1$, then by \Cref{lem:boost} we have
\begin{equation} \label{eq:boost}
    \frac{|\langle f_i, \phi\rangle|^2 }{\|f_i\|_{2}^2} > 1.08 \frac{|\langle f_{i-1}, \phi\rangle|^2 }{\|f_{i-1}\|_{2}^2} > 1.08^i \frac{|\langle f_0, \phi\rangle|^2}{\|f_0\|_{2}^2} > 1.08^i \tau^2.
\end{equation}
Moreover, as~$\phi$ is a $\gamma$-approximate local maximizer for $f=f_0$, it will also be a $\gamma$-approximate local maximizer for~$f_i$.
In other words, $\bigwedge_{j=1}^i E_j$ implies $\mathsf{BC}(f_i)$, but with an exponential boost in ``energy''.

We will show that, with probability at least $(\tau^8\eps/2)^{t+1}$, there exists some $s\in \{0, 1, \dots, t\}$ for which the event
\begin{equation} \label{eq:good_event}
    \bigwedge_{j=1}^{s} E_j \wedge \mathsf{RG}(f_s)
\end{equation}
holds.
To start, if $\mathsf{RG}(f_0)$ holds, then we are done.
Otherwise, \Cref{lem:nonrobust} implies that $Q_{f_0}(L\setminus \Spec(f_0)) \geq \eps$, and so
$$\Pr[E_1] = \widetilde{Q}_{f_0}(L\setminus \Spec(f_0)) \cdot 1/2 \geq \tau^8 \eps/2.$$
We condition on this event~$E_1$.

In general, if for some $i\in [t]$ we condition on $\bigwedge_{j=1}^i E_j$, then there are two options.
The first is that $\mathsf{RG}(f_i)$ holds, in which case we are done.
The second is that $\phi$ is a $\gamma$-approximate local maximizer for~$f_i$ and $\neg \mathsf{RG}(f_i)$, in which case \Cref{lem:nonrobust} implies that $Q_{f_i}(L\setminus \Spec(f_i)) \geq \eps$;
it follows that
$$\Pr\bigg[\bigwedge_{j=1}^{i+1} E_j \mid \bigwedge_{j=1}^i E_j \wedge \neg \mathsf{RG}(f_i)\bigg] = \widetilde{Q}_{f_i}(L\setminus \Spec(f_i)) \cdot \frac{1}{2} \geq \frac{\tau^8\eps}{2}.$$

Since $1.08^t \geq 1/\tau^2$ by definition, it follows from Cauchy-Schwarz that $\bigwedge_{j=1}^t E_j = \emptyset$.
This process must then finish by time~$t$, and the probability that it ends at some step~$s$ satisfying~\eqref{eq:good_event} is at least $(\tau^8\eps/2)^{t+1}$.
In this case, a uniformly random~$s$ will be the correct one with probability $1/(t+1)$, and all properties in the statement of the lemma will be satisfied.
(Note that property~(4) follows from \Cref{lem:Qfsmooth}.)

The time and query complexities follow, since
\begin{align*}
    f_j(x) &= \frac{f_{j-1}(x) + \sigma_j (W(a_j, b_j)f_{j-1})(x)}{2} \\
    &= \frac{f_{j-1}(x) + \sigma_j (-i)^{|a_j\circ b_j|}(-1)^{b_j\cdot x} f_{j-1}(x+a_j)}{2}
\end{align*}
and thus a query to~$f_j$ can be made using~$2^j$ queries to $f_0=f$ and $O(2^j n)$ time.
\end{proof}

\section{Proof of the local counting lemma in characteristic 2}\label{app:counting}

Recall that for functions $f_1,\ldots,f_7:G\to\R$, define
\begin{align*}
\Lambda(f_1,\ldots,f_7)
={}&\E_{x_1,x_2,x_3\in G}
f_1(x_1)f_2(x_2)f_3(x_3)f_4(x_1+x_2)\\
&\qquad\qquad\cdot f_5(x_1+x_3)f_6(x_2+x_3)
f_7(x_1+x_2+x_3).
\end{align*}

Our goal is to prove \Cref{prop:relative_counting}, which is restated below for the reader's convenience.

\begin{corollary}[Relative counting lemma]\label{cor:relative_counting}
There exists an absolute constant $C>0$ such that the following holds.
Let $\eps>0$ and let $W_0\subseteq G$ be a quadratic variety of complexity $(0,d_2)$ that contains $0$ and has rank $\rk(W_0) \geq C(d+\log(1/\eps))$.
Then, for any $1$-bounded functions
$f_1,\ldots,f_7:W_0\to\C$, identified with their extensions by zero
to $G$, one has
\[|\Lambda(f_1,\ldots,f_7)|
\leq
\left(\min_{i\in[7]}\|f_i\|_{U^3(W_0)}
+\eps\right)\Lambda(\one_{W_0}).\]
\end{corollary}

\subsection{Quadratic varieties in characteristic 2 and Gowers cubes}
\label{sec:quadratic-background}

Denote by $\beta_q$ the bilinear form associated with a quadratic polynomial $q$, as defined in Section \ref{sec:quadtools}.
Its radical is
\[\operatorname{rad}(\beta_q)
=\{h\in G:\beta_q(h,k)=0\text{ for every }k\in G\},\]
and its rank is the rank of the linear map $T_q: G\longrightarrow G^*$ defined by $h\mapsto \beta_q(h,\mathord\cdot)$.
Thus
\[\rk(\beta_q)=\dim G-\dim\operatorname{rad}(\beta_q).\]

Throughout this section, we shall consider a quadratic variety $W$ of complexity $(0,d)$
containing $0$.  After adding the value at $0$ to each defining
quadratic function, we may and shall write
\begin{equation}\label{eq:variety-equations}
W=\{x\in G:q(x)=0\},
\qquad q=(q_1,\ldots,q_d):G\longrightarrow\F_2^d,
\qquad q_j(0)=0.
\end{equation}
Write $\beta_j=\beta_{q_j}$, set
\[\beta(x,y)=(\beta_1(x,y),\ldots,\beta_d(x,y)),\]
and define the associated bilinear variety $B$ by
\begin{equation}\label{eq:bilinvariety-equations}
B=\{(x,y)\in G^2:\beta(x,y)=0\}.
\end{equation}
For $\lambda\in\F_2^d$, write
\[q_\lambda=\sum_{j=1}^d\lambda_jq_j,
\qquad \beta_\lambda=\sum_{j=1}^d\lambda_j\beta_j,
\qquad T_\lambda x=\beta_\lambda(x,\mathord\cdot).\]
The \emph{rank of the quadratic variety} $W$ is then
\begin{equation}\label{eq:rank-system}
\rk(W)=\min_{\lambda\in\F_2^d\setminus\{0\}}\rk(T_\lambda).
\end{equation}

The following elementary exponential-sum estimate will be used
repeatedly; see for instance \cite{Hatami.2019}.

\begin{fact}[Quadratic exponential sums of high rank are small]
\label{fct:expsum}
Let $q:G\to\F_2$ be quadratic, let $\ell:G\to\F_2$ be linear, and
suppose that $\beta_q$ has rank $r$.  Then
\[\left|\E_{x\in G}(-1)^{q(x)+\ell(x)}\right|\leq2^{-r/2}.\]
\end{fact}

\begin{proof}
Let $S=\E_{x\in G}(-1)^{q(x)+\ell(x)}$.  By definition of $\beta_q$,
\begin{align*}
|S|^2
&=\E_{x,h\in G}(-1)^{q(x+h)+q(x)+\ell(h)}\\
&=\E_{h\in G}(-1)^{q(h)+q(0)+\ell(h)}
\E_{x\in G}(-1)^{\beta_q(x,h)}.
\end{align*}
The inner average vanishes unless $h\in\operatorname{rad}(\beta_q)$.
The radical has size $2^{n-r}$, and hence $|S|^2\leq2^{-r}$.
\end{proof}

The following size estimates follow directly from Fact~\ref{fct:expsum} above, upon expanding the indicator of $W$ as
\[\one_W(x)=\prod_{j=1}^d \left(\E_{\lambda_j\in \F_2}(-1)^{\lambda_j q_j(x)}\right)=\E_{\lambda_1,\dots,\lambda_d\in \F_2}(-1)^{q_\lambda(x)},\]
and similarly
\[\one_B(x,y)=\prod_{j=1}^d \left(\E_{\lambda_j\in \F_2}(-1)^{\lambda_j \beta_j(x,y)}\right)=\E_{\lambda_1,\dots,\lambda_d\in \F_2}(-1)^{\beta_\lambda(x,y)},\]
with $q_\lambda$ and $\beta_\lambda$ defined as above with $\lambda=(\lambda_1,\dots,\lambda_d)$.

\begin{fact}[Size of a quadratic variety]\label{fct:sizeofvariety}
Let $W$ be a quadratic variety as in \eqref{eq:variety-equations}.
Then
\[|W|=2^{n-d}+O(2^{n-\rk(W)/2}).\]
Moreover, for every $0<\eta\leq1$, if $\rk(W)\geq C\bigl(d+\log_2(\eta^{-1})\bigr)$,
then
\[|W|=(1+O(\eta))2^{n-d}.\]
\end{fact}

\begin{fact}[Size of a bilinear level set]\label{fct:sizeofbilsets}
Let $B$ be a bilinear variety as in \eqref{eq:bilinvariety-equations}. Then
\[|B|
=2^{2n-d}+O(2^{2n-\rk(W)}) \mbox{ and } |B\cap (W\times W)|=2^{2n-3d}+O(2^{2n-\rk(W)/2}).\]
Moreover, for every $0<\eta\leq1$, if $\rk(W)\geq C\bigl(d+\log_2(\eta^{-1})\bigr)$,
then
\[|B|=(1+O(\eta))2^{2n-d} \mbox{ and }
|B\cap (W\times W)|
=(1+O(\eta))2^{2n-3d}.\]
\end{fact}

The following elementary lemma is used in every exponential-sum estimate below.

\begin{lemma}[Rank inheritance for block quadratic maps]
\label{lem:blockrank}
Let $m\geq 1$, and let $W$ be a quadratic variety as in \eqref{eq:variety-equations}. For each $1\leq i\leq j\leq m$, let
$\lambda_{ij}\in\F_2^d$, and suppose that at least one
$\lambda_{ij}$ is non-zero.  Then the bilinear form assoicated to the quadratic function
\[P(x_1,\ldots,x_m)
=\sum_{i=1}^m q_{\lambda_{ii}}(x_i)
+\sum_{1\leq i<j\leq m}\beta_{\lambda_{ij}}(x_i,x_j)\]
has rank at least $\rk(W)$.  Consequently, for every linear form
$L_0$ on $G^m$ and every $c\in\F_2$,
\[\left|\E_{x_1,\ldots,x_m\in G}
(-1)^{P(x_1,\ldots,x_m)+L_0(x_1,\ldots,x_m)+c}\right|
\leq2^{-\rk(W)/2}.\]
\end{lemma}

\begin{proof}
Relative to the decomposition $G^m=G\oplus\cdots\oplus G$, the bilinear form associated with $P$ has diagonal block $\beta_{\lambda_{ii}}$ in position $(i,i)$ and off-diagonal block $\beta_{\lambda_{ij}}$ in position $(i,j)$.  Choose $i\leq j$ with $\lambda_{ij}\neq0$.  This block, viewed as a submatrix of the bilinear form associated with $P$, has rank at least $\rk(W)$ by \eqref{eq:rank-system}, hence the bilinear form associated with $P$ has rank at least $\rk(W)$.  The exponential-sum estimate follows from Fact~\ref{fct:expsum}.
\end{proof}

The following fact about cubes in quadratic varieties is extremely well known.

\begin{lemma}[Completion of 3-dimensional Gowers cubes]\label{lem:quadrel}
Let $W$ be a quadratic variety.  If
\[u,\ u+x_1,\ u+x_2,\ u+x_3,\ u+x_1+x_2,\ u+x_1+x_3,
\ u+x_2+x_3\in W,\]
then $u+x_1+x_2+x_3\in W$.
\end{lemma}

\begin{proof}
By definition, the third additive derivative of every quadratic function vanishes.  In characteristic 2 this means that
\[\sum_{\epsilon\in\{0,1\}^3}
q(u+\epsilon_1x_1+\epsilon_2x_2+\epsilon_3x_3)=0.\]
Thus the value of $q$ at the eighth corner of the cube, $u+x_1+x_2+x_3$, is the sum of the values at the other
seven corners.  The same identity holds for every linear equation defining the ambient affine variety, and the result follows.
\end{proof}

\begin{lemma}[Characterising rooted Gowers cubes]\label{lem:indprod}
Let $W$ be a quadratic variety as in \eqref{eq:variety-equations}.  For
$x_1,x_2,x_3\in G$, the following are equivalent.
\begin{enumerate}
\item $x_1,x_2,x_3,x_1+x_2,x_1+x_3,x_2+x_3\in W$;
\item $x_1,x_2,x_3\in W$ and
$(x_1,x_2),(x_1,x_3),(x_2,x_3)\in B$.
\end{enumerate}
Consequently,
\[\prod_{\epsilon\in\{0,1\}^3\setminus\{(0,0,0)\}}
\one_W(\epsilon_1x_1+\epsilon_2x_2+\epsilon_3x_3)
=\prod_{i\in[3]}\one_W(x_i)
\prod_{i<j\in[3]}\one_B(x_i,x_j).\]
Moreover, if $x_0,x_1,y_0,y_1,z_0,z_1\in W$ and
\[(x_i,y_j),(x_i,z_k),(y_j,z_k)\in B\quad \mbox{ for all }\quad  i,j,k\in\{0,1\},\]
then $x_i+y_j+z_k\in W$ for every $i,j,k\in\{0,1\}$.
\end{lemma}

\begin{proof}
Since $q_j(0)=0$ for all $j\in [d]$, one has
\begin{equation}\label{eq:quadratic-addition}
q(x+y)=q(x)+q(y)+\beta(x,y).
\end{equation}
For $x,y\in W$, this shows that $x+y\in W$ if and only if $(x,y)\in B$, proving the equivalence between (i) and (ii).  Lemma~\ref{lem:quadrel} gives the eighth corner of the cube rooted at 0, and hence the product identity.  The final assertion
follows by applying the same argument to each triple
$(x_i,y_j,z_k)$.
\end{proof}

As a final preparatory step, we shall need to count cubes in quadratic varieties. Let $W$ denote a quadratic variety of complexity $(0,d)$ as in \eqref{eq:variety-equations}. Let $\Omega(W)$ be the set of all Gowers cubes in $W$ as defined by a root and three directional vectors, namely
\[\Omega(W)=\bigl\{(u,h_1,h_2,h_3)\in G^4:
u+\sigma_1h_1+\sigma_2h_2+\sigma_3h_3\in W
\text{ for all }\sigma\in\{0,1\}^3\bigr\}.\]

The next lemma says that the number of Gowers cubes in $W$ is what we would expect it to be, in view of Fact~\ref{fct:sizeofvariety} and Lemma~\ref{lem:quadrel}.

\begin{lemma}[Number of Gowers cubes in $W$]\label{lem:omega-size}
Let $0<\eta\leq1$, and let $W$ be a quadratic variety as in \eqref{eq:variety-equations} of rank $\rk(W)\geq C\bigl(d+\log_2(\eta^{-1})\bigr)$.
Then
\[|\Omega(W)|=(1+O(\eta))2^{4n-7d},\]
or equivalently,
\[\|\one_W\|_{U^3}^8=(1+O(\eta))2^{-7d}.\]
\end{lemma}

\begin{proof}
The condition that all eight corners of the cube defined by $(u,h_1,h_2,h_3)$ lie in $W$ is equivalent to requiring that
\begin{align}
q(u)&=0,\label{eq:Omega-system-1}\\
q(h_i)+\beta(u,h_i)&=0\mbox{ for all } i=1,2,3,
\label{eq:Omega-system-2}\\
\beta(h_i,h_j)&=0 \mbox{ for all } 1\leq i<j\leq3.
\label{eq:Omega-system-3}
\end{align}
Indeed, the first line is exactly equivalent to the condition that $u\in W$.
By \eqref{eq:quadratic-addition}, 
\[q(u+h_i)=q(u)+q(h_i)+\beta(u,h_i)\]
equals zero if and only if the condition in the second line holds. Finally, since
\[q(u+h_i+h_j)=\beta(h_i,h_j)+q(u+h_i)+q(u+h_j)+q(u),\]
corners of the form $u+h_i+h_j$ lie in $W$ if and only if the condition in the third line is satisfied; the final
corner follows from Lemma~\ref{lem:quadrel}.

Taken together, \eqref{eq:Omega-system-1}-\eqref{eq:Omega-system-3} constitute $7d$ (bi)linear constraints. We may express these in terms of additive characters, as in the proofs of Facts~\ref{fct:sizeofvariety} and \ref{fct:sizeofbilsets}. Specifically, we find that the number of quadruples $(u,h_1,h_2,h_3)$ such that $u+\epsilon\cdot h$ lies in $W$ for all $\epsilon \in \{0,1\}^3$ equals $|G|^4=2^{4n}$ times
\begin{align*}
\E_{u,h_1,h_2,h_3\in G}\prod_{j=1}^d 
\left(\E_{\lambda_{uu}^{(j)}\in \F_2}(-1)^{\lambda_{uu}^{(j)} q_j(u)}\right)
\prod_{i=1}^3&\left(\E_{\lambda_{uh_i}^{(j)}\in \F_2}(-1)^{\lambda_{uh_i}^{(j)} (q_j(h_i)+\beta_j(u,h_i))}\right)\\
&\prod_{1\leq k<\ell\leq 3} \left(\E_{\lambda_{h_kh_\ell}^{(j)}\in \F_2}(-1)^{\lambda_{h_kh_\ell}^{(j)} \beta_j(h_k,h_\ell)}\right),
\end{align*}
which equals
\[\E_{\lambda_{uu}\in \F_2^d}\E_{\lambda_{uh_i}\in \F_2^d:\;i\in [3]}\E_{\lambda_{h_k h_\ell}\in \F_2^d: \;1\leq k<\ell\leq 3}\E_{u,h_1,h_2,h_3\in G}(-1)^{P_\lambda(u,h_1,h_2,h_3)}\]
where $\lambda=(\lambda_{uu}, (\lambda_{uh_i})_{i\in [3]}, (\lambda_{h_k h_\ell})_{  1\leq k<\ell\leq 3})\in \F_2^{7d}$  
and
\[P_{\lambda}(u,h_1,h_2,h_3)=q_{\lambda_{uu}}(u)+\sum_{i=1}^3 q_{\lambda_{uh_i}}(h_i)+\sum_{i=1}^3\beta_{\lambda_{uh_i}}(u,h_i) +\sum_{1\leq k<\ell\leq 1}\beta_{\lambda_{h_k h_\ell}}(h_k,h_\ell).\]

The trivial choice $\lambda=0$ contributes $2^{-7d}$ to the average. When $\lambda\neq 0$, then by Lemma~\ref{lem:blockrank} the bilinear form associated to the quadratic function $P_\lambda$ has rank at least $\rk(W)$, and the contribution to the average from such a choice of $\lambda$ is $O(2^{-\rk(W)/2})$, by Fact~\ref{fct:expsum}. Hence, the total contribution from the non-zero $\lambda$ is $O(2^{7d}2^{-\rk(W)/2})$, which under the stated rank hypothesis is $O(\eta2^{-7d})$.  Multiplication by $2^{4n}$ now yields the first formula, and the second follows from the observation that $\|\one_W\|_{U^3}^8=2^{-4n}|\Omega(W)|$.
\end{proof}

The above approach also easily yields a proof of Lemma \ref{lem:counting_bound}.

\begin{proof}[Proof of Lemma \ref{lem:counting_bound}]
To simplify notation, put $U=x_0+W$. By Lemma~\ref{lem:quadrel}, applied after shifting the cube, the seven non-zero vertices all lie in $U$ only if $0\in U$. Thus $\Lambda(\one_U)=0$ unless $x_0\in W$.

Suppose henceforth that $x_0\in W$. Let $L$ be the ambient linear subspace of $U$, of codimension $d_1$, and write
\[U=\{x\in L:q_1(x)=\cdots=q_{d_2}(x)=0\}.\]
The $q_j$ vanish at $0$, and translation preserves their associated bilinear forms $\beta_j$ and hence their rank $r:=\rk(W)$.

Write $\Lambda_L$ for the average defining $\Lambda$ with all three variables restricted to $L$. By Lemma~\ref{lem:indprod} and the character expansion used in the proof of Lemma~\ref{lem:omega-size},
\[\Lambda_L(\one_U)=\E_{\lambda\in(\F_2^{d_2})^6}\E_{x_1,x_2,x_3\in L}(-1)^{P_\lambda(x_1,x_2,x_3)},\]
where $\lambda=(a_1,a_2,a_3,b_{12},b_{13},b_{23})$ and
\[P_\lambda(x_1,x_2,x_3)=\sum_{i=1}^3q_{a_i}(x_i)+\sum_{1\leq i<j\leq 3}\beta_{b_{ij}}(x_i,x_j).\]
The contribution from $\lambda=0$ is $2^{-6d_2}$. For $\lambda\neq 0$,
Lemma~\ref{lem:blockrank} gives $\rk(P_\lambda)\geq r$, so Fact~\ref{fct:expsum} bounds the corresponding exponential average in absolute value by $2^{-r/2}$. Consequently,
\[\big|\Lambda_L(\one_U)-2^{-6d_2}\big|\leq 2^{-r/2}.\]
Finally, $\Lambda(\one_U)=2^{-3d_1}\Lambda_L(\one_U)$, whence
\[\big|\Lambda(\one_U)-2^{-3d_1-6d_2}\big|\leq 2^{-3d_1-r/2},\]
as required.
\end{proof}

\subsection{\texorpdfstring{$U^3$}{U3}-control of the local average}  

We first set some further notation. If $S\subseteq G^k$ is non-empty, write
\[\mu_S=\frac{|G|^k}{|S|}\one_S\]
for its normalised counting measure. Put $V=\{0,1\}^3\setminus\{(0,0,0)\}$.  For a tuple
$(F_\nu)_{\nu\in V}$ of functions defined on $G$, let
\begin{equation}\label{eq:defPhiW}
\Phi_W((F_\nu)_{\nu\in V})
=\E_{x_1,x_2,x_3\in W}
\prod_{1\leq i<j\leq3}\mu_B(x_i,x_j)
\prod_{\nu\in V}F_\nu(\nu_1x_1+\nu_2x_2+\nu_3x_3).
\end{equation}
Note that all of the $\nu_1x_1+\nu_2x_2+\nu_3x_3$ must lie in $W$ for the first product to be non-zero.

Our goal in this section is to prove the following rooted estimate. We shall see further along that this average is closely related to that defined by the operator $\Lambda$ appearing in the counting lemma we seek.

\begin{proposition}[Relative rooted cube counting lemma]
\label{prop:direct-rooted-vn}
Let $0<\eta\leq1$, and let $W$ be a quadratic variety of complexity $(0,d)$ and rank $\rk(W)\geq C\bigl(d+\log_2(\eta^{-1})\bigr)$ containing $0$.  

Then for all $1$-bounded functions $(F_\epsilon)_{\epsilon\in V}$
and every $\nu\in V$
\[|\Phi_W((F_\epsilon)_{\epsilon\in V})|
\leq(1+O(\eta))\|F_\nu\|_{U^3(W)}+O(\eta).\]
Consequently,
\[|\Phi_W((F_\epsilon)_{\epsilon\in V})|
\leq(1+O(\eta))\min_{\nu\in V}\|F_\nu\|_{U^3(W)}+O(\eta).\]
\end{proposition}

The proof of Proposition \ref{prop:direct-rooted-vn} will obviously have to be based on some form of Cauchy-Schwarz argument. We record the precise form needed here, which is a generalised version of \cite[Proposition 3.14]{Terry.2024e} (and which in turn borrows heavily from work of Gowers \cite{Gowers.1998} and Green and Tao \cite{Green.2008}).

\begin{proposition}[Weighted Gowers--Cauchy--Schwarz]
\label{prop:adapted-gcs}
Let $D_1,D_2,D_3$ be finite non-empty sets.  Let
$\rho_{12},\rho_{13},\rho_{23}$ be non-negative functions on
$D_1\times D_2,D_1\times D_3,D_2\times D_3$, respectively, and let
$P,Q,R$ be $1$-bounded functions on $D_1\times D_2,D_1\times D_3,D_2\times D_3$, respectively.

Given a $1$-bounded function $F:G\to\C$, define
\[\calA(F)=\E_{a\in D_1,b\in D_2,c\in D_3}\rho_{12}(a,b)\rho_{13}(a,c)\rho_{23}(b,c)P(a,b)Q(a,c)R(b,c)F(a+b+c),\]
and
\begin{align*}
\calB(F)=\E_{a_0,a_1\in D_1}
\E_{b_0,b_1\in D_2}&\E_{c_0,c_1\in D_3}
\prod_{i,j\in\{0,1\}}\rho_{12}(a_i,b_j)
\prod_{i,k\in\{0,1\}}\rho_{13}(a_i,c_k)\\
&\quad\cdot\prod_{j,k\in\{0,1\}}\rho_{23}(b_j,c_k)
\prod_{i,j,k\in\{0,1\}}
\calC^{i+j+k}F(a_i+b_j+c_k).
\end{align*}
Then $\calB(F)$ is non-negative and
\[|\calA(F)|^8\leq M_{12}^4 M_{13}^2 M_{23}\calB(F),\]
where
\begin{align*}
M_{12}&=\E_{a\in D_1,b\in D_2}\rho_{12}(a,b),\\
M_{13}&=\E_{a\in D_1,c_0,c_1\in D_3}
\rho_{13}(a,c_0)\rho_{13}(a,c_1),\\
M_{23}&=\E_{b_0,b_1\in D_2,c_0,c_1\in D_3}
\prod_{i,j\in\{0,1\}}\rho_{23}(b_i,c_j).
\end{align*}
\end{proposition}

\begin{proof}
Observe that
\[\calA(F)=\E_{a\in D_1,b\in D_2,c\in D_3}\rho_{12}(a,b)\rho_{13}(a,c)\rho_{23}(b,c)P(a,b)Q(a,c)R(b,c)F(a+b+c)\]
can be rearranged as
\begin{align}\label{eq:target}
\E_{a\in D_1,b\in D_2} \rho_{12}(a,b)P(a,b)\E_{c\in D_3}\rho_{13}(a,c)\rho_{23}(b,c)Q(a,c)R(b,c)F(a+b+c).
\end{align}
We write 
\[ \rho_{12}(a,b)P(a,b)= \rho_{12}(a,b)^{1/2}P(a,b) \cdot \rho_{12}(a,b)^{1/2}\]
and applying Cauchy-Schwarz, we obtain an upper bound on $|\calA(F)|^2$ of
\begin{align}\label{al:7}
\E_{a\in D_1,b\in D_2} \rho_{12}(a,b)|P(a,b)|^2
\end{align}
times
\begin{align}\label{al:7prime}
\E_{a\in D_1, b\in D_2} \rho_{12}(a,b)|\E_{c\in D_3}\rho_{13}(a,c)\rho_{23}(b,c)Q(a,c)R(b,c)F(a+b+c)|^2.
\end{align}
Since $P$ is 1-bounded and $\rho_{12}$ is non-negative, the first term in the product, (\ref{al:7}), is at most 
\[ \E_{a\in D_1,b\in D_2} \rho_{12}(a,b)=M_{12}.\]
We expand the second term in the product, (\ref{al:7prime}), as
\begin{align*}
\E_{a\in D_1,b\in D_2, c,c'\in D_3} &\rho_{12}(a,b)\rho_{13}(a,c)\rho_{13}(a,c')\rho_{23}(b,c)\rho_{23}(b,c')\\\nonumber
&Q(a,c) \overline{Q(a,c')} R(b,c) \overline{R(b,c')} F(a+b+c) \overline{F(a+b+c')},
\end{align*}
which can be rearranged as
\begin{align*}
\E_{a\in D_1, c,c'\in D_3} &\rho_{13}(a,c)\rho_{13}(a,c')Q(a,c) \overline{Q(a,c')}\\\nonumber
&\E_{b\in D_2}\rho_{12}(a,b)\rho_{23}(b,c)\rho_{23}(b,c')R(b,c) \overline{R(b,c')} F(a+b+c) \overline{F(a+b+c')}.
\end{align*}
We again regard 
\[\rho_{13}(a,c)\rho_{13}(a,c')Q(a,c)\overline{Q(a,c')}\]
as a product of two factors,
\[\rho_{13}(a,c)^{1/2}\rho_{13}(a,c')^{1/2}Q(a,c)\overline{Q(a,c')}\cdot \rho_{13}(a,c)^{1/2}\rho_{13}(a,c')^{1/2}.\]
This allows us to apply Cauchy-Schwarz again to obtain an upper bound on $|(\ref{al:7prime})|^2$ of
\begin{align}\label{al:8}
\E_{a\in D_1, c,c'\in D_3} \rho_{13}(a,c)\rho_{13}(a,c')|Q(a,c)\overline{Q(a,c')}|^2
\end{align}
times
\begin{align}\label{al:8prime}
\E_{a\in D_1, c,c'\in D_3}&\rho_{13}(a,c)\rho_{13}(a,c')\\\nonumber
&|\E_{b\in D_2}\rho_{12}(a,b)\rho_{23}(b,c)\rho_{23}(b,c')R(b,c) \overline{R(b,c')}F(a+b+c) \overline{F(a+b+c')}|^2.
\end{align}
As before, the first term in this product, (\ref{al:8}), is at most 
\[\E_{a\in D_1, c,c'\in D_3} \rho_{13}(a,c)\rho_{13}(a,c')=M_{13}\]
The second factor, (\ref{al:8prime}), can be expanded and rearranged as
\begin{align*}
\E_{b,b'\in D_2 c,c'\in D_3}\rho_{23}(b,c)\rho_{23}(b',c)&\rho_{23}(b,c')\rho_{23}(b',c')R(b,c) \overline{R(b',c)R(b,c')} R(b',c')\\\nonumber
\E_{a\in D_1}\rho_{12}(a,b)&\rho_{12}(a,b')\rho_{13}(a,c)\rho_{13}(a,c')\\\nonumber
&F(a+b+c) \overline{F(a+b'+c)F(a+b+c')}F(a+b'+c').
\end{align*}
For the final time, we regard the combined product of instances of $\rho_{23}$ and $R$ in the first line as an appropriate product involving square-roots of $\rho_{23}$, and apply Cauchy-Schwarz to obtain an upper bound of 
\[ \E_{b,b'\in D_2 c,c'\in D_3}\rho_{23}(b,c)\rho_{23}(b',c)\rho_{23}(b,c')\rho_{23}(b',c')=M_{23}\]
times
\begin{align*}
\E_{a,a'\in D_1, b,b'\in D_2 c,c'\in D_3}\rho_{12}(a,b)\rho_{12}(a',b)&\rho_{12}(a,b')\rho_{12}(a',b')\rho_{13}(a,c)\rho_{13}(a',c)\\\nonumber
\rho_{13}(a,c')\rho_{13}&(a',c')\rho_{23}(b,c)\rho_{23}(b',c)\rho_{23}(b,c')\rho_{23}(b',c')\\\nonumber
F(a+b&+c) \overline{F(a'+b+c)F(a+b'+c)F(a+b+c')}\\\nonumber 
&F(a'+b'+c)F(a'+b+c')F(a+b'+c') \overline{F(a'+b'+c')},
\end{align*}
which the reader will note is exactly the definition of $\calB(F)$.

Moreover, observe that we can write $\mathcal B(F)$ as
\begin{align*}
\mathcal B(F)=\E_{a_0,a_1\in D_1,b_0,b_1\in D_2}
&\prod_{i,j\in\{0,1\}}\rho_{12}(a_i,b_j)\\
&\cdot\left|\E_{c\in D_3}
\prod_i\rho_{13}(a_i,c)\prod_j\rho_{23}(b_j,c)
\prod_{i,j}\calC^{i+j}F(a_i+b_j+c)\right|^2,
\end{align*}
which shows it is non-negative.
\end{proof}

Given a quadratic variety $W$, recall that $\Omega(W)$ was the set of all quadruples defining additive cubes in $W$, namely
\[\Omega(W)=\bigl\{(u,h_1,h_2,h_3)\in G^4:u+\sigma_1h_1+\sigma_2h_2+\sigma_3h_3\in W\hbox{ for all }\sigma\in\{0,1\}^3\bigr\}.\]
Adapting notation from \cite{Sheats.2025} to the case of general quadratic varieties, we shall also define $K(W)$ to be the set of all sextuples
\begin{equation}\label{eq:Kdef}
(x_0,x_1,y_0,y_1,z_0,z_1)\in W^2\times W^2\times W^2
\end{equation}
such that
\begin{equation}\label{eq:Kconstraints}
(x_i,y_j),(x_i,z_k),(y_j,z_k)\in B
\quad\hbox{for all }i,j,k\in\{0,1\}.
\end{equation}
Finally, define $\Psi: G^6\rightarrow G^4$ by 
\[\Psi(x_0,x_1,y_0,y_1,z_0,z_1)
=(x_0+y_0+z_0,x_1+x_0,y_1+y_0,z_1+z_0).\]
By the final line of Lemma~\ref{lem:indprod}, if a sextuple $(x_0,x_1,y_0,y_1,z_0,z_1)$ lies in $K(W)$, then every point $x_i+y_j+z_k$ with $i,j,k\in\{0,1\}$ lies in $W$.  Hence $\Psi(K(W))\subseteq\Omega(W)$.

Note that for every function $F:G\to\C$, the definition of the local $U^3$ norm
gives the exact identity
\begin{equation}\label{eq:relative-as-cubes}
\|F\|_{U^3(W)}^8
=\frac1{|\Omega(W)|}
\sum_{(u,h_1,h_2,h_3)\in\Omega(W)}
\prod_{\sigma\in\{0,1\}^3}
\calC^{|\sigma|}F(u+\sigma\cdot h).
\end{equation}

On the other hand, a Cauchy-Schwarz argument will naturally result in doubling of variables, meaning the resulting $U^3$ norm parametrisation of the Gowers cubes will be given by sums $x_i+y_j+z_k$ for $i,j,k\in \{0,1\}^3$. It will therefore be of interest to understand how the 4-tuples in $\Omega(W)$ relate to the 6-tuples in $K(W)$ via the change of variables $\Psi$:
\[(x_0,x_1,y_0,y_1,z_0,z_1)
\mapsto
(u,h_1,h_2,h_3)
=(x_0+y_0+z_0,x_1+x_0,y_1+y_0,z_1+z_0).\]
The following is an adaption of the argument in \cite[Proposition 3.26]{Sheats.2025} to the case of general quadratic varieties and characteristic 2.

\begin{lemma}[$\Psi$ has uniform fibres]\label{lem:fibre-count}
Let $0<\eta\leq 1$, and let $W$ be a quadratic variety of complexity $(0,d)$ and rank $\rk(W)\geq C\bigl(d+\log_2(\eta^{-1})\bigr)$ containing
$0$.  Then there is $\Omega_{\mathrm{bad}}\subseteq\Omega(W)$ with
\[|\Omega_{\mathrm{bad}}|=O(\eta2^{-8d})|\Omega|\]
such that for every
$(u,h_1,h_2,h_3)\in\Omega(W)\setminus\Omega_{\mathrm{bad}}$,
\[|\Psi^{-1}(u,h_1,h_2,h_3)\cap K(W)|
=(1+O(\eta))2^{2n-11d}.\]
Moreover, for every $(u,h_1,h_2,h_3)\in\Omega(W)$ we have
\[|\Psi^{-1}(u,h_1,h_2,h_3)\cap K(W)|
\leq(1+O(\eta))2^{2n-3d},\]
and consequently
\[|K(W)|=(1+O(\eta))2^{6n-18d}.\]
\end{lemma}

\begin{proof}
Fix $(u,h_1,h_2,h_3)\in\Omega=\Omega(W)$.  Every element
of its fibre $\Psi^{-1}(u,h_1,h_2,h_3)$ has the unique form
\begin{equation}\label{eq:fibre-param}
(x,x+h_1,y,y+h_2,z,z+h_3)\quad \mbox{ with }
\quad z=u+x+y.
\end{equation}
We claim that membership of this tuple in $K=K(W)$ is equivalent to $x,y,z$ satisfying
\begin{equation}\label{eq:quadsys}
q(x)=0,\qquad q(y)=0,
\end{equation}
\begin{equation}\label{eq:bilsys1}
\beta(x,y)=0,\qquad \beta(x,z)=0,\qquad \beta(y,z)=0,
\end{equation}
and
\begin{equation}\label{eq:bilsys2}
\begin{gathered}
\beta(h_1,y)=0,\qquad \beta(h_1,z)=0,\\
\beta(x,h_2)=0,\qquad \beta(h_2,z)=0,\\
\beta(x,h_3)=0,\qquad \beta(y,h_3)=0.
\end{gathered}
\end{equation}
Let us first suppose that $(x,x+h_1,y,y+h_2,z,z+h_3)\in K$. In particular, this means that $x$ and $y$ are in $W$, and $\beta(x,y)=\beta(x,z)=\beta(y,z)=0$, so \eqref{eq:quadsys} and \eqref{eq:bilsys1} hold. Moreover, $\beta(h_1,y)=\beta(x+h_1,y)+\beta(x,y)= \beta(x+h_1,y)$ by linearity and \eqref{eq:bilsys1}, and the latter term is zero by definition of $K$. The remaining equations in \eqref{eq:bilsys2} are similarly verified.

Conversely, suppose that $x,y,z$ satisfy \eqref{eq:quadsys}-\eqref{eq:bilsys2} and $(u,h_1,h_2,h_3) \in \Omega$.
Clearly, this implies that $x,y\in W$. 
Since $u=x+y+z\in W$, \eqref{eq:quadratic-addition}
together with \eqref{eq:quadsys} and \eqref{eq:bilsys1}   gives
\[q(z)=q(u)+q(x)+q(y)+\beta(x,y)+\beta(u,x+y)=\beta(u,x+y).\]
But $\beta(u,x+y)=\beta(x+y+z,x+y)=\beta(z,x+y)=0$, again by \eqref{eq:bilsys1}, and so $z\in W$.  

Moreover, $u+h_1\in W$ yields
\[q(h_1)+\beta(u,h_1)=0,\]
whilst $x+h_1 \in W$ is equivalent to the same equation with $u$ replaced by $x$.
Their difference is 
$\beta(y+z,h_1)$, which vanishes by the first line of
\eqref{eq:bilsys2}.  Hence $x+h_1\in W$; the arguments
for $y+h_2$ and $z+h_3$ are identical.

It remains to verify that the bilinear constraints between the elements of the tuple in \eqref{eq:fibre-param} are as expected. Consider, for instance, 
\[\beta(x,y+h_2)=\beta(x,y)+\beta(x,h_2)\]
which equals zero by \eqref{eq:bilsys1} and \eqref{eq:bilsys2}.
All other relevant pairs work the same way.  This proves the claim.

In order to estimate $|\Psi^{-1}(u,h_1,h_2,h_3)\cap K|$, it thus suffices to count solutions in $x,y$ to the $11d$ equations given by \eqref{eq:quadsys}-\eqref{eq:bilsys2}. This will be straightforward, provided there are no unexpected dependencies between certain linear maps associated with $u$, $h_1$, $h_2$, and $h_3$.

We shall place a tuple $(u,h_1,h_2,h_3)$ in $\Omega_{\mathrm{bad}}$ if the $4d$ elements
\begin{equation}\label{eq:bad-linear-forms}
\{T_{q_j}u,T_{q_j}h_1,T_{q_j}h_2,T_{q_j}h_3:j\in[d]\}\subseteq G^*
\end{equation}
are linearly dependent.  Such a dependence has the form
\[T_\lambda u+T_{\lambda_1}h_1+T_{\lambda_2}h_2
+T_{\lambda_3}h_3=0\]
for a non-zero tuple
$(\lambda,\lambda_1,\lambda_2,\lambda_3)\in(\F_2^d)^4$.  For a fixed
tuple, the block linear map from $G^4$ to $G^*$ taking $(u,h_1,h_2,h_3)$ to $T_\lambda u+T_{\lambda_1}h_1+T_{\lambda_2}h_2
+T_{\lambda_3}h_3$ has rank at least
$r$, since it has a non-zero block $T_{\lambda_i}$.  Taking a union over at most $2^{4d}$ tuples
yields
\[|\Omega_{\mathrm{bad}}|\leq2^{4d}2^{4n-r}.\]
By Lemma~\ref{lem:omega-size}, $|\Omega|=(1+O(\eta))2^{4n-7d}$, and thus $|\Omega_{\mathrm{bad}}|\leq (1+O(\eta)) 2^{11d-r}|\Omega|$.
A suitable rank hypothesis will ensure that
$2^{19d-r}\leq\eta$, giving the required estimate on $|\Omega_{\mathrm{bad}}|$.

Now fix a tuple $(u,h_1,h_2,h_3)\in\Omega\setminus\Omega_{\mathrm{bad}}$ and write the number of solutions in $x$ and $y$ to \eqref{eq:quadsys}-\eqref{eq:bilsys2} as a product of exponential sums, as before. The contribution of the trivial character is $2^{2n-11d}$.  If a non-trivial character has non-zero bilinear form in $(x,y)$, Lemma~\ref{lem:blockrank} and
Fact~\ref{fct:expsum} apply.  Each such term thus contributes a total of $O(2^{2n-11d-r/2})$. There are at most $2^{11d}$ characters for which this holds, so their total contribution is $O(\eta 2^{2n-11d})$ provided $r$ is sufficiently large.

It remains to consider which combinations of characters give rise to a trivial bilinear form.
Let $\lambda_x,\lambda_y\in \F_2^d$ be the characters attached to
\eqref{eq:quadsys}, and let
$\lambda_{xy},\lambda_{xz},\lambda_{yz}\in \F_2^d$ be those attached to \eqref{eq:bilsys1}.  Substituting
$z=u+x+y$, vanishing of the bilinear form implies
\begin{equation}\label{eq:zero-relations}
\lambda_x=\lambda_y=0
\qquad\mbox{ and }\qquad
\lambda_{xy}=\lambda_{xz}+\lambda_{yz}.
\end{equation}
Set $\theta=\lambda_{xz}$, $\theta'=\lambda_{yz}$, and attach
$\theta_1,\ldots,\theta_6\in\F_2^d$, in order, to the six
equations in \eqref{eq:bilsys2}.  The coefficients of
$x$ and $y$ in the remaining linear phase are, respectively,
\begin{align}
&T_{\theta}u+T_{\theta_2}h_1+T_{\theta_3+\theta_4}h_2
+T_{\theta_5}h_3,\label{eq:linear-A}\mbox{ and }\\
&T_{\theta'}u+T_{\theta_1+\theta_2}h_1+T_{\theta_4}h_2
+T_{\theta_6}h_3.\label{eq:linear-B}
\end{align}
Since $(u,h_1,h_2,h_3)\notin \Omega_{\mathrm{bad}}$ setting the first expression to zero forces
\[\theta=\theta_2=\theta_3+\theta_4=\theta_5=0,\]
while setting the second to zero forces
\[\theta'=\theta_1+\theta_2=\theta_4=\theta_6=0.\]
Thus every non-trivial character with trivial bilinear form has a non-zero linear part and therefore averages to zero. We have thus shown that for every $(u,h_1,h_2,h_3)\in \Omega\setminus \Omega_{\mathrm{bad}}$,
\[|\Psi^{-1}(u,h_1,h_2,h_3)\cap K|
=(1+O(\eta))2^{2n-11d}.\]

For an arbitrary fibre, i.e. one of the form $\Psi^{-1}(u,h_1,h_2,h_3)$ with $(u,h_1,h_2,h_3)\in \Omega$, consider only the necessary conditions
$x,y\in W$ and $(x,y)\in B$.  The second part of Fact~\ref{fct:sizeofbilsets} immediately provides the asserted
upper bound $(1+O(\eta))2^{2n-3d}$.  

 Recalling that $K\subseteq \Psi^{-1}(\Omega)$, we obtain a reasonably accurate estimate for $|K|$ by summing $| \Psi^{-1}(\Omega)\cap K|$ over the good fibres, and using the bound on the number of bad fibres together with the worst case estimate on their size obtained above. Taken together with the estimate of $|\Omega|$ from Lemma~\ref{lem:omega-size}, we have
\[|K|=(1+O(\eta))2^{2n-11d}|\Omega|
=(1+O(\eta))2^{6n-18d},\]
proving the final claim.
\end{proof}

\begin{lemma}[$U^3$-control by one corner]\label{lem:corner111}
Let $0<\eta\leq 1$. Let $W$ be a quadratic variety of complexity $(0,d)$ containing
$0$ and rank $\rk(W)\geq C\bigl(d+\log_2(\eta^{-1})\bigr)$, and let $B$ be the associated bilinear variety. 

Then for all $1$-bounded $P,Q,R$ and all $1$-bounded $F:G\to\C$ we have 
\begin{align*}
|\E_{a\in W,b\in W,c\in W}\mu_B(a,b)\mu_B(a,c)\mu_B(b,c)
P(a,b)Q(a,c)&R(b,c)F(a+b+c)|\\
&\leq(1+O(\eta))\|F\|_{U^3(W)}+O(\eta).
\end{align*}
\end{lemma}

\begin{proof}
Set $r=\rk(W)$ and $\kappa=|B|/2^{2n}$. Apply Proposition~\ref{prop:adapted-gcs} with
$D_1=D_2=D_3=W$, $\rho_{12}=\rho_{13}=\rho_{23}=\mu_B$. We first estimate the three moments $M_{12}, M_{13}, M_{23}$.  Facts~\ref{fct:sizeofvariety} and \ref{fct:sizeofbilsets} imply that
\[M_{12}=\frac{|B\cap(W\times W)|}{\kappa|W|^2}=1+O(\eta).\]
For $M_{13}$, the unnormalised count is defined by the $5d$ equations
\[q(a)=q(c_0)=q(c_1)=0,
\qquad
\beta(a,c_0)=\beta(a,c_1)=0.\]
Expanding into exponential sums and applying Lemma~\ref{lem:blockrank} yields
\[\bigl|\{(a,c_0,c_1)\in W^3:(a,c_0),(a,c_1)\in B\}\bigr|
=2^{3n-5d}+O(2^{3n-r/2}).\]
Similarly, the $8d$ equations defining $M_{23}$ give
\[\left|\left\{(b_0,b_1,c_0,c_1)\in W^4:
(b_i,c_j)\in B\text{ for all }i,j\right\}\right|
=2^{4n-8d}+O(2^{4n-r/2}).\]
Since $|W|=(1+O(\eta))2^{n-d}$ and
$\kappa=(1+O(\eta))2^{-d}$, these estimates imply
\begin{equation}\label{eq:moment-estimates}
M_{12}=M_{13}=M_{23}=1+O(\eta)
\end{equation}
provided that $r$ is sufficiently large.

Now observe that 
\[\calA(F)=\E_{a\in W,b\in W,c\in W}\mu_B(a,b)\mu_B(a,c)\mu_B(b,c)P(a,b)Q(a,c)R(b,c)F(a+b+c)\]
corresponds precisely to the expression to be bounded, and Proposition~\ref{prop:adapted-gcs} combined with the moment estimates above gives that
\[|\calA(F)|^8 \leq(1+O(\eta))\calB(F),\]
where
\[\calB(F)=\kappa^{-12}|W|^{-6}
\sum_{(a_0,a_1,b_0,b_1,c_0,c_1)\in K}
\prod_{i,j,k\in\{0,1\}}
\calC^{i+j+k}F(a_i+b_j+c_k)\]
and $K=K(W)$ is defined by equations~\eqref{eq:Kdef},~\eqref{eq:Kconstraints}.
By Facts~\ref{fct:sizeofvariety} and \ref{fct:sizeofbilsets} and the final assertion of Lemma~\ref{lem:fibre-count},
\[\kappa^{-12}|W|^{-6}=(1+O(\eta))|K(W)|^{-1}.\]
We now disintegrate the resulting uniform average over $K(W)$ through $\Psi$ to obtain the desired average over quadruples in $\Omega(W)$.
On the good fibres, by Lemma~\ref{lem:fibre-count}, the multiplicity is
constant up to a factor of $1+O(\eta)$.  Also, by Lemma~\ref{lem:fibre-count}, the bad fibres have relative density
$O(\eta2^{-8d})$, while their multiplicity is at most
$O(2^{8d})$ times the good multiplicity.  Since the product of instances of $F$ appearing in $\calB(F)$ is
$1$-bounded, the bad fibres contribute $O(\eta)$.  Recalling
\eqref{eq:relative-as-cubes}, we therefore have
\[\calB(F)=(1+O(\eta))\|F\|_{U^3(W)}^8+O(\eta),\]
whence
\[|\calA(F)|^8
\leq(1+O(\eta))\|F\|_{U^3(W)}^8+O(\eta).\]
We may apply this estimate with $\eta^8$ in place of $\eta$, enlarge the
rank constant, and take eighth roots, to obtain the result as stated.
\end{proof}

The previous lemma easily implies the following, where we recall that the operator~$\Phi_W$ was defined in~\eqref{eq:defPhiW}.

\begin{corollary}
Let $0<\eta\leq 1$. Let $W$ be a quadratic variety of complexity $(0,d)$ and rank $\rk(W)\geq C\bigl(d+\log_2(\eta^{-1})\bigr)$ containing
$0$.
Then, for all $1$-bounded functions $F_\epsilon: G \to \C$, $\epsilon\in V = \{0,1\}^3\setminus\{(0,0,0)\}$, we have
\[|\Phi_W((F_\epsilon)_{\epsilon\in V})|\leq (1+O(\eta))\|F_{111}\|_{U^3(W)}+O(\eta).\]
\end{corollary}
\begin{proof}
For the corner of the cube labelled by $\epsilon=(1,1,1)$, take $a=x_1,b=x_2,c=x_3$ and set
\begin{align*}
P(a,b)&=F_{110}(a+b),\\
Q(a,c)&=F_{100}(a)F_{001}(c)F_{101}(a+c),\\
R(b,c)&=F_{010}(b)F_{011}(b+c).
\end{align*}
Then $\Phi_W((F_\epsilon)_{\epsilon\in V})=\calA(F_{111})$, so by
Lemma~\ref{lem:corner111} the result follows.  
\end{proof}
The following elementary symmetry lemma gives the same result for the remaining corners.

\begin{lemma}[Invariance under change of variables]
\label{lem:GL3-invariance}
Let $A=(a_{ij})_{i,j\in[3]}\in\mathrm{GL}_3(\F_2)$ and let
$y_i=\sum_j a_{ij}x_j$.  Then the map $x\mapsto y$ is a bijection of
\[D_W=\{(x_1,x_2,x_3)\in W^3:(x_i,x_j)\in B\mbox{ for }1\leq i<j\leq 3\} \]
with itself.  Moreover, under this change of variables, the seven non-zero linear
forms $(\epsilon\cdot x)_{\epsilon\in V}$ are permuted according to
\[\epsilon\cdot x=((A^{-1})^T\epsilon)\cdot y.\]
\end{lemma}

\begin{proof}
If $x=(x_1,x_2,x_3)\in D_W$ and $a=(a_1,a_2,a_3)\in\F_2^3$, then for every
$j\in[d]$,
\[q_j(a\cdot x)
=\sum_i a_iq_j(x_i)+\sum_{i<k}a_ia_k\beta_j(x_i,x_k)=0.\]
Thus every linear combination of the $x_i$ belongs to $W$.  Also,
by bilinearity,
\[\beta(y_i,y_k)=\sum_{s,t}a_{is}a_{kt}\beta(x_s,x_t)=0.\]
Hence $A$ maps $D_W$ into itself; applying the same argument to
$A^{-1}$ proves the map is bijective.  The formula for the linear forms follows
from $x=A^{-1}y$.
\end{proof}

\begin{proofof}{Proposition~\ref{prop:direct-rooted-vn}}
Fix $\nu\in V$.  Since $\mathrm{GL}_3(\F_2)$ acts transitively on
$V$, choose $A\in\mathrm{GL}_3(\F_2)$ such that
\[A^T(1,1,1)^T=\nu^T.\]
Make the change of variables $x=A^{-1}y$ in $\Phi_W$. By Lemma~\ref{lem:GL3-invariance}, this change of variables preserves the support of each variable and each pair, as well as the normalisation.  The functions appearing in $\Phi_W$ are relabelled as $G_\epsilon=F_{A^T\epsilon}$ for $\epsilon\in V$,
so that $G_{111}=F_\nu$.  Applying Lemma~\ref{lem:corner111} gives
\[|\Phi_W((F_\epsilon)_{\epsilon\in V})|
\leq(1+O(\eta))\|F_\nu\|_{U^3(W)}+O(\eta).\]
This holds for every $\nu\in V$; taking the minimum proves the final
assertion.
\end{proofof}

\subsection{Deduction of the main result}

For $1$-bounded functions $(F_\epsilon)_{\epsilon\in V}$
supported on a quadratic variety $W$ of complexity $(0,d)$ containing $0$, write
\[\Lambda((F_\epsilon)_{\epsilon\in V})
=\E_{x_1,x_2,x_3\in G}
\prod_{\epsilon\in V}F_\epsilon(\epsilon\cdot x).\]
Recalling the identity 
\[\prod_{\epsilon\in V}\one_W(\epsilon\cdot x)
=\prod_{i=1}^3\one_W(x_i)\prod_{i<j}\one_B(x_i,x_j)\]
from Lemma~\ref{lem:indprod}, we find that 
\begin{equation}\label{eq:global-local-identity}
\Lambda((F_\epsilon)_{\epsilon\in V})
=\left(\frac{|W|}{|G|}\right)^3
\left(\frac{|B|}{|G|^2}\right)^3
\Phi_W((F_\epsilon)_{\epsilon\in V}),
\end{equation}
where the functions are ordered as
$100,010,001,110,101,011,111$.

Under the rank hypothesis of Proposition~\ref{prop:direct-rooted-vn},
Facts~\ref{fct:sizeofvariety} and \ref{fct:sizeofbilsets} yield
\[\left(\frac{|W|}{|G|}\right)^3
\left(\frac{|B|}{|G|^2}\right)^3
=(1+O(\eta))2^{-6d}.\]
Moreover, a standard exponential-sum computation shows that
\[\Lambda(\one_W)=2^{-6d} +O(2^{-\rk(W)/2}),\]
as Lemma~\ref{lem:indprod} shows that there are $6d$ constraints.
Finally, observe that if $F$ is $1$-bounded, then
$\|F\|_{U^3(W)}\leq1$, by \eqref{eq:relative-as-cubes}.  Combining
these observations with \eqref{eq:global-local-identity} and
Proposition~\ref{prop:direct-rooted-vn} yields
\begin{equation}\label{eq:relative-count-rank-explicit}
|\Lambda((F_\epsilon)_{\epsilon\in V})|
\leq
\left(\min_{\epsilon\in V}\|F_\epsilon\|_{U^3(W)}+O(\eta)\right)
\Lambda(\one_W).
\end{equation}

\section{Prendiville's local inverse theorem over \texorpdfstring{$\mathbb F_2$}{F2}}\label{app:prendiville}

As indicated in the introduction, the changes required to Prendiville's proof of Theorem \ref{thm:relative_U3} in characteristic $p>2$ are fairly minimal. We outline them in this section but refer the reader to the original paper \cite{Prendiville.2024}. 

We begin by noting that the entirety of Section 2 \cite{Prendiville.2024} is phrased and proved for general Abelian groups, and thus applies immediately to $\F_2^n$. In addition to the general exponential sum bounds (which are given in Appendix \ref{app:counting}), some statements from Section 3 of \cite{Prendiville.2024} admit small simplifications and/or require minor modifications.

For instance, the following is the characteristic-2 analogue of Lemma 3.4 in \cite{Prendiville.2024}. Even though it is straightforward, we include a proof for completeness.

\begin{lemma}
    Let $Q=(q_1,\dots,q_d)$ be a $d$-tuple of quadratic polynomials on $\F_2^n$, and write $B$ for the $d$-tuple of symmetric bilinear forms associated to $Q$, and $L$ for the $d$-tuple of homogeneous linear parts. For any $u\in (\F_2^n)^s$, let 
    \[\Phi_u=Q^{-1}(0)\bigcap_{i=1}^s (Q^{-1}(0)+u_i)\]
    and
    \[V_u=\{x\in \F_2^n:B(u_i,x)=0\mbox{ for all }i\in [s]\}.\]
    Then for any $x\in \Phi_u$, we have 
    \[\Phi_u=Q^{-1}(0)\cap (V_u+x).\]
\end{lemma}

\begin{proof}
Observe that $z\in \Phi_u$ if and only if $z\in Q^{-1}(0)$ and for all $i\in [s]$, $z+u_i\in Q^{-1}(0)$, that is, if and only if
$Q(x)=0$ and $Q(z+u_i)=Q(z)+Q(u_i)+B(u_i,z)+Q(0)=0$ for all $i\in [s]$. In other words, $z\in \Phi_u$ if and only if $Q(z)=0$ and $B(u_i,z)=Q(u_i)+Q(0)$.

Now suppose $x\in \Phi_u$, so $B(u_i,x)=Q(u_i)+Q(0)$. Hence, $y\in \Phi_u$ if and only if $Q(y)=0$ and $B(u_i,y)=Q(u_i)+Q(0)=B(u_i,x)$, i.e. if and only if $y\in Q^{-1}(0)$ and $y+x\in V_u$.
\end{proof}

We also give the corresponding analogue of Lemma 3.5 in \cite{Prendiville.2024}.

\begin{lemma}
    Let $B=(b_1,\dots,b_d)$ be a $d$-tuple of bilinear forms on $\F_2^n$ of rank at least $R$. Then for all but $2^{nk-R}$ tuples $(h_1,\dots, h_k)\in (\F_2^n)^k$, the linear map $x\mapsto (B(h_1,x),\dots, B(h_k,x))$ has full rank, i.e. the maps $h_j^Tb_i$ for $i\in [d], j\in [k]$ are linearly independent, and the subspace
    \[V_{h_1,\dots,h_k}=\{x\in \F_2^n: B(h_1,x)=\dots=B(h_k,x)=0\}\]
    has codimension $kd$.
\end{lemma}

\begin{proof}
    Suppose the maps $h_j^Tb_i$ for $i\in [d], j\in [k]$ are not linearly independent. Then there exist $\lambda_{ij}\in \F_2$, not all zero, such that $\sum_{i,j}\lambda_{i,j}h_j^Tb_i=0$. Let  $j_0$ be the minimal index for which $(\lambda_{ij_0})_{i\in [d]}$ is not identically zero. Then
    \[h_{j_0}^T\left(\sum_{i=1}^d \lambda_{ij_0}b_i\right)=-\sum_{i=1}^d\sum_{j\neq j_0}\lambda_{ij}h_j^Tb_i.\]
For each of the $2^{kd}$ choices of $\lambda_{ij}$ and each of the $2^{n(k-1)}$ choices of $(h_j)_{j\neq j_0}$, the rank assumption on $B$ implies that there are at most $2^{n-R}$ choices for $h_{j_0}$. The claimed result now follows from the union bound. 
\end{proof}

For clarity, we also restate Corollary 3.8. The proof is identical to that in \cite{Prendiville.2024}, given the above ingredients.

\begin{corollary}
Let $Q=(q_1,\dots,q_d)$ be a $d$-tuple of quadratic polynomials on $\F_2^n$, and write $B$ for the $d$-tuple of symmetric bilinear forms associated to $Q$, and $L$ for the $d$-tuple of homogeneous linear parts. For any $u\in \F_2^n$, let 
    \[\Phi_u=Q^{-1}(0)\cap (Q^{-1}(0)+u).\]
    Then for all but $2^{n+d-R}$ values of $h\in \F_2^n$,  we have
    \[\left|\sum_{z\in \Phi_h}(-1)^{\ell(z+x)}-2^{n-2d}\one_{\ell\in \langle h^TB\rangle}\right|\leq 2^{n-R/2}\]
    for all $x \in \Phi_h$.

    In particular, for all but $2^{n+O(d)-\Omega(R)}$ values of $h\in \F_2^n$, any $1$-bounded function $f:\F_2^n\rightarrow\C$ with $\supp(f)\subseteq \Phi_h$ satisfies 
    \[\|f\|_{U^2}^4\ll \|\widehat{f}\|_{\infty}2^{2n-6d}.\]
\end{corollary}

The ``symmetry argument'' is given in Lemmas 6.1, 6.3 and 6.4.
Lemma 6.1 does not use that the characteristic is odd in any way, so it needs no changes.
% \begin{lemma}
%     Let~$H$ be a finite vector space over~$\F_2$ and let $Q=(q_1,\dots,q_d)$ be a $d$-tuple of quadratic polynomials on~$H$ whose rank is at least~$R$.
%     Let $0<\eta\leq 1$ and let $f:H\to\C$ be a 1-bounded function with $\supp(f) \subset Q^{-1}(0)$.
%     Suppose there exists a linear map $h\mapsto h^TM$ from~$H$ to~$H^*$ and a constant $\ell\in H^*$ such that
%     $$\sum_{h} |\widehat{\Delta_hf}(h^TM+\ell)| \geq \eta |H|^2 2^{-2d}.$$
% \end{lemma}
In Lemma~6.3, let $B=(B_1,\ldots,B_d)$ denote the tuple of bilinear forms associated with $Q$, defined by
$$B_i(x,y)=q_i(x+y)+q_i(x)+q_i(y)+q_i(0).$$
In characteristic $2$, these forms are alternating.
The equivalence (6.5) in Prendiville's proof becomes
\begin{align*}
&Q(x)=Q(x+h)=Q(x+k)=Q(x+h+k)=0\\
&\quad\Longleftrightarrow\quad
\begin{cases}
Q(x)=0,\\
Q(h)+B(x,h)=Q(0),\\
Q(k)+B(x,k)=Q(0),\\
B(h,k)=0.
\end{cases}
\end{align*}
Under these conditions, the constraints on the innermost
sum in (6.4) simplify to
$$Q(x+y)=Q(x+h+k+y)=0
\quad\Longleftrightarrow\quad
\begin{cases}
Q(y)=B(x,y)+Q(0),\\
B(h+k,y)=0.
\end{cases}$$
Consequently, the subspace $V_{x,h,k}$ appearing in the
original proof should be replaced by
$$V_{h,k}:=\{y\in H:B(h+k,y)=0\} = \langle B(h+k,\cdot)\rangle^\perp.$$
The Weyl bound and generic-rank estimates apply to these
subspaces exactly as in the original argument.
In particular, the subsequent Cauchy-Schwarz argument shows that, unless $R\ll d+\log(2/\eta)$,
$$\sum_{\substack{h\in H\\h^T(M+M^T)=0}}
\left|\widehat{\Delta_h f}(h^T M)\right|
\gg \eta^{O(1)}|H|^2 2^{-2d}.$$

It remains to replace the symmetrisation step, since division by $2$ is unavailable. Define
$$K:=\{h\in H:h^T(M+M^T)=0\}.$$
The bilinear form $(h,x)\mapsto h^T Mx$, restricted to
$K\times H$, is symmetric on $K\times K$. It therefore
extends to a symmetric bilinear form
$S:H\times H\to\mathbb F_2$ satisfying
$$S(h,x)=h^T Mx \qquad\text{for all }h\in K,\ x\in H.$$
It follows that
$$\sum_{h\in H} \left|\widehat{\Delta_h f}(S(h,\cdot))\right| \gg \eta^{O(1)}|H|^2 2^{-2d},$$
which is the desired characteristic-$2$ analogue of
Lemma~6.3.

The integration step (Lemma~6.4) follows the characteristic-$2$ argument of Samorodnitsky \cite{Samorodnitsky2007}, combined with the relative $U^2$-inverse theorem of Prendiville \cite[Corollary~3.7]{Prendiville.2024}.
The only additional observation needed for complex-valued functions is that any symmetric bilinear form over~$\F_2$ differs from an alternating bilinear form by a rank-one correction, which can be absorbed into the integration argument at a constant-factor loss.

\section{A quick proof of a simplified version of Theorem \ref{thm:robust_QBogo}}\label{app:regapproach}

In this section we give a straightforward proof of a simplified version of Theorem \ref{thm:robust_QBogo}. This argument is similar to that presented by Peluse in \cite{peluse2026} but makes use of a crucial local regularity ingredient ``out of the box'' (see Theorem \ref{thm:GT} below). The argument is otherwise self-contained and works in all characteristics.

\begin{theorem}[Simplified Quadratic Bogolyubov]\label{thm:simplified}
For all $0<\alpha\leq 1$ and primes $p$, there exist $D=D(\alpha,p)$, $c=c(\alpha,p)>0$, and $n_0=n_0(\alpha,p)$ such that
the following holds for all $n\geq n_0$. 

Given $A\subseteq\F_p^n$ of density $\alpha>0$, there exists a quadratic variety $W$ of complexity at most $D$ such that, for every $w\in W$, there are at least $cp^{3n}$ triples $(x_1,x_2,x_3)\in(\F_p^n)^3$ satisfying
\[w+\epsilon_1x_1+\epsilon_2x_2+\epsilon_3x_3\in A \qquad\mbox{ for all }\quad \epsilon\in\{0,1\}^3\setminus\{(0,0,0)\}.\]
Moreover, $W$ may be chosen so that $|W|\geq p^{n-D}/2$, and we may take $D=\alpha^{-O(1)}$ and $c=p^{-\alpha^{-O(1)}}$.
\end{theorem}

In order to tackle the proof, it is convenient to introduce the operator
\begin{align*}
T_w(f_1,\ldots,f_7):={}&\E_{x_1,x_2,x_3} f_1(w+x_1)f_2(w+x_2)f_3(w+x_3)\\
&\quad f_4(w+x_1+x_2)f_5(w+x_1+x_3)f_6(w+x_2+x_3)\\
&\hspace{40mm} f_7(w+x_1+x_2+x_3).
\end{align*}
Experts will recognise this as the $U^3$-dual function $\mathcal{D}_3(f_1,\dots,f_7)(w)$. If the seven functions are all equal to $f$, we write $T_w(f)$. We shall also use this notation relative to an affine space $V$, in which case $w\in V$, the functions are defined on $V$, and the average is over $x_1,x_2,x_3\in\dot V:=V-V$. In particular, $|\dot{V} |^3T_w(\one_A)$ counts the required triples with differences $x_1,x_2,x_3$ in $\dot V$.

In this section only, for $f:V\to\mathbb C$, we use the notation (see \cite{Green.2012})
\[\|f\|_{U^3(V)}^8= \E_{z\in V,\,h_1,h_2,h_3\in\dot V}\prod_{\epsilon\in\{0,1\}^3}\calC^{|\epsilon|}f(z+\epsilon_1h_1+\epsilon_2h_2+\epsilon_3h_3),\]
where $\calC$ denotes complex conjugation.

For a quadratic polynomial $\phi:V\to\F_p$, define its associated bilinear form by
\begin{equation}\label{def:polform}
 \beta_\phi(h,k)=\phi(z+h+k)-\phi(z+h)-\phi(z+k)+\phi(z).
\end{equation}
This is independent of $z\in V$ and is a bilinear form on $\dot V$. Its radical is defined to be $\mathrm{rad}(\beta_\phi)=\{x\in \dot V:\beta_\phi(x,v)=0\mbox{ for all }v\in \dot V\}$. We define $\rk(\beta_\phi)= \dim \dot V - \dim \mathrm{rad} \beta_\phi$.

When $p>2$, we may write
\[\phi(z)=z^TMz+b^Tz+c\]
where $M$ is a symmetric $n\times n$ matrix over $\F_p$, in which case $\beta_{\phi}(h,k)=2h^TMk$. In this case the definition of rank agrees with the usual matrix rank (by rank-nullity). When $p=2$, $\phi$ is a (classical) square-free quadratic polynomial and its associated bilinear form is alternating. 

A pure (generalised) quadratic factor $\calB$ on an affine space $V$ is the partition into the fibres, or level sets, of a map
\[\Phi=(\phi_1,\ldots,\phi_q):V\longrightarrow\F_p^q,\]
where the $\phi_j$ have degree at most two and include linear and constant terms. Its complexity is at most $q$, and we refer to the level sets of $\Phi$ as \emph{quadratic atoms}. 

We say that the factor given by $\Phi$ has rank at least $r$ if
\[\rk\left(\sum_{j=1}^q\lambda_j\beta_{\phi_j}\right)\geq r
\mbox{ whenever } 0\ne\lambda\in\F_p^q.\]
This condition is independent of the choice of affine coordinates. When $q=0$, we say by convention that the rank is infinite. 

A function is $\calB$-measurable if it is constant on each atom; equivalently, it has the form $F\circ\Phi$ for a function $F$ on $\F_p^q$. If $f:V\to\mathbb C$, its conditional expectation on $\calB$ is given by
\[\E(f|\calB)(x)=\E_{z\in\calB(x)}f(z),\]
where $\calB(x)$ is the atom of $\calB$ containing $x$. Note that $0\leq\E(f|\calB)\leq1$ whenever
$0\leq f\leq1$.

If $V$ has codimension $\ell$ in $\F_p^n$, it can be written as
\[V=\{x\in\F_p^n:\Gamma(x)=a\},\]
where  $\Gamma(x)=(r_1^Tx,\ldots,r_\ell^Tx)$ and the $r_i$ are linearly independent. 

Observe that each quadratic $\phi_j$ defined on $V$ extends to a quadratic polynomial on $\F_p^n$. Thus every atom $\{x\in V:\Phi(x)=b\}$ is a generalised quadratic variety of complexity at most $(\ell,q)$ in the sense of Section \ref{sec:quadtools}. We may also refer to such a quadratic variety to be of \emph{complexity at most $\ell+q$}, as in the statement of the main theorem.

The regularity input is the following local Koopman--von Neumann theorem from \cite[Theorem 4.10]{Green.2012}, restated in our notation.

\begin{theorem}[Local Koopman--von Neumann theorem]\label{thm:GT}
Let $p$ be a prime. Let $V$ be an affine space over $\F_p$, and suppose that $A\subseteq V$ has density $\alpha>0$. Given $0<\varepsilon,\eta<1/2$ and $r\geq1$, there are an affine subspace $V'\subseteq V$ and a pure quadratic factor $\calB$ on $V'$ with the following properties. 
\begin{enumerate}[label=\normalfont(\roman*)] 
\item The density of $A\cap V'$ in $V'$ is at least
$\alpha-\varepsilon$; \label{eq:density}
\item the codimension of $V'$ in $V$ is $\operatorname{codim}_V(V')\leq C_p(\varepsilon\eta)^{-C_p}r$; \label{eq:codim}
\item the factor $\calB$ has rank at least $r$ and complexity at most $C_p(\varepsilon\eta)^{-C_p}$; \label{eq:complexity}
\item the set $A$ is well approximated on $V'$ in $U^3$ by a $\calB$-measurable function in the sense that \label{eq:regularity}
\[\|\one_{A\cap V'}-\E(\one_{A\cap V'}|\calB)\|_{U^3(V')}\leq\eta.\]
\end{enumerate}
Here $C_p>0$ is a constant depending only on $p$.
\end{theorem}

For $p>2$, this follows from Green--Tao \cite[Theorem 4.10]{Green.2012}, which yields the explicit bounds $C_p\varepsilon^{-3}\eta^{-2^{19}}r$ in \ref{eq:codim} and $C_p\varepsilon^{-1}\eta^{-2^{17}}$ in \ref{eq:complexity}. The case $p=2$ can be deduced using the same energy-increment strategy, with the local $U^3$ inverse theorem in characteristic 2 from \cite[Theorem 5.2]{Tulsiani.2014} in place of \cite[Theorem 4.8]{Green.2012} serving as the main engine.

Note that the bound on the complexity of the quadratic factor $\calB$ in \ref{eq:complexity} is independent of the rank $r$.

We first record the uniformity estimate needed in the proof of Theorem \ref{thm:simplified}. This is an entirely standard Cauchy-Schwarz argument, but we spell it out for completeness.

\begin{lemma}\label{lem:vn}
Let $V$ be an affine space over $\F_p$, and let $f_1,\ldots,f_7:V\to\mathbb C$ be bounded in magnitude by $1$. Then for every $w\in V$,
\begin{equation}\label{eq:u3control}
|T_w(f_1,\ldots,f_7)|\leq\min_{s\in[7]}\|f_s\|_{U^3(V)}.
\end{equation}
Consequently, if $f,g:V\to[0,1]$, then
\begin{equation}\label{eq:telescoping}
\sup_{w\in V}|T_w(f)-T_w(g)|\leq 7\|f-g\|_{U^3(V)}.
\end{equation}
\end{lemma}

\begin{proof}
Observe that for fixed $w\in V$,
\begin{align*}
T_w(f_1,\ldots,f_7)={}&\E_{x_1,x_2,x_3\in \dot V}f_1(w+x_1)f_2(w+x_2)f_3(w+x_3)\\
&\quad f_4(w+x_1+x_2)f_5(w+x_1+x_3)f_6(w+x_2+x_3)\\
&\hspace{40mm} f_7(w+x_1+x_2+x_3)
\end{align*}
can be written as
\[\E_{x_1,x_2,x_3\in \dot V} f_1^w(x_1)f_2^w(x_2)f_3^w(x_3)f_4^w(x_1+x_2)f_5^w(x_1+x_3)f_6^w(x_2+x_3) f_7^w(x_1+x_2+x_3)\]
It is well understood (see \cite{Gowers.2010}) and easily verified that the linear system consisting of $x_1,x_2,x_3,x_1+x_2,x_1+x_3,x_2+x_3, x_1+x_2+x_3$ has Cauchy-Schwarz complexity 2, which immediately implies that 
\[|T_w(f_1,\ldots,f_7)|\leq\min_{s\in[7]}\|f_s^w\|_{U^3(\dot V)}.\]
Coupled with the observation that $\|f_s^w\|_{U^3(\dot V)}=\|f_s\|_{U^3(V)}$, we obtain the first claim.

The second assertion, \eqref{eq:telescoping}, follows from telescoping $T_w(f)-T_w(g)$ as a sum of seven terms of the form $T_w(f_1,\ldots,f_7)$, each containing at least one $f_i$ of the form $f-g$, and applying \eqref{eq:u3control}.
\end{proof}

In fact, the system of linear forms $x_1,x_2,x_3,x_1+x_2,x_1+x_3,x_2+x_3, x_1+x_2+x_3$ satisfies
\[x^{2}_{1}+x^{2}_{2}+x^{2}_{3}-(x_{1}+x_{2})^{2}-(x_{1}+x_{3})^{2}-(x_{2}+x_{3})^{2}+(x_{1}+x_{2}+x_{3})^{2}=0\]
for all $x_{1},x_{2},x_{3}$, and thus has true complexity 2 in the sense of Gowers and Wolf \cite{Gowers.2010}. However, this only matters for the purposes of reassuring us that the quadratic factors appearing in the proof of Theorem \ref{thm:simplified} are in fact necessary.

We next recall the following standard estimate for the size of atoms of a high-rank quadratic factor.

\begin{lemma}\label{lem:atoms}
Let $\calB$ be a quadratic factor of complexity $q$ and rank at least $r$ on an affine space $V$, given
by $\Phi:V\to\F_p^q$ as above.
Then for every $b\in\F_p^q$,
\[\left|\Pr_{z\in V}[\Phi(z)=b]-p^{-q}\right|\leq p^{-r/2}.\]
\end{lemma}

\begin{proof}
Write $\omega=e^{2\pi i/p}$. The claimed result follows from the well-known Gauss sum bound 
\begin{equation}\label{eq:gauss}
\left|\E_{z\in V}\omega^{\phi(z)}\right|\leq p^{-\rk(\beta_{\phi})/2}
\end{equation}
for a quadratic polynomial $\phi$ (see, for instance, \cite{Green.2007} for $p>2$). Indeed, 
\[\left|\E_{z\in V}\omega^{\phi(z)}\right|^2= \E_{z,y\in V}\omega^{\phi(z)-\phi(y)}=\E_{h,k\in \dot V}\omega^{\phi(u+h+k)-\phi(h)}\]
for any $u\in V$. By definition \eqref{def:polform} of the associated bilinear $\beta_\phi$, this expression equals 
\[\E_{h,k\in \dot V}\omega^{\phi(u+k)-\phi(u)+\beta_{\phi}(h,k)}=\E_{k\in \dot V}\omega^{\phi(u+k)-\phi(u)}\E_{h\in \dot V}\omega^{\beta_{\phi}(h,k)}.\]
By the triangle-inequality, the absolute value of the latter is at most $\Pr_{h\in \dot V}[h\in \mathrm{rad} \beta_\phi]=p^{-\rk(\beta_\phi)}$.
This proves \eqref{eq:gauss} in every characteristic. Now by orthogonality of characters, 
\[ \Pr_{z\in V}[\Phi(z)=b]=\E_{\lambda\in\F_p^q}\E_z\omega^{\lambda^T(\Phi(z)-b)}.\]
The term $\lambda=0$ contributes $p^{-q}$, and every other expectation in $z$ has
absolute value at most $p^{-r/2}$ by \eqref{eq:gauss}. This proves the claim.
\end{proof}

Finally, we will need to count seven-point configurations across the quadratic atoms provided to us by Theorem \ref{thm:GT}. We show that this question reduces to counting a particular complexity-1 pattern in so-called ``configuration space''.

\begin{lemma}\label{lem:counting}
Let $\calB$ be a quadratic factor of complexity $q$ and rank at least $r$ on an affine space $V$, given by $\Phi:V\to\F_p^q$ as above. Let $F:\F_p^q\to[0,1]$, and define
\begin{equation}
K(b):=\E_{b^{(1)},\ldots,b^{(6)}\in\F_p^q}
\prod_{s=1}^6 F(b^{(s)})F\big(b-b^{(1)}-b^{(2)}-b^{(3)}+b^{(4)}+b^{(5)}+b^{(6)}\big).
\label{eq:kernel}
\end{equation}
Then for all $w\in V$,
\begin{equation}\label{eq:counting}
\left|T_w(F\circ\Phi)-K(\Phi(w))\right|\leq p^{6q-r/2},
\end{equation}
and moreover
\begin{equation}\label{eq:kernelmean}
\E_{b\in\F_p^q}K(b)=\left(\E_{b\in\F_p^q}F(b)\right)^7.
\end{equation}
\end{lemma}

\begin{proof}
Write $\omega=e^{2\pi i/p}$, and fix $w\in V$. 
Observe that for every $\epsilon\in\{0,1\}^3$ we have the identity
\begin{equation}\label{eq:expansion}
\Phi(w+\epsilon_1x_1+\epsilon_2x_2+\epsilon_3x_3)
=\Phi(w)+\sum_{i=1}^3\epsilon_i u_i +\sum_{i<k}\epsilon_i\epsilon_k v_{ik},
\end{equation}
where for $i\in[3]$ and $1\leq i<k\leq3$, we have written
\[u_i=\Phi(w+x_i)-\Phi(w) \quad \mbox{ and }\quad v_{ik}=(\beta_{\phi_j}(x_i,x_k))_{j=1}^q.\]

We claim that for every $t\in(\F_p^q)^6$,
\begin{equation}\label{eq:joint}
\left|\Pr_{x_1,x_2,x_3\in \dot V}\big[(u_1,u_2,u_3,v_{12},v_{13},v_{23})=t\big]-p^{-6q}\right|\leq p^{-r/2}.
\end{equation}
To see this, label the coordinates of $t$ as $(t_1,t_2,t_3,t_{12},t_{13},t_{23})$ and expand the probability $\Pr_{x_1,x_2,x_3\in \dot V} \big[(u_1,u_2,u_3,v_{12},v_{13},v_{23})=t\big]$ as
\[\E_{\lambda_1,\lambda_2,\lambda_3,\mu_{12},\mu_{13},\mu_{23} \in \F_p^q}\omega^{- \sum_i\lambda_i t_i-\sum_{i<k}\mu_{ik} t_{ik}}\E_{x_1,x_2,x_3\in \dot V}\omega^{ \sum_i\lambda_i u_i+\sum_{i<k}\mu_{ik} v_{ik}}.\]
Choose coordinates on $\dot V$ and let $B_j$ be the matrix of $\beta_{\phi_j}$.  As a quadratic polynomial in $(x_1,x_2,x_3)$, the phase
\[\sum_i\lambda_i u_i+\sum_{i<k}\mu_{ik} v_{ik}\]
has a matrix whose diagonal blocks are $\sum_j\lambda_{i,j}B_j$ and whose off-diagonal blocks are $\sum_j\mu_{ik,j}B_j$. 
If $\lambda_1,\lambda_2,\lambda_3,\mu_{12},\mu_{13},\mu_{23}$ are not all zero, then at least one coefficient vector is non-zero, so the corresponding block has rank at least $r$. The rank of the whole
matrix is at least that of this submatrix, and hence at least $r$. Thus, by the Gauss sum estimate \eqref{eq:gauss}, for every not identically zero choice of $\lambda_1,\lambda_2,\lambda_3,\mu_{12},\mu_{13},\mu_{23}$, the exponential sum in $(x_1,x_2,x_3)$ has
absolute value at most $p^{-r/2}$. The contribution from $\lambda_1=\lambda_2=\lambda_3=\mu_{12}=\mu_{13}=\mu_{23}=0$ is $p^{-6q}$, proving the claimed inequality \eqref{eq:joint}.

Next observe that
\[T_w(F\circ\Phi)=\E_{x_1,x_2,x_3\in \dot V} \prod_{\epsilon\in \{0,1\}^3\setminus\{(0,0,0)\}} F( \Phi(w+\varepsilon\cdot x))\]
equals
\[\E_{x_1,x_2,x_3\in \dot V} \prod_{\epsilon\in \{0,1\}^3\setminus\{(0,0,0)\}}F\big(\Phi(w)+\sum_{i=1}^3\epsilon_i u_i +\sum_{i<k}\epsilon_i\epsilon_k v_{ik}\big).\]
It follows from \eqref{eq:joint} that $T_w(F\circ\Phi)$ is, up to an error of at most $p^{6q-r/2}$, equal to
\[\E_{(t_1,t_2,t_3,t_{12},t_{13},t_{23})\in (\F_p^q)^6} \prod_{\epsilon\in \{0,1\}^3\setminus\{(0,0,0)\}}F\big(\Phi(w)+\sum_{i=1}^3\epsilon_i t_i +\sum_{i<k}\epsilon_i\epsilon_k t_{ik}\big).\]
Relabelling
\[\begin{split}
b^{(1)}=\Phi(w)&+t_1,\quad b^{(2)}=\Phi(w)+t_2,\quad b^{(3)}=\Phi(w)+t_3,\\
b^{(4)}=\Phi(w)+t_1+t_2+t_{12},&\quad b^{(5)}=\Phi(w)+t_1+t_3+t_{13},\quad b^{(6)}=\Phi(w)+t_2+t_3+t_{23}
\end{split}\]
we find that the seventh label (corresponding to $\varepsilon=(1,1,1)$) becomes
\[\Phi(w)-b^{(1)}-b^{(2)}-b^{(3)}+b^{(4)}+b^{(5)}+b^{(6)}.\]
This gives exactly \eqref{eq:kernel}, proving \eqref{eq:counting}.
Finally, averaging \eqref{eq:kernel} in $b$ makes its seventh argument
uniform and independent of the first six, proving \eqref{eq:kernelmean}.
\end{proof}

\begin{proof}[Proof of Theorem \ref{thm:simplified}]
Set $\varepsilon=\alpha/4$ and $\eta=2^{-5}\alpha^7$.
Let $C_p$ be the constant in Theorem \ref{thm:GT}, and set
\begin{align*}
d=\left\lceil C_p\varepsilon^{-1}\eta^{-2^{17}}\right\rceil,\; r=12d+2\left\lceil\log_p(1/\eta)\right\rceil+2, \; L=\left\lceil C_p\varepsilon^{-3}\eta^{-2^{19}}r\right\rceil,\;\mbox{and}\quad D=L+d.
\end{align*}
Note that these quantities depend only on $\alpha$ and $p$. Moreover, for every
$0\leq q\leq d$,
\begin{equation}\label{eq:rankchoice}
p^{6q-r/2}\leq\eta\qquad\mbox{ and }\qquad p^{q-r/2}\leq\eta<1/2.
\end{equation}

Apply Theorem \ref{thm:GT} with $\varepsilon$ and $\eta$ as above. We obtain an affine subspace $V$ of $\F_p^n$ of codimension $\ell\leq L$ and a quadratic factor $\calB$ on $V$, given by $\Phi:V\to\F_p^q$ with $q\leq d$, having rank
at least $r$. Write $\E(f|\calB)=F\circ\Phi$ with $F:\F_p^q\to[0,1]$. Observe that by \ref{eq:density} and our choice of $\varepsilon$,
\[\E_{z\in V}\one_A(z)=\E_{z\in V}(F\circ\Phi)(z)\geq 3\alpha/4.\]
Moreover,
\[| \E_{z\in V}\one_A(z)-\E_{b\in\F_p^q}F(b)|=\Big|\sum_{b\in\F_p^q}F(b) \left(\Pr_{z\in V}[\Phi(z)=b]-p^{-q}\right)\Big|\]
which by the triangle inequality, non-negativity of $F$ and Lemma \ref{lem:atoms} is at most
\[\sum_{b\in\F_p^q}F(b)\left|\Pr_{z\in V}[\Phi(z)=b]-p^{-q}\right| \leq p^{q-r/2}\leq\eta.\]
Since $\eta\leq\alpha/4$, it follows that $\mu:=\E_{b\in\F_p^q}F(b)\geq\alpha/2$.

Let $K$ be as in Lemma \ref{lem:counting}. By
\eqref{eq:kernelmean}, some $b\in\F_p^q$ satisfies $K(b)\geq\mu^7\geq(\alpha/2)^7$.
Fix such a choice of $b$, and define
\[W=\{w\in V:\Phi(w)=b\}.\]
For every $w\in W$, Lemma \ref{lem:vn} and \ref{eq:regularity} imply that
\[ T_w(\one_A)\geq T_w(F\circ\Phi)-7\eta,\]
which in turn, by Lemma \ref{lem:counting}, \eqref{eq:rankchoice} and our choice of $b$, is at least
\[K(b)-p^{6q-r/2}-7\eta\geq(\alpha/2)^7-8\eta=\alpha^7/2^8.\]
It follows that for every $w\in W$, there are at least
\[ 2^{-8}\alpha^7|\dot V|^3 \geq 2^{-8}\alpha^7p^{-3L}p^{3n}\]
choices of $(x_1,x_2, x_3)\in (\dot V)^3$ such that all seven points $w+\varepsilon\cdot x$ for $\varepsilon\in \{0,1\}^3\setminus \{(0,0,0)\}$ lie in $A$.

The quadratic variety $W$ has linear complexity at most $L$ and quadratic complexity at most $d$, so the overall complexity is at most $L+d=D$ as claimed. Taking $n_0=D+1$ and $c=2^{-8}\alpha^7p^{-3L}$ proves the theorem.
\end{proof}

\bibliographystyle{alpha}
\bibliography{references}

\end{document}